\documentclass[11pt,reqno]{amsart}
\usepackage[T1]{fontenc}
\usepackage{lmodern,microtype,mathtools,amssymb,mathrsfs}
\usepackage[a4paper,margin=29mm]{geometry}
\usepackage{enumitem,booktabs,tabularx,longtable}

\usepackage{hyperref}
\newtheorem{maintheorem}{Theorem}
\newtheorem{theorem}{Theorem}[section]
\newtheorem{proposition}[theorem]{Proposition}
\newtheorem{lemma}[theorem]{Lemma}
\newtheorem{corollary}[theorem]{Corollary}
\theoremstyle{definition}
\newtheorem{definition}[theorem]{Definition}
\theoremstyle{remark}
\newtheorem{remark}[theorem]{Remark}
\newtheorem*{remark*}{Remark}
\numberwithin{equation}{section}
\DeclareMathOperator{\curl}{curl}
\DeclareMathOperator{\diver}{div}
\DeclareMathOperator{\supp}{supp}
\DeclareMathOperator{\Vol}{Vol}

\DeclareMathOperator{\Flux}{Flux}
\newcommand{\R}{\mathbb R}

\newcommand{\B}{\mathcal B}
\newcommand{\K}{\mathcal K}
\newcommand{\HN}{\mathcal H_N}
\newcommand{\II}{\mathrm{II}}
\newcommand{\dd}{\,\mathrm d}
\newcommand{\ip}[2]{\langle #1,#2\rangle}
\newcommand{\norm}[1]{\lVert #1\rVert}
\allowdisplaybreaks[2]
\title[Axisymmetric optimal curl domains]{Nonexistence of smooth axisymmetric local optimal domains of the first positive flux-free curl eigenvalue}
\date{}
%, 35Q31, 35Q61, 58J50}
\hypersetup{pdftitle={Nonexistence of smooth axisymmetric local minimizers of the first positive curl eigenvalue}}

\author{Daniel Peralta-Salas, Jie Wan}

\address{Instituto de Ciencias Matem\'aticas, 
	Consejo Superior de Investigaciones Cient\'{\i}ficas, 
	Madrid, Spain}
\email{dperalta@icmat.es}

\address{School of Mathematics and Statistics, Beijing Institute of Technology, Beijing,  P.R. China}
\email{wanjie@bit.edu.cn}

\usepackage{needspace}
\usepackage{tikz}
\usepackage{float}

\newenvironment{restatement}[1]{\par\medskip\noindent\textbf{#1.}\itshape}{\par\medskip}
\begin{document}
\begin{abstract}
We prove that no smooth axisymmetric bounded domain in \(\mathbb R^3\) locally minimizes the first positive (flux-free) curl eigenvalue under a volume constraint. In particular, there do not exist smooth axisymmetric optimal domains for the first positive (flux-free) curl eigenvalue. We divide the proof into two parts: the case of a simply connected cross-section and the case of a multiply connected cross-section. The key of the proof for a simply connected meridional section is to derive the scalar second Hadamard formula for the first positive eigenvalue by a weighted Dirichlet-to-Neumann form. Then we can construct an axisymmetric deformation concentrated near an innermost boundary point such that the resulting second variation is negative. For a multiply connected meridional section, we derive the full vector second Hadamard formula.
Then near the negative second fundamental form  boundary point (which exists because the domain has cavities) there exist high frequency oscillations deformations such that the resulting second variation is negative. This criterion also excludes all smooth domains whose boundary has at least two connected components, without any symmetry assumption. 
\end{abstract}
\maketitle
\setcounter{tocdepth}{1}
\tableofcontents
\clearpage

\section{Introduction and main results}

Let \(\Omega\subset\mathbb R^3\) be a bounded domain with smooth boundary \(\Sigma=\partial\Omega\). We write \(n\) for the outward unit normal of $ \Omega $ and \(V=\Vol(\Omega)\) for its volume. The boundary may have several connected components. In this article we work with a concrete realization of the curl operator, that is, the Giga--Yoshida flux-free curl operator, since tangency alone does not determine the spectral problem on a domain with nontrivial topology.
 
Set
\begin{equation}\label{pre:tangent-space}
\B(\Omega):=\{v\in L^2(\Omega;\mathbb R^3):
\diver v=0,\ v\cdot n=0\}.
\end{equation}
Here for an \(L^2\) field, the conditions of zero divergence and tangency are understood together in the weak sense:
\[
 \int_\Omega v\cdot\nabla f\dd x=0\qquad\forall f\in H^1(\Omega).
\]
The harmonic Neumann fields are the smooth fields
\[
\HN(\Omega)=\{H\in C^\infty(\overline\Omega;\mathbb R^3):
 \curl H=0,\ \diver H=0,\ H\cdot n=0\}.
\]
They form a finite-dimensional subspace of \(\B(\Omega)\).
Removing these harmonic flux directions gives the closed Hilbert space
\begin{equation}\label{pre:flux-space}
 \K(\Omega)=\B(\Omega)\cap\HN(\Omega)^\perp,
\end{equation}
where the orthogonal complement is taken in \(L^2\).
The Giga--Yoshida flux-free curl  operator is
\begin{equation}\label{eq:GY}
 A_\Omega v:=\curl v,\qquad
 \mathcal D(A_\Omega)=\{v\in\K(\Omega):\curl v\in\K(\Omega)\}.
\end{equation}
Yoshida and Giga \cite{YG} proved that \(A_\Omega\) is self-adjoint with compact
resolvent. Its kernel is zero and its positive and negative eigenvalues are isolated and have finite multiplicity, and their only accumulation points are at infinity.  All eigenvalues can be labeled so that
\[
\cdots \leq \lambda_{-3}(\Omega)\leq \lambda_{-2}(\Omega)\leq \lambda_{-1}(\Omega) <0<\lambda_1(\Omega)\leq \lambda_2(\Omega)\leq \lambda_3(\Omega)\leq \cdots
\]  
The smallest positive
eigenvalue is denoted by \(\lambda_1(\Omega)\).

For a smooth field in \(\B(\Omega)\), being in \(\K(\Omega)\) is equivalent to zero flux through every oriented relative surface, that is, every compact oriented surface \(\mathcal C\subset\overline\Omega\) whose boundary lies in \(\Sigma\) and whose interior lies in \(\Omega\).
If \(\nu_{\mathcal C}\) is its chosen unit normal and \(\dd\sigma\) is its area measure, a nonzero (flux-free) curl eigenfield \(u\) with eigenvalue \(\lambda\) satisfies
\[
 \curl u=\lambda u\quad\hbox{in }\Omega,\qquad
 u\cdot n=0\quad\hbox{on }\Sigma,\qquad
 \int_{\mathcal C}u\cdot\nu_{\mathcal C}\dd\sigma=0
\]
for any compact surface $\mathcal C$. See Appendices~\ref{app:estimates-hodge} and \ref{app:realization} for details.

The problem we consider is to study the existence of domains minimizing \(\lambda_1\) at fixed volume. More precisely, we have

\begin{definition}\label{def:free}
A smooth bounded domain \(\Omega\) is a \emph{local optimal domain} for  the first positive curl eigenvalue  if $$\lambda_1(\Phi(\Omega))\geq\lambda_1(\Omega)$$ 
for all embeddings \(\Phi\) of a neighborhood of \(\overline\Omega\) sufficiently close to the identity in the \(C^{\infty}\) topology and satisfying \(\Vol(\Phi(\Omega))=\Vol(\Omega)\).
\end{definition}
\begin{remark}
The smooth topology means convergence of every spatial derivative on a fixed compact neighborhood. A local minimum in any fixed \(C^{2,\alpha_0}\) topology is also a local minimum in this topology. 
\end{remark}

Let us briefly compare this problem with the classical question concerning optimal domains for the first Dirichlet eigenvalue of the Laplacian. If \(\mu_{\mathrm D,1}(\Omega)\) denotes the first eigenvalue of \(-\Delta\) with zero boundary values and \(B\) is a ball of volume \(\Vol(\Omega)\), the Faber--Krahn inequality gives \(\mu_{\mathrm D,1}(\Omega)\geq\mu_{\mathrm D,1}(B)\), with equality only for balls among smooth domains
\cite{Faber,KrahnDisk,KrahnBall}. The proof by Schwarz symmetrization preserves the \(L^2\) norm of a trial function and decreases its Dirichlet energy. Brasco, De Philippis and Velichkov
\cite{BDV} quantified the eigenvalue deficit by a sharp bound in terms of the volume of the symmetric difference from the closest ball of the same volume. 

In this article we are interested in the natural question whether a smooth axisymmetric domain can be a local minimum (under volume-preserving deformations) for the first positive curl eigenvalue.  Cantarella, DeTurck, Gluck and Teytel \cite{CDGTspectrum}  computed the curl spectrum on balls and solid tori and    conjectured that optimizer can be viewed as an extreme apple-shaped domain or a solid torus whose central hole closes at one point. 
Enciso and Peralta-Salas \cite{EPS} proved non-existence results of axisymmetric optimal domains under some geometric constraints.  For fixed  H\"older exponent \(\alpha_0\in(0,1)\), they excluded locally optimal \(C^{2,\alpha_0}\) domains 
meeting the rotation axis. Away from the axis, their results also excluded the cases
that the boundary and its set of points closest to the axis are both connected. 
Gerner \cite{Gerner} further proved simplicity of $\lambda_1(\Omega)$ for optimal domains and obtained an obstruction for axisymmetric domains with
disconnected boundary under a comparison of meridional arc lengths. For smooth axisymmetric domains without any restrictions, the existence or non-existence of optimal domains remains unknown. Enciso, Gerner and Peralta-Salas \cite{EGPS} proved the existence of optimal domains among bounded convex domains of fixed volume. Their admissible perturbations must preserve convexity. 

Another progress was made by Greilhuber and Kepplinger \cite{GK}, who developed a perturbation theory for the curl operator under general Lagrangian boundary realization. They obtained analytic eigenvalue branches, a first variation Hadamard type formula, and the simplicity and constant boundary norm of a local optimal domain; see Section~ \ref{sec:spectral} for more details. 

In order to present our results, let us introduce some notation. Without loss of generality, we choose the \(z\)-axis as the
rotation axis. In cylindrical coordinates, \(r>0\) is the distance to this axis, \(z\) is the axial coordinate, and \(\theta\in S^1:=\mathbb R/(2\pi\mathbb Z)\) is the angular
coordinate. For a smooth bounded planar domain \(D\Subset\{(r,z):r>0\}\), where \(\Subset\) means proper inclusion, set
\begin{equation}\label{eq:OmegaD-intro}
 \Omega_D=\{(r\cos\theta,r\sin\theta,z):(r,z)\in D,
                       \ \theta\in\mathbb R/(2\pi\mathbb Z)\}.
\end{equation}
We call \(D\) the meridional section and write \(m\) for the number of its boundary components.

Our first main result is the non-existence of smooth axisymmetric local optimal domains, without any additional assumptions. 
\begin{maintheorem}\label{thm:all-axis}
No smooth axisymmetric bounded domain in \(\R^3\) is a local optimal domain for
the first positive (flux-free) curl eigenvalue \(\lambda_1\).
\end{maintheorem}

The proof of this theorem is divided in two separate cases: the case of a simply connected meridional section and the case of a multiply connected meridional section. For the simply connected case, we have  
\begin{maintheorem}\label{thm:simply}
Let \(D\Subset\{(r,z):r>0\}\) be bounded, smooth and simply connected. Then \(\Omega_D\) is not a local optimal domain for \(\lambda_1\).
 
\end{maintheorem}

Let us sketch the strategy of the proof. 
Write \(\lambda=\lambda_1(\Omega_D)\) and choose its eigenfield \(u\) with \(\int_{\Omega_D}|u|^2\dd x=1\). 
Define the stream function
\(\psi=ru_\theta/\lambda\), where \(u_\theta\) is the angular component of $u$,
and write
\[
 L=\partial_{rr}+\partial_{zz}-r^{-1}\partial_r,\qquad
 q=N\cdot\nabla_{r,z}\psi,\qquad
 \psi_{NN}=N^{\mathsf T}(D^2\psi)N .
\]
Here \(N=(N_r,N_z)\) is the outward unit normal to \(\partial D\), \(\nabla_{r,z}\) and \(D^2\psi\) are the planar gradient and Hessian.
We first prove that \(\lambda^2\) is not an eigenvalue of the
Dirichlet realization of \(-L\), by differentiating the curl
eigenbranch along volume-preserving paths. Thus  for \(f\in H^{1/2}(\partial D)\), the weighted Poisson equation \((L+\lambda^2)\mathcal E_\lambda f=0\) with
\(\mathcal E_\lambda f=f\) on \(\partial D\) has a unique solution.
This implies that we can define a weighted Dirichlet-to-Neumann bilinear form as 
\[
 \mathfrak D_\lambda(f,g)
 =\int_{\partial D}\frac{f\,N\cdot\nabla_{r,z}\mathcal E_\lambda g}{r}\dd s
 \qquad\text{for any smooth functions }f,g \text{ on } \partial D.
\]
Here \(\dd s\) denotes the arclength. Based on this, for a smooth normal perturbation \(h\) of the boundary with \(\int_{\partial D}rh\dd s=0\),
we obtain the scalar second order Hadamard formula
\[
 \lambda_1''(0)=4\pi\lambda
 \left\{\mathfrak D_\lambda(qh,qh)
 +\int_{\partial D}
       \left(cN_r-\frac{q\psi_{NN}}r\right)h^2\dd s\right\},
 \qquad c=\frac1{3\Vol(\Omega_D)} .
\]
Finally, at a point closest to the axis, \(q=0\) and \(N_r=-1\).
This enables us to construct axisymmetric boundary perturbations $ h_\varepsilon $ such that $ \lambda_1''(0) $ is negative, thus yielding a contradiction with local minimality.

For the multiply connected case, we have
\begin{maintheorem}\label{thm:main}
Let \(D\Subset\{(r,z):r>0\}\) be bounded and smooth, with
\(m\ge2\) boundary components. Then \(\Omega_D\) is not a local optimal domain of \(\lambda_1\).
\end{maintheorem}

In fact, we can get a stronger result. Since an inner boundary curve of the section generates a cavity under rotation, let us directly consider general domains with cavities. Our second main result is the non-existence of smooth local optimal domains with cavities, without any axisymmetry assumption.

\begin{maintheorem}\label{thm:cavities}
If a smooth bounded domain \(\Omega\subset\R^3\)
has a bounded connected component of
\(\R^3\setminus\overline\Omega\), it is not a local optimal domain of \(\lambda_1\). Consequently every smooth local optimal domain has connected boundary.
\end{maintheorem}

Theorem \ref{thm:main} is a special case of Theorem \ref{thm:cavities}. The strategy of proof of Theorem \ref{thm:cavities} is as follows. Suppose that a smooth domain with a cavity is a local optimal domain. From \cite{GK}, its first eigenvalue is simple and its normalized eigenfield \(u\)
has constant boundary norm.   Set \(\lambda=\lambda_1(\Omega)\), and \(U=u|_\Sigma\). For a smooth normal speed \(h\) with \(\int_\Sigma h\dd\sigma=0\),
we can take a  volume-preserving path \(\Phi_t\) whose initial velocity is
\(X=\partial_t\Phi_t|_{t=0}\), with \(X=hn\) on \(\Sigma\).  Analytic branch results of \cite{GK} then show the existence of $ (\lambda_t,u_t) $ with $ (\lambda_t,u_t)|_{t=0}=(\lambda, u) $. Define the material derivative and the Eulerian derivative of $ u_t $ at $ t=0 $ as 
\[
 \dot u^{\mathrm{mat}}
 =\left.\frac{\dd}{\dd t}\right|_{t=0}(u_t\circ\Phi_t),
 \qquad v_h=\dot u^{\mathrm{mat}}-(X\cdot\nabla)u .
\]
Let \(\II\) be the second fundamental form of $ \Sigma $, that is,
\(\II(\tau_1,\tau_2)=((\tau_1\cdot\nabla)n)\cdot\tau_2\)
for tangent vectors $\tau_1,\tau_2$. The key step is to derive the second order Hadamard formula  
\[
 Q(h):=\lambda_1''(0)
 =2\lambda\int_\Sigma\II(U,U)h^2\dd\sigma
       -2\lambda\int_\Sigma h\,U\cdot v_h\dd\sigma .
\]
Based on this, we can construct perturbations $ h_k $  supported on the set \(\{p\in\Sigma\mid\II(U,U)(p)<0\}\), such that $  Q(h_k)<0 $ for $ k $ sufficiently large. Notice that cavities of the domain guarantee that the set \(\{p\in\Sigma\mid\II(U,U)(p)<0\}\) is non empty.  
For a fixed sufficiently large \(k\), the fixed-volume path has
smaller first  curl eigenvalue for all sufficiently small nonzero $ t $, contradicting local minimality.

\begin{remark}
Let us comment on the regularity assumption. Enciso and Peralta-Salas \cite{EPS} work with \(C^{2,\alpha_0}\) boundaries, whereas our main theorem assumes \(C^\infty\) boundaries. At the former regularity, the normal is \(C^{1,\alpha_0}\), the second fundamental form is \(C^{0,\alpha_0}\), and the eigenfields used in their argument are \(C^{1,\alpha_0}\) up to the boundary. Thus the supporting-ball argument and the sign of \(\II(U,U)\) as in Section \ref{sec:cavity} still make sense. The scalar
Dirichlet problem, its Fredholm alternative, and the weak Dirichlet-to-Neumann form also admit formulations at this regularity. These facts make an extension plausible.  
To obtain the full \(C^{2,\alpha_0}\) statement one must justify the corresponding finite-regularity spectral differentiation with all relative flux constraints, prove the second-variation identity in trace spaces where its terms are continuous, and replace the smooth oscillatory construction by admissible   perturbations with the same vanishing response.  
For example, the smooth boundary theorem of \cite{GK} used here cannot simply be invoked on a \(C^{2,\alpha_0}\) domain. 
We therefore retain the smooth hypothesis 
in this paper.
\end{remark}

Let us briefly comment on the optimal domains problem for the first positive Amp\`erian curl eigenvalue. The corresponding Amp\`erian curl operator uses the same differential expression, but with a different boundary condition. Its first positive eigenvalue will be denoted by \(\lambda_1^{\mathrm A}(\Omega)\).
For a smooth field \(b\), the Amp\`erian realization \(\curl_{\mathrm A}\) requires \(b\) to be divergence-free, tangential and satisfy some boundary condition, that is, \(\diver b=0\), \(b\cdot n=0\), and
\[
 \int_\gamma b\cdot\dd\ell=0
 \quad\text{for every closed curve }\gamma\subset\Sigma
 \text{ homologous to zero in }\mathbb R^3\setminus\Omega ,
\]
where \(\dd\ell\) is the oriented line element. Its compact self-adjoint inverse can be defined  on \(\B(\Omega)\), see \cite[Section 1]{PPP}. For \(b\in\B(\Omega)\), we define the Biot--Savart potential and helicity by
\[
 \operatorname{BS}_\Omega b(x)
 =\frac1{4\pi}\int_\Omega
      \frac{b(y)\times(x-y)}{|x-y|^3}\dd y,\qquad
 \mathcal H_\Omega(b)=\int_\Omega b\cdot\operatorname{BS}_\Omega b\dd x .
\]
Then \(\mathcal H_\Omega(b)=\langle\curl_{\mathrm A}^{-1}b,b\rangle\). Thus from the perspective of variation, \((\lambda_1^{\mathrm A})^{-1}\) is the maximal helicity of a unit-energy tangent divergence-free field. Cantarella, DeTurck, Gluck and Teytel \cite{CDGTisoperimetric} formulated the associated optimal domain problem and showed that a smooth optimum has constant nonzero boundary speed and toroidal boundary components. Peralta-Salas, Perrella and Pfefferl\'e \cite{PPP} proved that symmetry breaking may happen, that is, on some solid tori the first Amp\`erian eigenfield is no longer axisymmetric, although the domains are.  
Gerner \cite{GernerBall} established existence under a prescribed uniform ball condition, and \cite{GernerHelicity} derived further geometric obstructions to global optimality, excluding broad classes of solid tori. However, it is still unknown whether there exists an axisymmetric optimal domain for the first positive eigenvalue of the Amp\`erian curl operator.

The   Amp\`erian optimal domain problem also raises questions about singular limits. Cantarella and coauthors \cite[Section M]{CDGTisoperimetric} suggested a pinched limiting domain, obtained by pressing the two polar parts of the boundary together, and gave some numerical results. 
These questions connect the boundary instability proved here with the search for optimal domains beyond the smooth class. The problem of optimal domain singular limits for both Amp\`erian curl and flux-free curl are still unknown. 
 
The structure of this paper is as follows. Section~\ref{sec:spectral} contains definitions and the preliminary
results used in the subsequent sections. Section~\ref{sec:sc} proves the
simply connected meridional case. Section~\ref{sec:cavity} proves
the characteristic instability criterion and excludes general cavities.
Section~\ref{sec:multi} proves multiply connected meridional sections
and combines the two meridional cases to prove
Theorem~\ref{thm:all-axis}. The Appendices give the analytic and spectral details used in the proofs.

\section{Definitions and preliminary results}\label{sec:spectral}

Throughout the rest of the paper, unless otherwise stated, we write \(\lambda=\lambda_1(\Omega)\),
choose a real normalized eigenfield \(u\) with \(\int_\Omega|u|^2\dd x=1\),
and denote its boundary trace by \(U=u|_\Sigma\).

\subsection{Some geometric and analytic notations}

As usual, for a vector field \(v\) in $\Omega$, \(\|v\|_{L^2}^2=\int_\Omega|v|^2\dd x\) and
\(\|v\|_{H^1}^2=\int_\Omega(|v|^2+|\nabla v|^2)\dd x\). Here \(|\nabla v|^2=\sum_{i,j=1}^3|\partial_i v_j|^2\).
The spaces \(H^j\), for integer \(j\geq0\), similarly require all weak derivatives up to order \(j\) to be square integrable. Fractional and negative surface norms are defined below.

For vector fields \(a,v\), we write the directional derivative as \((a\cdot\nabla)v\). 
The Jacobian matrix of \(X\) is denoted by \(DX\), and we define
\((DX)v=(v\cdot\nabla)X\). For real fields, \(\langle v,w\rangle=\int_\Omega v\cdot w\dd x\).
The trace \(\operatorname{Tr}v=v|_\Sigma\) is the boundary restriction
for smooth fields.

The surface measure is denoted by \(\dd\sigma\).
For tangent vectors \(\tau_1,\tau_2\in T_x\Sigma\), where \(T_x\Sigma\) is the tangent space at \(x\in\Sigma\), the second fundamental form \(\Pi:T_x\Sigma\times T_x\Sigma\to \mathbb{R}\) is defined by
\begin{equation}\label{eq:II}
 \II(\tau_1,\tau_2):=((\tau_1\cdot\nabla)n)\cdot\tau_2.
\end{equation}
An outward oriented sphere has positive second fundamental form. On an inner boundary, \(n\) points into the cavity.
Constants \(C\) in estimates may change from line to line.

\subsubsection*{Surface derivatives}
Here \(I\) denotes the identity matrix on \(\mathbb R^3\). For a scalar function \(f\) on \(\Sigma\), its surface gradient is
\[
\nabla_\Sigma f:=(I-n\otimes n)\nabla\widetilde f,
\]
where \(\widetilde f\) is any smooth extension of \(f\), and 
\((n\otimes n)a=(n\cdot a)n\). Notice that the formula projects the classical 3-dimensional derivative into the tangent plane and the definition is independent of the extension. For a tangent vector \(\tau\), \(\tau\cdot\nabla_\Sigma f\) is its directional derivative on the surface. 
For a tangent field \(W\), we define
\[
\diver_\Sigma W:=\sum_{j=1}^2
          e_j\cdot((e_j\cdot\nabla)W),
\]
where \(e_1,e_2\) is any local orthonormal tangent frame. This operator does not depend on the chosen frame. The product rule and the surface integration-by-parts formula are the following
\begin{align*}
\diver_\Sigma(fW)&=W\cdot\nabla_\Sigma f+f\diver_\Sigma W,\\
\int_\Sigma f\diver_\Sigma W\dd\sigma
 &=-\int_\Sigma \nabla_\Sigma f\cdot W\dd\sigma.
\end{align*}
There is no boundary term because each component of \(\Sigma\) is a closed surface.

\subsubsection*{Fractional and negative surface norms}

For norms on the fixed compact surface \(\Sigma\), we use the following equivalent spectral definition. The surface Laplacian is \(\Delta_\Sigma=\diver_\Sigma\nabla_\Sigma\).
To make the fractional and negative norms explicit, we choose an orthonormal basis \(\phi_\ell\) of \(L^2(\Sigma;\mathbb R)\) satisfying \(-\Delta_\Sigma \phi_\ell=\rho_\ell \phi_\ell\), with \(\rho_\ell\geq0\). For smooth \(f\), we write
\(f_\ell=\int_\Sigma f\phi_\ell\dd\sigma\) and define
\[
\norm{f}_{H^s(\Sigma)}^2
  : =\sum_\ell(1+\rho_\ell)^s|f_\ell|^2.
\]
These norms agree with the chart definitions of Sobolev norms up to fixed constants.
For \(s>0\), \(H^{-s}\) is the dual of \(H^s\), with norm defined by 
\[
\norm{f}_{H^{-s}}
 :=\sup_{0\neq\varphi\in H^s}
  \frac{|\langle f,\varphi\rangle_{-s,s}|}{\norm{\varphi}_{H^s}},
\]
where, for smooth functions, the pairing is
\(\langle f,\varphi\rangle_{-s,s}=\int_\Sigma f\varphi\dd\sigma\).

The trace theorem and the compactness theorem that we shall use in different parts of this work are
\[
\|\operatorname{Tr}v\|_{H^{1/2}(\Sigma)}\leq C\|v\|_{H^1(\Omega)},
\qquad H^1(\Omega)\hookrightarrow L^2(\Omega)\text{ compact}.
\]
On a two-dimensional compact surface,
\(H^{1/2}\hookrightarrow L^4\) continuously. These standard facts on Sobolev spaces can be found in
\cite{Adams,McLean}.

A deformation \(\Phi_t\) is a family of smooth embeddings of one fixed neighborhood of \(\overline\Omega\), with \(\Phi_0=\mathrm{id}\). We will use the notations
$$\Omega_t:=\Phi_t(\Omega),\quad \Sigma_t:=\partial\Omega_t=\Phi_t(\Sigma),\quad \dot{\Phi}_s:=\partial_t\Phi_t|_{t=s},\quad h:=\dot{\Phi}_0\cdot n  \ \text{on}\    \Sigma,\quad \text{and}\  J_t:=\det D\Phi_t.$$ 
 Thus \(h\) is the ``normal speed of the deformation'', and \(J_t\) the volume Jacobian.

For a simple first eigenvalue, we define a stationary domain as follows:
\begin{definition}
We say that \(\Omega\) is a  $stationary$ domain, if the first derivative of \(\lambda_1\) 
along every smooth deformation of $\Omega$ with volume exactly Vol\((\Omega)\) is zero.
\end{definition}
It is obvious that any local optimal domain must be stationary.   
If \(\Omega\) is a local optimal domain, then the second derivative of \(\lambda_1\)  along   a volume-preserving deformation $ \Phi_t $  must be non-negative for all such deformation.

\subsection{The zero-flux decomposition}\label{subsec:zero-flux decomposition}

The real first homology space \(H_1(\Omega;\mathbb R)\) consists of one-dimensional cycles
modulo boundaries. Its dimension is the first Betti number
\(b_1(\Omega)\), which is also equal to the dimension of the space of harmonic fields \(\dim\HN(\Omega)\). Set
\(d_{\rm top}:=b_1(\Omega)\), and fix an
\(L^2\)-orthonormal basis \(H_1,\ldots,H_{d_{\rm top}}\) of \(\HN(\Omega)\). The relative Hodge decomposition is
\begin{equation}\label{eq:hodge}
\B(\Omega)=\K(\Omega)\mathbin{\oplus^\perp}\HN(\Omega).
\end{equation}
We refer to  Appendix \ref{app:estimates-hodge} for more details.

We will use in several proofs the following standard analytic theory: relative Hodge decomposition, the  div--curl estimates, compact-resolvent self-adjointness of \eqref{eq:GY}, Sobolev trace and compactness theorems, and elliptic regularity for the div--curl problem. References are \cite{HKT,Schwarz,YG} and
\cite[Sections 2--3]{GK}. In particular, for domains with smooth boundary we have the estimate
\begin{equation}\label{eq:regularity}
\norm{w}_{H^{s+1}}\leq C_s\bigl(
\norm{\curl w}_{H^s}+\norm{\diver w}_{H^s}
+\norm{w\cdot n}_{H^{s+1/2}(\Sigma)}+\norm{w}_{L^2}\bigr),
\end{equation}
for any integer \(s\geq0\) and vector field $w$. In particular, it implies that the eigenfields of \eqref{eq:GY} are smooth.

\subsection{The results of Enciso and Peralta-Salas}
Let us summarize some results in \cite{EPS} that will be important in this article. Let \(D\Subset\{r>0\}\) be the section with smooth connected boundary, so that \(D\) is simply connected and \(\Omega_D\) is a solid torus. The cylindrical orthonormal frame is
\begin{equation}\label{ax:frame}
 e_r=(\cos\theta,\sin\theta,0),\qquad
 e_\theta=(-\sin\theta,\cos\theta,0),\qquad e_z=(0,0,1).
\end{equation}
For a smooth axisymmetric eigenfield \(u\), write \((u_r,u_\theta,u_z)=(u\cdot e_r,u\cdot e_\theta,u\cdot e_z)\). In this frame we take \(\Omega=\Omega_D\),   \(\lambda=\lambda_1(\Omega_D)>0\) and   \(u\in\mathcal D(A_{\Omega_D})\) satisfying
\(\curl u=\lambda u\) and \(\int_{\Omega_D}|u|^2\dd x=1\). Define its stream function by \(\psi=ru_\theta/\lambda\). On the planar boundary let \(N=(N_r,N_z)\) be the outward unit
normal, \(T=(-N_z,N_r)\) be the   unit tangent, and \(\dd s\) the arclength measure.
Set $$q:=\partial_N\psi=\nabla\psi\cdot N,$$
where \(\nabla\) is the planar gradient, and define
\begin{equation}\label{eq:disk-operator}
 L:=\partial_{rr}+\partial_{zz}-\frac1r\partial_r
   =r\diver_{r,z}\!\left(\frac1r\nabla\,\cdot\,\right).
\end{equation}

Then the curl eigenfield equation can be reduced to a scalar elliptic PDE on the section $D$ as follows:
\begin{proposition}[\cite{EPS}]
\label{pre:disk-system}
There is a real constant \(\kappa\) such that 
\begin{equation}\label{eq:disk-stream}
 u=\frac1r\bigl(-\psi_z e_r+\lambda\psi e_\theta+\psi_r e_z\bigr),
\end{equation}
and the scalar function satisfies
\begin{equation}\label{eq:disk-system}
 \begin{gathered}
 (L+\lambda^2)\psi=0\quad\text{in }D,\qquad
 \psi=\kappa\quad\text{on }\partial D,\\
 \int_D\frac{\psi}{r}\dd r\dd z=
 \int_{\partial D}\frac q r\dd s=0.
 \end{gathered}
\end{equation}
If in addition \(\lambda_1(\Omega_D)\) is simple and
\(\Omega_D\) is stationary, then \(\kappa\neq 0\) and 
\begin{equation}\label{eq:disk-overdetermined}
 q^2+\lambda^2\kappa^2=cr^2\quad\text{on }\partial D,
 \qquad c=\frac1{3\Vol(\Omega_D)}>0.
\end{equation}
\end{proposition}
The first integral in system \eqref{eq:disk-system} is the zero-flux condition. The second follows from the elliptic PDE and the divergence theorem.
The boundary identity \eqref{eq:disk-overdetermined} is an additional
stationarity condition.
More generally, in Appendix~\ref{app:axis-stream} we derive an elliptic boundary value problem for the stream function $ \psi $ when $D$ has \(m\) boundary curves.

For a connected boundary, the balance in system \eqref{eq:disk-system} forces \(q\) to vanish at some point on $ \Sigma $. Equation~\eqref{eq:disk-overdetermined} then identifies its zero set with the points closest to the rotation axis. Enciso and Peralta-Salas use the connectedness of that zero set to
contradict the required change of sign of \(q\) \cite[Section 3]{EPS}. Their geometric obstruction, including domains which meet the axis, is stated next with its original hypotheses. In the following proposition, local optimality is understood with respect to \(C^{2,\alpha_0}\)-small volume-preserving domain perturbations, with the exponent \(\alpha_0\in(0,1)\) fixed. We  summarizes the statements in \cite[Proposition 2.1, Corollary 2.3 and Theorem 1.2]{EPS} as follows. 

\begin{proposition}[\cite{EPS}]
\label{pre:EPS}
Let \(\Omega\subset\mathbb R^3\) be a bounded domain with \(C^{2,\alpha_0}\) boundary.
\begin{enumerate}[label=\textup{(\roman*)},leftmargin=2em]
\item If \(\Omega\) is locally optimal for the first positive GY flux-free curl eigenvalue, then every  
eigenfield has a positive constant pointwise norm on $\partial\Omega$, with the same constant on all boundary components. Each boundary component is a torus, and the boundary integral curves of the eigenfield are geodesics for the induced metric.
\item Suppose that \(\Omega\) is axisymmetric about the \(z\)-axis. We denote the set of innermost points of $\Sigma$ as 
\[
 \mathcal R_\Omega=\{x\in\Sigma:r(x)=\min_{\overline\Omega}r\}.
\]
If \(\min_{\overline\Omega}r=0\), or if \(\min_{\overline\Omega}r>0\) and both
\(\Sigma\) and \(\mathcal R_\Omega\) are connected, then \(\Omega\) is not locally optimal for the first curl eigenvalue.
\end{enumerate}
\end{proposition}

\subsection{Spectral perturbation and the first Hadamard variation}\label{subsec:GK}
In this subsection we do not assume that the domain is axisymmetric.
Greilhuber and Kepplinger \cite[Lemma 3.1 and Corollary 3.2]{GK} proved analytic dependence of the resolvent and one-parameter eigenbranches for the curl operator with a transported real Lagrangian boundary condition, in the smooth setting. We explain why this perturbation theory can apply to the  flux-free
operator \(A_\Omega\) used here. In the orthogonal decomposition \eqref{eq:hodge}, we extend \(A_\Omega\) to \(\B(\Omega)\) by zero on
\(\HN(\Omega)\), that is,
\[
 C_\Omega:=A_\Omega\oplus0,\qquad
 \mathcal D(C_\Omega):=\mathcal D(A_\Omega)\oplus\HN(\Omega).
\]
So its nonzero eigenvalues and eigenspaces are exactly those of \(A_\Omega\) and the added summand is its harmonic kernel. For a smooth manifold \(M\), we write \(H^1_{\rm dR}(M;\R)\) for closed real one-forms modulo differentials of smooth functions. We identify the cohomology of \(\Omega\) with that of its closure, so that restriction to the boundary is defined. Let \(j:\Sigma\hookrightarrow\overline\Omega\) be the inclusion and set
\begin{equation}\label{pre:boundary-lagrangian}
 L_\Omega=\operatorname{im}\bigl(
 j^*:H^1_{\rm dR}(\Omega;\R)
           \longrightarrow H^1_{\rm dR}(\Sigma;\R)\bigr).
\end{equation}
Here \(j^*\) restricts a form to tangent vectors of the boundary, and \(\operatorname{im}\) denotes the image  of \(j^*\). Then the subspace \(L_\Omega\) is Lagrangian, since its elements pair to zero
under the integral of their wedge product, and its dimension is half that of the boundary cohomology space. Lemma~\ref{lem:isotropy} proves that a domain diffeomorphism transports \(L_\Omega\) to the subspace of the image domain. Proposition~\ref{pre:realization} identifies \(C_\Omega\) with the real Lagrangian curl realization having this boundary subspace. Thus both the operator and the moving boundary condition satisfy the hypotheses of \cite{GK}. Since the extra harmonic kernel does not affect an isolated nonzero spectrum,  the spectral theory in \cite{GK} can  be applied to the eigenvalue problem of the curl operator $A_\Omega$. Their proofs are given in Appendix~\ref{app:realization}. We use this identification for the eigenbranches below and, through them, for the first and second Hadamard derivatives.

From the classical analytic branch theory, there exists an eigenfield branch \(u_t\) such that \(u_t\circ\Phi_t\) is
analytic with values in \(L^2(\Omega)\), see also \cite[Lemma~3.1 and Corollary~3.2]{GK}. Actually, the eigenvalue branches provided by this identification can be differentiated in $ H^1 $ norm that controls the norm of boundary trace. This is needed when differentiating the boundary integral in the second Hadamard formula.
\begin{proposition}\label{lem:analytic}
Suppose that \(\Phi_t\) is smooth in space and analytic in \(t\), with \(\Phi_0=\mathrm{id}\). Near a simple
nonzero eigenvalue there is a real
normalized eigenfield branch \(u_t\) such that \(u_t\circ\Phi_t\) is
analytic with values in \(H^1(\Omega)\).
If \((t,x)\mapsto\Phi_t(x)\) is smooth, the simple nonzero eigenvalue and its normalized pulled-back eigenfield are \(C^1\) in \(t\), with the eigenfield considered in \(H^1(\Omega)\).
\end{proposition}
\begin{proof}
	See Appendix~\ref{app:variation}.
\end{proof}
 
\begin{remark}\label{rem:trace}
Write \(b_t=(u_t\circ\Phi_t)|_\Sigma\).
By Proposition~\ref{lem:analytic}, the trace theorem and the
two-dimensional embedding \(H^{1/2}(\Sigma)\hookrightarrow L^4(\Sigma)\),
\(t\mapsto b_t\) is differentiable in \(L^4(\Sigma)\).
The identity
\[
 \frac{|b_{t+s}|^2-|b_t|^2}{s}
 = (b_{t+s}+b_t)\cdot\frac{b_{t+s}-b_t}{s}
\]
and H\"older's inequality give convergence in \(L^2(\Sigma)\) to
\(2b_t\cdot\partial_t b_t\). This is the differentiability of the
boundary norm used in the second variation.
\end{remark}

This guarantees that we can define derivatives at fixed physical points.
\begin{lemma} 
\label{lem:eulerian-pullback}
Let \(\Phi_t\) be a smooth family of embeddings with \(\Phi_0=\mathrm{id}\) and velocity \(X=\dot\Phi_0\). Suppose that \(f_t\circ\Phi_t\) is differentiable in \(H^1(\Omega)\) at zero and that \(f_0\) is smooth. The functions \(f_t\) may be scalar or vector valued. Then for every open set
\(\mathcal O\Subset\Omega\), as $ t\to0 $
\begin{equation}\label{eq:eulerian-quotient}
 \frac{f_t-f_0}{t}\longrightarrow
 \left.\frac{d}{dt}\right|_{t=0}(f_t\circ\Phi_t)-(X\cdot\nabla)f_0
       \quad\hbox{in }H^1(\mathcal O).
\end{equation}
The same assertion holds for the planar meridional embeddings.
\end{lemma}
\begin{proof}
See Appendix~\ref{app:variation}.
\end{proof}

The first Hadamard formula below is the simple-eigenvalue case of \cite[Theorem 4.1]{GK}. We state it at a variable time because its derivative will give the second Hadamard variation.
The first-order minimizing conditions are recalled from \cite[Theorem 1.2 and Section 6]{GK}.  
Their normalization and the stationarity criterion are verified there.

\begin{proposition}[\cite{GK}]
\label{prop:Hadamard-time}
Let \((t,x)\mapsto\Phi_t(x)\) be a smooth diffeomorphism with \(\Phi_0=\mathrm{id}\).
Suppose that
\(\lambda_1(\Omega)\) is simple. After restricting to a sufficiently
small interval about zero, we denote 
\(\lambda(t)=\lambda_1(\Omega_t)\) and choose a real eigenfield
\(u_t\in\mathcal K(\Omega_t)\) with
\[
 \curl u_t=\lambda(t)u_t,\qquad
 \int_{\Omega_t}|u_t|^2\dd x=1,
\]
whose pullback has the regularity in Proposition~\ref{lem:analytic}.
Let \(n_t\) be the normal pointing out of \(\Omega_t\), and let
\(\dd\sigma_t\) be surface measure on \(\Sigma_t\). Define the
velocity at a point of the moving domain and its normal component by
\[
 W_t=\dot\Phi_t\circ\Phi_t^{-1},\qquad
 h_t=W_t\cdot n_t\quad\hbox{on }\Sigma_t.
\]
Then \(\lambda(t)\) remains simple, and at every time in this interval we have
\begin{equation}\label{eq:Hadamard-time}
 \lambda'(t)=-\lambda(t)
       \int_{\Sigma_t}h_t|u_t|^2\dd\sigma_t.
\end{equation}
In particular, \(W_0=X\) and \(h_0=h\), so the initial derivative at $t=0$ is
\(\lambda'(0)=-\lambda(0)\int_\Sigma h|u_0|^2\dd\sigma\).
\end{proposition}
\begin{proof}
We give a sketch of proof in Appendix \ref{app:variation} for completeness.
\end{proof}

At a local optimum, based on the first-variation formula Proposition \ref{prop:Hadamard-time} we can obtain pointwise boundary conditions and rules out multiplicity.

\begin{proposition}[\cite{GK}]\label{prop:first}
At a smooth local optimal domain, \(\lambda_1\) is simple and its
normalized eigenfield satisfies
\begin{equation}\label{eq:c}
|U|^2=c=\frac1{3\Vol(\Omega)}\quad\hbox{on all of }\Sigma.
\end{equation}
For a simple first eigenvalue, a stationary domain also implies that  \(|U|^2\) is constant on $ \Sigma $ with value \eqref{eq:c}.
\end{proposition}
\begin{proof}
For the sketch of proof, see Appendix \ref{app:variation}.
\end{proof}
The common constant in \eqref{eq:c} enters the calculations of the second-order Hadamard formulas in both Section \ref{sec:sc} and Section \ref{sec:cavity}. In the meridional problem it gives a relation between the boundary trace and normal derivative of the stream function. In the cavity problem it makes \(U\) a nowhere vanishing boundary field.

\addtocontents{toc}{\protect\setcounter{tocdepth}{2}}
\section{Axisymmetric domains with a simply connected meridional section}\label{sec:sc}

Now we prove Theorem~\ref{thm:simply}.  The idea is to construct an axisymmetric deformation  that can make the second-order local variation become negative. This  deformation is composed of a boundary bump and a compensating volume correction. Notice that Enciso and Peralta-Salas \cite{EPS} excluded locally optimal  domains 
meeting the rotation axis. Accordingly, throughout this section we take \(D\Subset\{r>0\}\), and we assume that $D$ simply connected.  Suppose, for a contradiction, that \(\Omega_D\) is a   local optimal domain. Proposition~\ref{pre:EPS} then gives a simple first positive curl eigenvalue \(\lambda\) and a normalized  eigenfield \(u\).

It is straightforward to check that the simplicity of the eigenvalue guarantees that the eigenfield inherits the rotational symmetry. More precisely,  if for a rotation \(R_\theta\) about the axis, we denote its action on fields as
\[
 (R_\theta)_*u(x):=R_\theta u(R_\theta^{-1}x),
\]
we have that $(R_\theta)_*u=u$.

We use cylindrical coordinates, the scalar system \eqref{eq:disk-system} and the boundary identity \eqref{eq:disk-overdetermined} of Proposition~\ref{pre:disk-system}. For the chosen tangent,
\(\partial_s r=T\cdot\nabla_{r,z}r=-N_z\). Rotation of an arclength parametrization of \(\partial D\) gives
\begin{equation}\label{sc:surface-measure}
 \int_{\partial\Omega_D}\vartheta\dd\sigma
   =2\pi\int_{\partial D}r\vartheta\dd s
 \quad\text{for any axisymmetric function }\vartheta.
\end{equation}

\subsection{Volume-preserving paths and the scalar derivative}

A smooth function \(h\) on \(\partial D\) is regarded as an axisymmetric normal speed on \(\partial\Omega_D\).  By \eqref{sc:surface-measure}, its first volume variation is
\begin{equation}\label{sc:volume-tangent}
 \int_{\partial\Omega_D}h\dd\sigma
       =2\pi\int_{\partial D}rh\dd s.
\end{equation}
\Needspace{18\baselineskip}
\begin{samepage}
The zero mean in equation \eqref{sc:volume-tangent} constrains only the derivative at zero. We realize any such a speed by a path of constant volume, so the derivative of the volume will vanish at every time
when we differentiate the first variation. Set $V=\Vol(\Omega_D)$. 

\begin{lemma}\label{sc:path}
For every \(h\in C^\infty(\partial D)\) satisfying
\begin{equation}\label{sc:volume-constraint}
 \int_{\partial D}rh\dd s=0,
\end{equation}
there are axisymmetric embeddings \(\Phi_t\), smooth in space and analytic in the parameter \(t\), such that
\[
 \Phi_0=\operatorname{id},\qquad
 \Vol (\Phi_t(\Omega_D))=V,\qquad
 \dot\Phi_0=hn\quad\hbox{on }\partial\Omega_D.
\]
Moreover, they may be chosen without an azimuthal component.  They then induce meridional diffeomorphisms \(\Xi_t:D\to D_t\) whose initial boundary velocity is \(hN\).
\end{lemma}
\end{samepage}

\begin{proof}
We extend \(hn\) from the boundary to a smooth axisymmetric vector field \(X\) in a neighborhood of \(\overline\Omega_D\), with no azimuthal component.  
For example, at a point of the form \(y+\delta n(y)\) in the tubular neighborhood, we extend \(hn\) by the value \(h(y)n(y)\) times a smooth function of the signed distance \(\delta\) that equals one at zero and vanishes near the ends of the tube. So the normal \(n(y)\) has no angular component, and the displacement along it keeps the angular coordinate fixed. We also extend \(X\) by zero outside the tube. Then \(X\) is globally smooth and its derivative is bounded. For \(|t|\sup|DX|<1\), using the reverse triangle inequality and the Lipschitz bound on \(X\) , we can prove that \(\widetilde\Phi_t(x)=x+tX(x)\) is injective, and \(I+tDX\) is invertible. Hence \(\widetilde\Phi_t\) is an embedding. Note that the volume
\(\widetilde V(t):=\Vol(\widetilde\Phi_t(\Omega_D))\) is analytic.  
From the divergence theorem and equation \eqref{sc:volume-constraint}, we have
\[
 \widetilde V'(0)
 =\int_{\Omega_D}\diver X\dd x
 =\int_{\partial\Omega_D}h\dd\sigma=0.
\]
Now we set
\[
 a_{\rm vol}(t)=\left(\frac{V}{\widetilde V(t)}\right)^{1/3},
 \qquad \Phi_t(x)=a_{\rm vol}(t)\widetilde\Phi_t(x).
\]
The positive real cube root is analytic near \(t=0\), and \(a_{\rm vol}(0)=1\),
\(a_{\rm vol}'(0)=-\widetilde V'(0)/(3V)=0\).  Thus the initial velocity is still \(X\), while the volume is exactly \(V\). Both the extension and the dilation in the construction of $\Phi_t$ commute with rotations and have no
azimuthal component.  Their quotient by rotations is the asserted family \(\Xi_t\), with boundary velocity \(hN\).
\end{proof}

Fix \(h\) and a path $ \Phi_t $. Proposition~\ref{lem:analytic} gives a real
normalized eigenbranch \((\lambda_t,u_t)\).  
The eigenvalue remains simple and remains the first positive eigenvalue for small \(t\).  Each deformed domain is axisymmetric, and hence \(u_t\) has rotational symmetry as well.  Define
\[
 \psi_t:=\frac r{\lambda_t}(u_t)_\theta,
 \qquad \widehat\psi_t:=\psi_t\circ\Xi_t.
\]
Tangency of \(u_t\) and connectedness of \(\partial D_t\) imply \(\psi_t=\kappa(t)\) on \(\partial D_t\) for some constant $ \kappa(t) $.   

We claim that \(\widehat\psi_t\) is analytic  in \(H^1(D)\) and  the boundary value \(\kappa(t)\) is differentiable. Notice that Proposition~\ref{lem:analytic} also shows the analyticity of the fixed-domain
eigenbranch in \(H^1(\Omega_D)\).  
The embeddings in Lemma~\ref{sc:path} preserve the angular coordinate.
So if we let the pulled-back stream function be
$
 \widehat\psi_t^\uparrow(x)
: =\frac{r(\Phi_t(x))}{\lambda_t}
                      \bigl(u_t(\Phi_t(x))\cdot e_\theta(x)\bigr),
$
where \(e_\theta\) is smooth on a neighborhood of
\(\overline\Omega_D\),  
then $ \widehat\psi_t^\uparrow  $ is analytic in \(H^1(\Omega_D)\) and $ \widehat\psi_t^\uparrow|_{D}=\widehat\psi_t $.  
This implies the analyticity of
\(\widehat\psi_t\) in \(H^1(D)\).  The bounded trace map takes it to
\(\kappa(t)\mathbf1\in H^{1/2}(\partial D)\).  Integrating this trace
over the fixed boundary proves that \(\kappa(t)\) is differentiable.

Define the the Eulerian derivative of $ \psi_t $ and the derivative of $ \kappa(t) $ as 
\begin{equation}\label{sc:scalar-derivative}
% X_D:=\dot\Xi_0,\qquad
 \varphi_h:=\left.\frac d{dt}\right|_{t=0}\widehat\psi_t
                  -\nabla\psi\cdot \partial_t\Xi_t|_{t=0},
 \qquad \beta_h:=\kappa'(0).
\end{equation}
Thus \(\varphi_h\) is  obtained by subtracting the displacement of the spatial argument from the material derivative, and belong to   \(H^1(D)\).

We give equations of the Eulerian derivative $ \varphi_h $.
\begin{lemma}\label{sc:linearized}
For every \(h\) satisfying equation \eqref{sc:volume-constraint} and every path $ \Phi_t(x) $,
\begin{equation}\label{sc:linearized-scalar}
 \lambda'(0)=0,\qquad
 (L+\lambda^2)\varphi_h=0\quad\hbox{in }D,\qquad
 \varphi_h=\beta_h-hq\quad\hbox{on }\partial D.
\end{equation}
Moreover, if we define the normal derivative and its material derivative as  \[q_t:=\partial_{N_t}\psi_t, \qquad \dot q_h:=\frac d{dt}\bigg|_{t=0}(q_t\circ\Xi_t),\]   
then
\begin{equation}\label{sc:q-material}
 \dot q_h=\partial_N\varphi_h+h\psi_{NN}. 
\end{equation}
\end{lemma}

\begin{proof}

For \(\mathcal O\Subset D\), Lemma~\ref{lem:eulerian-pullback}
applied to \(\Xi_t\) gives
\[
 \frac{\psi_t-\psi}{t}\longrightarrow\varphi_h
                       \quad\hbox{in }H^1(\mathcal O).
\]
The equations for the two stream functions $ \psi_t$ and $\psi $, evaluated on
this fixed set, have the exact difference
\[
 (L+\lambda^2)\frac{\psi_t-\psi}{t}
       =-\frac{\lambda_t^2-\lambda^2}{t}\psi_t.
\]
The left hand side converges in \(H^{-1}(\mathcal O)\), and the right hand side converges in \(L^2(\mathcal O)\). Its limit is
\[
 (L+\lambda^2)\varphi_h+2\lambda\lambda'(0)\psi=0.
\]
Since \(\mathcal O\) was arbitrary, this equation holds in the
distributional sense throughout \(D\).
The first conclusion proves the interior equation in system
\eqref{sc:linearized-scalar}.  On a material boundary point
\(x_t=\Xi_t(x)\in D_t\), one has \(\psi_t(x_t)=\kappa(t)\).
Differentiating its trace in \(H^{1/2}(\partial D)\) yields
\(\varphi_h+\nabla\psi\cdot hN=\beta_h\).  Since
\(\nabla\psi=qN\) on \(\partial D\), this proves the boundary equation.

The function \(\varphi_h\in H^1(D)\) solves a smooth uniformly elliptic equation
with smooth Dirichlet data.  By elliptic boundary regularity, we therefore get
\(\varphi_h\in C^\infty(\overline D)\). To prove the identity \eqref{sc:q-material}, it is noted that the normal trace $ q_t\circ \Xi_t $ is differentiable. Differentiating
\(q_t(x_t)=N_t(x_t)\cdot\nabla\psi_t(x_t)\) at $ t=0 $, we have
\[
 \dot q_h=\dot N\cdot\nabla\psi+
       \partial_N\varphi_h+N\cdot (\nabla^2\psi)\cdot(hN).
\]
By differentiating \(|N_t(x_t)|^2=1\) at $t=0$, we get \(\dot N\cdot N=0\).
Because \(\nabla\psi=qN\), the first term is zero. 
Combining this with   the definition of $\psi_{NN}$, that is, \(\psi_{NN}=N\cdot (\nabla^2\psi)\cdot N\), we prove identity
\eqref{sc:q-material}. 
\end{proof}

\subsection{Dirichlet non-resonance and the weighted Dirichlet-to-Neumann form}

The possible obstruction to solving the Dirichlet problem \eqref{sc:linearized-scalar} at \(\lambda^2\) is a nonzero solution with zero boundary values, or equivalently, \(\lambda^2\) is a eigenvalue of the elliptic operator $ -L $ under Dirichlet condition. In this subsection, we will exclude this case.  
This enables us to  define a weighted Dirichlet-to-Neumann bilinear form, which will be used in the derivation of the second Hadamard formula.  

Classical theory gives the the self-adjoint Dirichlet realization of the  operator $ -L $.
\begin{proposition}\label{sc:fredholm}
On the weighted Hilbert space
\(L^2_{1/r}(D):=L^2(D,r^{-1}\dd r\dd z)\), let
\(\mathcal A_D\) be the operator associated with the form
\[
 \mathfrak a_D(v,w)=\int_D\frac{\nabla v\cdot\nabla w}{r}\dd r\dd z,
 \qquad v,w\in H_0^1(D).
\]
Then
\[
 \mathcal A_D=-L,\qquad
 \mathcal D(\mathcal A_D)=H^2(D)\cap H_0^1(D).
\]
It is a nonnegative self-adjoint operator with compact resolvent.
For every \(\mu\in\mathbb R\), \(\mathcal A_D-\mu^2I\), considered as a map from $ \mathcal D(\mathcal A_D) $
to \(L^2_{1/r}(D)\), is a Fredholm operator.  
\end{proposition}

\begin{proof}
The positive function \(r\) is bounded above and below on \(\overline D\). Weighted and unweighted norms are therefore equivalent.  The form is densely defined, symmetric, and nonnegative.  Poincare's inequality shows that \(\mathfrak a_D(v,v)+\|v\|_{L^2_{1/r}}^2\) is equivalent to the
\(H^1\) norm on \(H_0^1(D)\), so the form is closed.  For \(v\in H^2(D)\cap H_0^1(D)\) and \(w\in H_0^1(D)\), integration by parts and \(r^{-1}Lv=\operatorname{div}(r^{-1}\nabla v)\) give
\[
 \mathfrak a_D(v,w)=\int_D\frac{(-Lv)w}{r}\dd r\dd z.
\]
Thus the associated self-adjoint operator acts as \(-L\). Dirichlet regularity gives the stated operator domain. The existence and boundedness of \((\mathcal A_D+I)^{-1}:L^2_{1/r}(D)\to H_0^1(D)\), followed by the compact embedding \(H_0^1(D)\hookrightarrow L^2_{1/r}(D)\), imply the compactness of the resolvent.  
Therefore, according to the standard spectral theory of compact operators, we finish the proof.
 
\end{proof}

The next step is to show that $ \lambda^2 $ is not a eigenvalue of $ -L $. Recall the proof of Proposition \ref{pre:EPS} in \cite{EPS}. The value of $\psi$ on the boundary $\partial D$ satisfies  \(\kappa\ne0\), $\{p\in\partial D:q(p)=0\}$ is non-empty and 
\[
\{p\in\partial D:q(p)=0\}=\mathcal R_D,
\qquad N_r=-1\quad\hbox{on }\mathcal R_D.
\]
Here $  r_*:=\min_{\partial D}r, $ and $ \mathcal R_D:=\{p\in\partial D\mid r(p)=r_*\} $.
Moreover, \(\{q\ne0\}\) contains a nonempty open boundary arc.

The following weighted Green identity is also needed.
\begin{lemma}\label{sc:green}
For \(v,w\in C^2(\overline D)\),
\begin{equation}\label{sc:green-identity}
 \int_D\frac{vLw-wLv}{r}\dd r\dd z
 =\int_{\partial D}\frac{v\partial_Nw-w\partial_Nv}{r}\dd s.
\end{equation}
\end{lemma}

\begin{proof}
The definition of \(L\) gives
\(r^{-1}Lw=\diver(r^{-1}\nabla w)\).
The product rule and divergence theorem therefore give
\[
 \int_D\frac{vLw}{r}\dd r\dd z
 =\int_{\partial D}\frac{v\partial_Nw}{r}\dd s
       -\int_D\frac{\nabla v\cdot\nabla w}{r}\dd r\dd z.
\]
Interchange \(v,w\) and subtract to obtain identity
\eqref{sc:green-identity}. The smooth version suffices for the next
proposition. The conormal trace for the \(H^1\) solutions is constructed
below.
\end{proof}
 
From Lemma \ref{sc:linearized}, the actual analytic branches provide scalar derivatives $ \varphi_h $ for each allowable velocity $ h $. Below, using the weighted Green identity, non-zero kernal of $ L+\lambda^2 $ with zero Dirichlet data are excluded.
\begin{proposition} 
\label{sc:nonresonance}
Under the contradiction hypothesis,
\begin{equation}\label{sc:nonresonance-identity}
 \{w\in H^2(D)\cap H_0^1(D):(L+\lambda^2)w=0\}=\{0\}.
\end{equation}
Thus \(\lambda^2\) is not a Dirichlet eigenvalue of \(-L\).
\end{proposition}

\begin{proof}
Let \(w\in H^2(D)\cap H_0^1(D)\) satisfy \((L+\lambda^2)w=0\).  Elliptic regularity makes \(w\) smooth up to the boundary.  For each smooth \(h\) satisfying equation \eqref{sc:volume-constraint}, from Lemma~\ref{sc:linearized}, the curl eigenbranch implies the existence of \(\varphi_h\) satisfying equations \eqref{sc:linearized-scalar}.  Since \(w=0\) on the
boundary, the Green identity in Lemma~\ref{sc:green} applied to  $ \varphi_h $ and $  w $  gives
\begin{equation}\label{sc:compatibility}
 0=\int_{\partial D}\frac{(\beta_h-hq)\partial_Nw}{r}\dd s.
\end{equation}
Applying  the same Green identity to  $ \psi $ and $ w $  
 and using \(\psi=\kappa\) and \(w=0\) on the boundary, we get
\[
 0=\kappa\int_{\partial D}\frac{\partial_Nw}{r}\dd s.
\]
Since \(\kappa\ne0\), one has $ \int_{\partial D}\frac{\partial_Nw}{r}\dd s=0 $.  This cancels the unknown constant \(\beta_h\) from equation 
\eqref{sc:compatibility} and we obtain
\begin{equation}\label{sc:annihilator}
 \int_{\partial D}h\frac{q\partial_Nw}{r}\dd s=0
 \quad\hbox{whenever}\quad
 \int_{\partial D}rh\dd s=0.
\end{equation}

To obtain the pointwise properties from the above integrals, we choose a smooth
\(h_0\) with \(\int_{\partial D}rh_0\dd s=1\).  For any smooth test
function \(\vartheta\), the function
\(h=\vartheta-(\int r\vartheta\dd s)h_0\) is admissible.
Substitution into formula \eqref{sc:annihilator} then gives
\[
 \int_{\partial D}\vartheta\frac{q\partial_Nw}{r}\dd s
 =\alpha_w\int_{\partial D}r\vartheta\dd s,
 \qquad
 \alpha_w:=\int_{\partial D}h_0\frac{q\partial_Nw}{r}\dd s.
\]
Thus \(q\partial_Nw=\alpha_w r^2\), first as a distribution and then
pointwise on $ \partial D $ by smoothness for some constant $ \alpha_w $.  At an innermost point, \(q=0\) and \(r>0\), so we have \(\alpha_w=0\).  Consequently \(q\partial_Nw=0\) everywhere on $ \partial D $.
On the nonempty open arc \(\Gamma\subset\{q\ne0\}\), 
this implies
\[
 w=0,\qquad \partial_Nw=0.
\]

We claim that $ w\equiv0 $. Actually, the unique continuation step reduces to a scalar
Schr\"odinger equation with a bounded potential.  Let \(w=r^{1/2}v\).
Differentiating the product, we get
\[
 \partial_rw=\tfrac12r^{-1/2}v+r^{1/2}\partial_rv,
 \qquad
 \partial_{rr}w=-\tfrac14r^{-3/2}v+r^{-1/2}\partial_rv
                   +r^{1/2}\partial_{rr}v.
\]
This implies that  
\begin{equation}\label{sc:schrodinger}
 (L+\lambda^2)w
 =r^{1/2}\left[\Delta v+
          \left(\lambda^2-\frac{3}{4r^2}\right)v\right].
\end{equation}
The potential is smooth and bounded because \(r\) has a positive lower
bound.  On \(\Gamma\), it follows from \(w=\partial_Nw=0\) that
\(v=\partial_Nv=0\). Now we extend the potential smoothly across a smaller
boundary patch and extend \(v\) by zero outside \(D\).  We write \(\widetilde v\) for this zero extension and
\(\widetilde W\) for the extended potential. For a test function
\(\zeta\) compactly supported in that patch, using Green's identity we have
\begin{align*}
 \int \widetilde v(\Delta\zeta+\widetilde W\zeta)
 &=\int_{D}v(\Delta\zeta+W\zeta)\\
 &=\int_{D}(\Delta v+Wv)\zeta
       +\int_{\Gamma}\bigl(v\partial_N\zeta
                              -\zeta\partial_Nv\bigr)=0,
 \qquad W=\lambda^2-\frac3{4r^2}.
\end{align*}
Here we used the fact that only the part of \(D\) inside the patch contributes the integral, and both boundary terms
are zero by the two Cauchy conditions. This proves the extended
equation in distributions, with its interface terms explicitly
accounted for.
Note that the extension also belongs to \(H^2_{\rm loc}\). 
Since its
tangential components differentiate the zero trace, and its
normal component is \(\partial_Nv=0\), the boundary gradient of \(v\) is also zero.  Applying the same
argument once more, we can show that every second distributional
derivative is the zero extension of the corresponding smooth
interior derivative. These functions are locally square
integrable. The extended solution vanishes on an exterior open
set. 
By unique continuation for a second-order elliptic equation with a smooth bounded zeroth-order coefficient \cite{Aronszajn}, we have $ w=0 $ on a neighborhood of the patch and then
throughout the connected domain \(D\).  Hence \(w=0\), which yields formula
\eqref{sc:nonresonance-identity}.
\end{proof}
 
The non-resonance conclusion in Proposition \ref{sc:nonresonance}, combined with the previous Fredholm description in Proposition \ref{sc:fredholm}, indicates the unique solvability of the following weighted Poisson equations.
\begin{corollary}\label{sc:poisson}
For each \(f\in H^{1/2}(\partial D)\) there is a unique
\(\mathcal E_\lambda f\in H^1(D)\) such that
\begin{equation}\label{sc:extension-problem}
 (L+\lambda^2)\mathcal E_\lambda f=0\quad\hbox{in }D,
 \qquad \mathcal E_\lambda f=f\quad\hbox{on }\partial D.
\end{equation}
The solution map \(\mathcal E_\lambda:H^{1/2}(\partial D)\to H^1(D)\)
is linear and bounded. For smooth \(f\) the solution is smooth up to
the boundary.
\end{corollary}
 
Now we will define a weighted Dirichlet-to-Neumann bilinear form.   Let
\(\mathcal R_{\rm tr}:H^{1/2}(\partial D)\to H^1(D)\) be a bounded
right inverse of the trace, that is, $ \text{Tr}(R_{\rm tr}(f))=f $ for any $ f\in H^{1/2}(\partial D) $ and $ ||R_{\rm tr}(f)||_{H^{1}( D)}\leq C||f||_{H^{1/2}(\partial D)} $. Clearly such 
operator exists, but it is not unique.
\begin{proposition}\label{sc:dtn}
For \(f,\vartheta\in H^{1/2}(\partial D)\), define the weighted
Dirichlet-to-Neumann map \(f\mapsto\gamma_N^w\mathcal E_\lambda f\)
by the pairing
\begin{equation}\label{sc:conormal}
 \left\langle\gamma^w_N\mathcal E_\lambda f,\vartheta\right\rangle
 :=\int_D\frac{\nabla\mathcal E_\lambda f\cdot
              \nabla\mathcal R_{\rm tr}\vartheta
              -\lambda^2(\mathcal E_\lambda f)
                          \mathcal R_{\rm tr}\vartheta}{r}\dd r\dd z,
\end{equation}
where \(\mathcal R_{\rm tr}\) is any   trace right inverse. Then the pairing is independent of the
choice of \(\mathcal R_{\rm tr}\), and the conormal trace belongs to
\(H^{-1/2}(\partial D)\), with
\begin{equation}\label{sc:extension-estimate}
 \|\mathcal E_\lambda f\|_{H^1(D)}
 +\|\gamma_N^w\mathcal E_\lambda f\|_{H^{-1/2}(\partial D)}
 \le C\|f\|_{H^{1/2}(\partial D)}.
\end{equation}
For smooth data $ \gamma_N^w\mathcal E_\lambda f=r^{-1}\partial_N\mathcal E_\lambda f. $ Moreover, define a bilinear form

\begin{equation}\label{sc:dtn-form}
 \mathfrak D_\lambda(f,g)
 :=\left\langle\gamma_N^w\mathcal E_\lambda g,f\right\rangle,
 \qquad \mathfrak D_\lambda[f]:=\mathfrak D_\lambda(f,f).
\end{equation}
The form is symmetric and obeys
\begin{equation}\label{sc:dtn-bound}
 |\mathfrak D_\lambda(f,g)|
 \le C\|f\|_{H^{1/2}(\partial D)}\|g\|_{H^{1/2}(\partial D)}.
\end{equation}
For smooth data it has the representations
\begin{align}
 \mathfrak D_\lambda(f,g)
 &=\int_{\partial D}\frac{f\,\partial_N\mathcal E_\lambda g}{r}\dd s
 \label{sc:dtn-boundary}\\
 &=\int_D\frac{\nabla\mathcal E_\lambda f\cdot
                 \nabla\mathcal E_\lambda g
                 -\lambda^2(\mathcal E_\lambda f)
                             (\mathcal E_\lambda g)}{r}\dd r\dd z.
 \label{sc:dtn-energy}
\end{align}
 
\end{proposition}

\begin{proof}
Two extensions of \(\vartheta\) differ by an element of \(H_0^1(D)\). The weak equation for \(\mathcal E_\lambda f\) makes its pairing with that difference zero, proving the independence of the choice of $ R_{\rm tr} $ in definition \eqref{sc:conormal}. Boundedness of the right inverse and the preceding solution estimate then give the conormal estimate in equation \eqref{sc:extension-estimate}. Green's formula in Lemma \ref{sc:green} identifies the conormal trace, for smooth data, as \(r^{-1}\partial_N\mathcal E_\lambda f\).   In \eqref{sc:conormal}, take an extension of \(f\) to be
\(\mathcal E_\lambda f\) itself.  This proves identity \eqref{sc:dtn-energy} and its right-hand side is symmetric in \(f,g\). Integration by parts gives identity \eqref{sc:dtn-boundary}. 
The estimate \eqref{sc:dtn-bound} follows from duality and equation 
\eqref{sc:extension-estimate}.   
\end{proof}

From the uniqueness of solutions to system \eqref{sc:linearized-scalar}, \(\kappa\ne0\), and the boundary value of \(\psi\), we have the useful identity
\begin{equation}\label{sc:extension-one}
 \mathcal E_\lambda1=\frac{\psi}{\kappa}.
\end{equation}
We also define $$\Lambda_\lambda f:=r\gamma_N^w\mathcal E_\lambda f.$$ Notice that multiplication by the smooth positive function \(r\) is bounded and
invertible on boundary Sobolev spaces.  This implies that 
\(\Lambda_\lambda f\in H^{-1/2}(\partial D)\), and for smooth \(f\) it equals
\(\partial_N\mathcal E_\lambda f\).

\subsection{The meridional second Hadamard formula}
Now we give the scalar second Hadamard formula for the first eigenvalue of GY flux-free curl operator, under any boundary axisymmetric perturbation $ h $ satisfying  equation \eqref{sc:volume-constraint}.

The neighboring domains need not satisfy any critical boundary
condition of $ u $.  To avoid imposing one inadvertently, fix the initial value
\(c\) as in Proposition \ref{prop:first} and set
\[
 G_t:=|u_t|^2-c\quad\hbox{on }\partial\Omega_t,
 \qquad
 \dot G_h:=\left.\frac d{dt}\right|_{t=0}(G_t\circ\Phi_t).
\]
In particular, \(G_0=0\), but \(G_t\) is generally nonzero for
\(t\ne0\).

By differentating the first Hadamard formula \eqref{eq:Hadamard-time} again, we get the second Hadamard formula. The key observation is that there are two contributions to the differentiated boundary norm: the change of the stream function and the displacement of the point where it and the radius are evaluated. This resulted in the appearance of two items in the formula, one being a quadratic form of the single
boundary datum \(qh\) and the other being a local term in \(h^2\).

\begin{proposition}\label{sc:hessian}
For every smooth \(h\) satisfying equation \eqref{sc:volume-constraint}, define
\begin{equation}\label{sc:meridional-form}
 \mathcal Q_{\rm mer}[h]
 :=\mathfrak D_\lambda[qh]
   +\int_{\partial D}
       \left(cN_r-\frac{q\psi_{NN}}r\right)h^2\dd s.
\end{equation}
Then along any exact volume-preserving path of Lemma~\ref{sc:path},
\begin{equation}\label{sc:hessian-identity}
 \lambda''(0)=4\pi\lambda\mathcal Q_{\rm mer}[h].
\end{equation}
Thus local minimality would satisfy
\(\mathcal Q_{\rm mer}[h]\ge0\) for every such \(h\).
\end{proposition}

\begin{proof}
Using the normal speed and the all-time zero-mean identity from Proposition~\ref{prop:Hadamard-time} and subtracting the fixed constant \(c\) in formula \eqref{eq:Hadamard-time}, we have
\[
 \lambda_t'=-\lambda_t
                 \int_{\partial\Omega_t}h_tG_t\dd\sigma_t.
\]
For \(x\in\partial\Omega_D\), we denote
\(\widetilde h_t(x)=h_t(\Phi_t(x))\), \(\dot{\widetilde h}_0(x)=\left.\frac d{dt}\right|_{t=0}(\widetilde h_t(x))\) and
\(\widetilde G_t(x)=G_t(\Phi_t(x))\).
Let \(j_t\) be the surface Jacobian at time $t$, so that
\(\dd\sigma_t(\Phi_t(x))=j_t(x)\dd\sigma(x)\). Then at \(t=0\), we have
\(j_0=1\), \(\widetilde h_0=h\), and \(\widetilde G_0=G_0=0\).
Pulling back the integral to $\Omega_D$, we obtain
\[
 \lambda_t'=-\lambda_t\int_{\partial\Omega_D}
                  \widetilde h_t\,\widetilde G_t\,j_t\,\dd\sigma .
\]
The factors \(\widetilde h_t\) and \(j_t\) are smooth, and
\(\widetilde G_t\) is differentiable in \(L^2(\partial\Omega_D)\)
as explained in Remark~\ref{rem:trace}. Writing a dot for differentiation
at \(t=0\), the product rule gives
\begin{align*}
 \lambda''(0)
 &=-\lambda'(0)\int_{\partial\Omega_D}hG_0\,\dd\sigma
   -\lambda\int_{\partial\Omega_D}\dot{\widetilde h}_0G_0\,\dd\sigma\\
 &\quad-\lambda\int_{\partial\Omega_D}h\dot G_h\,\dd\sigma
   -\lambda\int_{\partial\Omega_D}hG_0\dot j_0\,\dd\sigma .
\end{align*}
The first, second and fourth integrands vanish since
$ \lambda'(0)=0 $ and \(G_0=0\) on $ \partial\Omega_D $. Thus
\begin{equation}\label{sc:second-from-first}
 \lambda''(0)=-\lambda
               \int_{\partial\Omega_D}h\dot G_h\dd\sigma.
\end{equation}

On \(\partial D_t\), the stream representation and tangency give
\[
 |u_t(x_t)|^2=\frac{q_t^2(x_t)+\lambda_t^2\kappa(t)^2}{r_t^2},\ \ \ \ x_t=\Phi_t(x)\in\partial D_t.
\]
Here \(r_t=(x_t)_r\) is the radius component at a material boundary point $ x_t $. %\(r_t=(\Phi_t(x))_r\)
In the normal gauge its derivative is \(\dot r=\left.\frac d{dt}\right|_{t=0}r_t=hN_r\).  Use
equation \eqref{sc:q-material}, \(\lambda'(0)=0\),
\(\kappa'(0)=\beta_h\), and equation \eqref{eq:disk-overdetermined} to differentiate the
last quotient.  Its numerator has derivative
\(2q(\partial_N\varphi_h+h\psi_{NN})
 +2\lambda^2\kappa\beta_h\), while differentiating \(r_t^{-2}\)
gives \(-2hN_r/r^3\).  Consequently,
\begin{equation}\label{sc:G-material}
 \dot G_h
 =\frac{2q}{r^2}(\partial_N\varphi_h+h\psi_{NN})
  +\frac{2\lambda^2\kappa\beta_h}{r^2}
  -\frac{2cN_r}{r}h.
\end{equation}

Notice that 
\[
 \frac{\beta_h}{\kappa}\psi-\mathcal E_\lambda(qh)
\]
solve the homogeneous scalar equation \eqref{sc:linearized-scalar}, with trace 
\(\beta_h-qh\).  Uniqueness in Corollary~\ref{sc:poisson} and
the definition of \(\Lambda_\lambda\) therefore give
\begin{equation}\label{sc:response}
 \varphi_h=\frac{\beta_h}{\kappa}\psi-\mathcal E_\lambda(qh),
 \qquad
 \partial_N\varphi_h=\frac{\beta_h}{\kappa}q
                          -\Lambda_\lambda(qh).
\end{equation}
Substituting this into equation \eqref{sc:G-material}, multiplying by \(h\), and using
\eqref{sc:surface-measure}, we obtain
\begin{align}
 \frac1{4\pi}\int_{\partial\Omega_D}h\dot G_h\dd\sigma
 &=-\int_{\partial D}\frac{qh\,\Lambda_\lambda(qh)}r\dd s
   +\int_{\partial D}\left(\frac{q\psi_{NN}}r-cN_r\right)h^2\dd s
       \notag\\
 &\quad+\frac{\beta_h}{\kappa}
       \int_{\partial D}\frac{q^2+\lambda^2\kappa^2}{r}h\dd s.
       \label{sc:G-integrated}
\end{align}
The first integral is \(-\mathfrak D_\lambda[qh]\).  The last is
\[
 \frac{\beta_hc}{\kappa}\int_{\partial D}rh\dd s=0,
\]
by the boundary norm identity and the volume constraint.  In particular,
no estimate on \(\beta_h\) is necessary.  Equation
\eqref{sc:G-integrated} is now
\(\int h\dot G_h\dd\sigma=-4\pi\mathcal Q_{\rm mer}[h]\).
Combining it with equation \eqref{sc:second-from-first} proves formula
\eqref{sc:hessian-identity}.  Along a path through a local minimum the
second derivative must be nonnegative. Since \(\lambda>0\), the last
assertion follows.
\end{proof}

\begin{remark}
\label{sc:volume-order}
Indeed, the volume condition in this calculation is needed, since first-order volume preservation alone is not enough for equation
\eqref{sc:second-from-first}.  For a general path with first volume
derivative zero, by differentiating the Hadamard formula we have
\[
 \lambda''(0)
 =-\lambda\int_{\partial\Omega_D}h\dot G_h\dd\sigma
             -\lambda c\left.\frac{d^2}{dt^2}\right|_{t=0}\Vol(\Omega_t).
\]
Thus preservation through second order suffices, and the exact-volume
construction ensures it without any further adjustment.
\end{remark}

\subsection{A localized axisymmetric perturbation}

The idea is to construct a deformation $ h_\varepsilon $ with a width of $ \varepsilon $ and a height of 1 near the innermost point of $ \partial D $, such that the second-order Hessian $ \mathcal Q_{\rm mer}[h_\varepsilon] $ is negative.  
From \cite{EPS}, at an innermost point, \(q=0\) and \(N_r=-1\), so the local coefficient in formula \eqref{sc:meridional-form} is \(-c\). A bump of width \(\varepsilon\) and bounded amplitude therefore contributes a negative term of order \(\varepsilon\). To control the other term we need the \(H^{1/2}\) norm of \(qh_\varepsilon\). On a one-dimensional chart, shrinking the support of a bump without changing its amplitude does not decrease its homogeneous \(H^{1/2}\) seminorm, which makes the \(H^{1/2}\) norm of \(qh_\varepsilon\) is of order \(\varepsilon\) and thus $ \mathfrak D_\lambda[qh_\varepsilon] $ is of order \(\varepsilon^2\).  
We use the fractional norms defined as those in Section \ref{sec:spectral} , which are equivalent to those
in \cite{Adams,McLean}.

\begin{lemma}\label{sc:half-scaling}
Let \(a\) be smooth near \(0\), with \(a(0)=0\), and let
\(\rho\in C_c^\infty((-1,1))\).  In a local arclength coordinate we set 
\(v_\varepsilon(s)=a(s)\rho(s/\varepsilon)\) and  extended by zero outside
the coordinate neighborhood.  Then on the compact curve \(\partial D\),
\begin{equation}\label{sc:half-bound}
 \|v_\varepsilon\|_{H^{1/2}(\partial D)}=O(\varepsilon).
\end{equation}
\end{lemma}

\begin{proof}
From the condition \(a(0)=0\), we have \(a(s)=s\widetilde a(s)\) for some function $\widetilde a$, where
\(\widetilde a\) is smooth.  Set
\[
 \mathcal P_\varepsilon(y)=y\widetilde a(\varepsilon y)\rho(y).
\]
Note that these functions are supported in a fixed compact subset of \((-1,1)\).
Their values and first derivatives are uniformly bounded, so their
\(H^1(\mathbb R)\) norms, and hence their \(H^{1/2}(\mathbb R)\) norms,
are uniformly bounded.  In local coordinates, we have
\(v_\varepsilon(s)=\varepsilon\mathcal P_\varepsilon(s/\varepsilon)\).
So the \(L^2\) part of the norm satisfies
\[
 \|v_\varepsilon\|_{L^2(\mathbb R)}^2
 =\varepsilon^3\|\mathcal P_\varepsilon\|_{L^2(\mathbb R)}^2
 =O(\varepsilon^3).
\]
For the homogeneous half-derivative seminorm, changing variables
\(s=\varepsilon x\), \(t=\varepsilon y\) in its definition we get 
\begin{align*}
 [v_\varepsilon]_{\dot H^{1/2}(\mathbb R)}^2
 &=\iint_{\mathbb R^2}
       \frac{|v_\varepsilon(s)-v_\varepsilon(t)|^2}{|s-t|^2}
          \dd s\dd t\\
 &=\varepsilon^2\iint_{\mathbb R^2}
       \frac{|\mathcal P_\varepsilon(x)-\mathcal P_\varepsilon(y)|^2}{|x-y|^2}
          \dd x\dd y
 =O(\varepsilon^2).
\end{align*}
The denominator contributes \(\varepsilon^2\), the integration measure contributes \(\varepsilon^2\), and the squared amplitude contributes the remaining \(\varepsilon^2\).  Combining the two bounds proves the claim on \(\mathbb R\). Similar argument holds for the entire compact curve. This proves estimate
 \eqref{sc:half-bound}.
 
\end{proof}

We now use the localized bump to calculate the Hessian $ \mathcal Q_{\rm mer}[h] $. We also need to add some compensation terms,
supported on a fixed disjoint arc, to corrects the weighted mean. Its amplitude is only \(O(\varepsilon)\) because the localized bump has mass of that order. Both the response and the cost of the correction are therefore estimated at order \(\varepsilon^2\).

\begin{proposition} 
\label{sc:negative}
There are smooth real functions \(h_\varepsilon\) satisfying \(\int_{\partial D}rh_\varepsilon\dd s=0\) such that
\begin{equation}\label{sc:normalized-negative}
 \frac{\mathcal Q_{\rm mer}[h_\varepsilon]}
      {\|h_\varepsilon\|_{L^2(\partial D,\dd s)}^2}
       \longrightarrow-c\quad(\text{as}\ \varepsilon\to 0).
\end{equation}
In particular, \(\mathcal Q_{\rm mer}[h_\varepsilon]<0\) for every sufficiently small \(\varepsilon\).
\end{proposition}

\begin{proof}
We construct $h_\varepsilon$ near the innermost boundary point of $\partial D$. We choose one point \(p\in\mathcal R_D\), and an arclength coordinate \(s\) with \(s(p)=0\).  Then one has \(q(0)=0\) and \(N_r(0)=-1\). Define \(B_{\rm mer}:=cN_r-q\psi_{NN}/r\)
globally on \(\partial D\). In the chosen chart this coefficient is written by 
\begin{equation}\label{sc:local-coefficient}
 B_{\rm mer}(s)=cN_r(s)-\frac{q(s)\psi_{NN}(s)}{r(s)}.
\end{equation}
Then we get
\begin{equation}\label{sc:coefficient-expansion}
 B_{\rm mer}(0)=-c,
 \qquad B_{\rm mer}(s)=-c+O(|s|).
\end{equation}

Fix a nonzero nonnegative \(\rho\in C_c^\infty((-1,1))\). For small \(\varepsilon\), we let \(\rho_\varepsilon(s)=\rho(s/\varepsilon)\) in the chart and extend it by zero.  Choose once and for all a nonzero nonnegative smooth function \(g_{\rm vol}\) supported on an open arc whose closure is disjoint from a fixed neighborhood of \(p\). Note that its weighted integral is strictly positive.  Define
\begin{equation}\label{sc:balanced-bump}
 a_\varepsilon:=\frac{\int_{\partial D}
                          r\rho_\varepsilon\dd s
                 }{\int_{\partial D}
                          rg_{\rm vol}\dd s},
 \qquad h_\varepsilon:=\rho_\varepsilon-a_\varepsilon g_{\rm vol}.
\end{equation}

\begin{figure}[tbp]
\centering
\begin{tikzpicture}[x=1cm,y=1cm,>=stealth,font=\small]
  \draw[->,thin] (0,0)--(4.3,0) node[right] {$r$};
  \draw[dashed,->] (0,0)--(0,3.35) node[above] {$z$};
  \node[rotate=90,anchor=south] at (-.18,1.55) {$r=0$};
  \fill[black!4] (2.15,1.7) ellipse (1.1 and 1.1);
  \draw[thick] (2.15,1.7) ellipse (1.1 and 1.1);
  \node at (2.1,1.7) {$D$};
  \draw[dashed,thick] (1.15,2.16) .. controls (.72,2.03) and (.72,1.37) .. (1.15,1.24);
  \draw[->,thick] (1.05,1.7)--(.72,1.7);
  \draw[->,thick] (3.25,1.7)--(3.02,1.7);
  \draw[dashed] (3.16,2.12) .. controls (2.91,1.95) and (2.91,1.45) .. (3.16,1.28);
  \fill (1.05,1.7) circle (1.5pt);
  \node[anchor=north east] at (1.04,1.56) {$p$};
  \node[anchor=south] at (1.02,2.37) {$\rho_\varepsilon$};
  \node[anchor=south] at (3.2,2.4) {$-a_\varepsilon g_{\rm vol}$};
  \node at (2.1,.3) {$q(p)=0,\quad N_r(p)=-1$};
  \begin{scope}[shift={(5.05,.4)}]
    \draw[->] (0,.75)--(5,.75) node[right] {$s$};
    \draw[->] (.45,-.22)--(.45,2.45);
    \draw[thick] (.5,.75)--(1.28,.75)
       .. controls (1.43,.75) and (1.43,2.16) .. (1.68,2.16)
       .. controls (1.93,2.16) and (1.93,.75) .. (2.08,.75)
       --(2.65,.75)
       .. controls (2.9,.75) and (2.92,.4) .. (3.45,.4)
       .. controls (4,.4) and (4.01,.75) .. (4.26,.75)--(4.65,.75);
    \node[anchor=south] at (1.7,2.22) {$h_\varepsilon$};
    \draw[<->] (1.28,.12)--(2.08,.12);
    \node[anchor=north] at (1.68,.12) {$O(\varepsilon)$};
    \node[anchor=north] at (3.5,.3) {$a_\varepsilon=O(\varepsilon)$};
    \node at (2.5,-1) {$\displaystyle\int_{\partial D}r h_\varepsilon\,\dd s=0$};
  \end{scope}
\end{tikzpicture}
\caption{The axisymmetric perturbation, shown in a meridional plane. A narrow bump near an innermost point is balanced by a fixed, disjoint correction term.  
The drawing is schematic and imposes no convexity assumption. The amplitudes and widths are exaggerated.
}
\label{fig:axisymmetric-construction}
\end{figure}
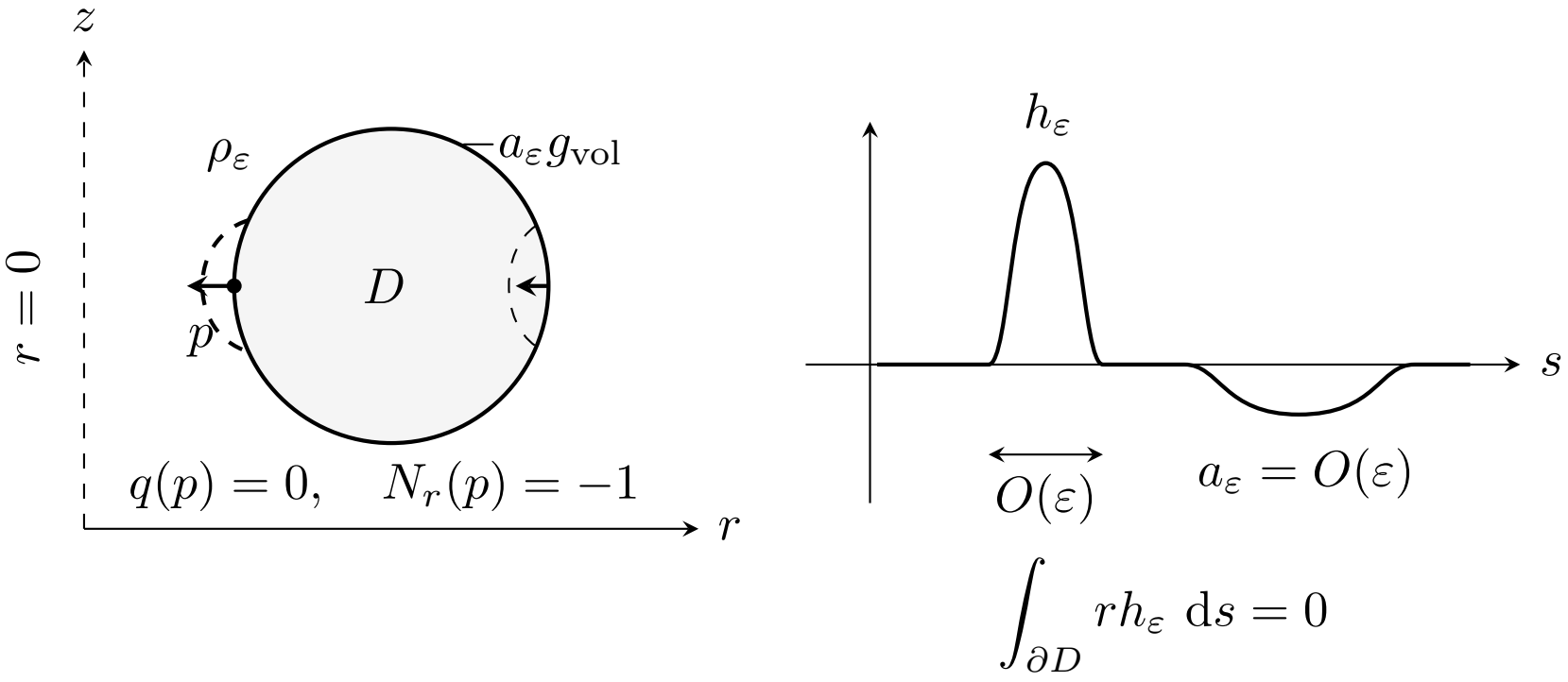

Then the weighted integral of \(h_\varepsilon\) is exactly zero.  In the numerator, by the change of variables \(s=\varepsilon y\) we have
\[
 \int_{\partial D}r\rho_\varepsilon\dd s
 =\varepsilon\int_{-1}^1r(\varepsilon y)\rho(y)\dd y
 =O(\varepsilon).
\]
The denominator is fixed and nonzero, which implies that \(a_\varepsilon=O(\varepsilon)\).

Since \(q(0)=0\), taking \(a=q\) into Lemma~\ref{sc:half-scaling}, one has  \(\|q\rho_\varepsilon\|_{H^{1/2}}=O(\varepsilon)\).
The function \(qg_{\rm vol}\) is fixed and smooth, hence \(\|a_\varepsilon qg_{\rm vol}\|_{H^{1/2}}=O(\varepsilon)\). Combining this with the triangle inequality and the formula \eqref{sc:dtn-bound} in Proposition \ref{sc:dtn}, we get
\begin{equation}\label{sc:response-small}
 \|qh_\varepsilon\|_{H^{1/2}(\partial D)}=O(\varepsilon),
 \qquad
 |\mathfrak D_\lambda[qh_\varepsilon]|=O(\varepsilon^2).
\end{equation}
This estimate controls the entire nonlocal quadratic form, including the
interaction between the local bump and the volume correction.

By the choice of $h_\varepsilon$, the two functions in equations \eqref{sc:balanced-bump} have disjoint supports.
There is therefore no cross term in the local integral.  Using equations 
\eqref{sc:coefficient-expansion} and changing variables once more, we get 
\begin{align}
 \int_{\partial D}B_{\rm mer}\rho_\varepsilon^2\dd s
 &=\varepsilon\int_{-1}^1
           \bigl(-c+O(\varepsilon|y|)\bigr)\rho(y)^2\dd y
       \notag\\
 &=-c\varepsilon\int_{-1}^1\rho(y)^2\dd y+O(\varepsilon^2),
       \label{sc:negative-local}\\
 a_\varepsilon^2\int_{\partial D}B_{\rm mer}g_{\rm vol}^2\dd s
 &=O(\varepsilon^2).\label{sc:volume-cost}
\end{align}
Combining these estimates with formula \eqref{sc:meridional-form}, we have
\begin{equation}\label{sc:negative-asymptotic}
 \mathcal Q_{\rm mer}[h_\varepsilon]
 =-c\varepsilon\int_{-1}^1\rho(y)^2\dd y+O(\varepsilon^2).
\end{equation}
From \eqref{sc:negative-asymptotic}, the leading coefficient is strictly negative because \(c>0\) and
\(\rho\ne0\).  The same disjointness and change of variables yield
\[
 \|h_\varepsilon\|_{L^2(\partial D,\dd s)}^2
 =\varepsilon\int_{-1}^1\rho(y)^2\dd y+O(\varepsilon^2).
\]
By dividing the above two equations, we obtain  formula \eqref{sc:normalized-negative} and the required strict
negativity.

\end{proof}

The limiting quotient used arclength measure. Its interpretation in
the three-dimensional boundary measure, and the simpler construction
when the zero set contains an arc, are as follows.

\begin{remark} \label{sc:flat}
The norm in formula \eqref{sc:normalized-negative} is the unweighted meridional
norm.  In terms of the three-dimensional boundary measure, we have
\[
 \frac{\mathcal Q_{\rm mer}[h_\varepsilon]}
      {\|h_\varepsilon\|_{L^2(\partial\Omega_D,\dd\sigma)}^2}
       \longrightarrow-\frac{c}{2\pi r_*},
\]
because the main bump concentrates at \(r=r_*\), while the squared norm
of the compensator is \(O(\varepsilon^2)\).
If \(\mathcal R_D\) contains an open arc, no limiting construction is
needed.  On that arc \(q=0\) and \(N_r=-1\).  Choose two nonnegative
smooth bumps with disjoint supports in the arc and subtract a positive
multiple of the second so that their weighted integral is zero.  The
resulting nonzero \(h\) has \(qh=0\), and therefore
\(\mathcal Q_{\rm mer}[h]=-c\int h^2\dd s<0\).
\end{remark}

\begin{proof}[Proof of Theorem~\ref{thm:simply}]
Under the local optimum assumption, the common first-order and
axisymmetric reduction results give identities \eqref{eq:disk-system} and \eqref{eq:disk-overdetermined}.  Proposition~\ref{sc:negative} then shows the existence of a smooth axisymmetric speed \(h_\varepsilon\) with zero first volume variation and strictly negative \(\mathcal Q_{\rm mer}\).  For any \(\varepsilon\) sufficiently
small,  Lemma~\ref{sc:path} realizes this fixed speed $ h_\varepsilon $
by an analytic volume-preserving  path $ \Phi_t(x) $.  Along the actual first
eigenbranch, Proposition~\ref{sc:hessian} gives
\[
 \lambda'(0)=0,
 \qquad \lambda''(0)=4\pi\lambda
              \mathcal Q_{\rm mer}[h_\varepsilon]<0.
\]
To make the strict comparison explicit, we let 
\(A_\varepsilon=-\lambda''(0)>0\), with 
\(\varepsilon\) fixed. By Taylor's formula, we have
\[
 \lambda_1(\Phi_t(\Omega_D))-\lambda
          =-\tfrac12 A_\varepsilon t^2+o(t^2).
\]
So we can choose \(|t|\) small enough such that the absolute value of the
remainder is at most \(A_\varepsilon t^2/4\). The difference
is then at most \(-A_\varepsilon t^2/4<0\) for nonzero \(t\).
The same choice of a smaller parameter interval keeps the simple
branch equal to the first positive eigenvalue by
Proposition~\ref{lem:analytic}, and the path has volume exactly \(V\)
by construction.  For the fixed \(\varepsilon\), the embeddings converge
to the identity in every fixed smooth norm as \(t\to0\).   
This contradicts local minimality.

\end{proof}

The deformation we constructed is axisymmetric.  Its existence indicates that even when only comparing the second-order Hadamard variation in sense of axisymmetric deformation, the potential local optimal domain is unstable.   

For axisymmetric domains with multiply connected  meridional section, identities \eqref{eq:disk-system} and \eqref{eq:disk-overdetermined} cannot guarantee the existence of a zero point of \(q\) on any single boundary component. So the idea of constructing deformation near the innermost  point in Proposition \ref{sc:negative} fails. In the next section, we use a totally different method to construct unstable deformation.  The key observation is that, local high-frequency oscillations transverse to   integral curves of $ u $ on $ \partial \Omega $ cause the boundary curvature term in the second Hadamard variational formula to become the dominant term. This results in the fact that when there are cavities in the domain, the perturbation near the points where the boundary curvature of the hole is negative makes the second Hadamard formula negative.

\section{Domains with cavities: characteristic instability}\label{sec:cavity}

For the problem of domains with cavities, we first derive the second-order Hadamard formula of the first positive eigenvalue under general perturbations. This involves the second fundamental form term at the boundary, as well as the Euler derivative terms of the boundary eigenfield.  Then we  choose a deformation for which the Euler derivative contribution is smaller than the second fundamental form contribution. We let the normal speed $ h $ oscillate across integral curves of boundary eigenfield   while keeping its phase constant along them. Since domains have cavities, we can find a point on the boundary where the second fundamental form  is negative in every nonzero tangent direction. This guarantees the curvature contribution to the second Hadamard  formula is   negative and thus $ \lambda''(0) $ is negative. Notice that neither the construction nor its proof requires rotational symmetry.

\subsection{The vector second Hadamard formula}\label{sec:second}

Throughout this section, we assume that \(\lambda=\lambda_1(\Omega)\) is simple and that \(\Omega\)
is volume-preserving stationary. We fix the normalized  eigenfield \(u\) and write \(U=u|_\Sigma\). From Proposition \ref{prop:first}, \(|U|^2=c=1/(3\text{Vol}(\Omega))\) pointwise on $ \Sigma $.

A volume-preserving diffeomorphism corresponds to a boundary normal velocity that has zero total integral.  The following lemma shows that any  normal speed $ h $ with zero total integral can be achieved through a volume-preserving diffeomorphism.

\begin{lemma}\label{lem:path}
Every \(h\in C^\infty(\Sigma)\) with \(\int_\Sigma h\dd\sigma=0\) is
the normal speed of an exactly volume-preserving, time-analytic
family \(\Phi_t\) with \(\dot\Phi_0=hn\) on \(\Sigma\).
\end{lemma}
\begin{proof}
We extend \(hn\) to a smooth compactly supported  field \(X\) by a tubular neighborhood and a cutoff. Apply the volume
correction in Lemma~\ref{sc:path}, with
\[
 \Psi_t=\mathrm{id}+tX,\qquad
 \Phi_t=\left(\frac{V}{\Vol(\Psi_t(\Omega))}\right)^{1/3}\Psi_t.
\]
The calculation there uses only smoothness of \(X\) and \(\int_\Sigma h\dd\sigma=0\). Then one can proves analyticity, exact preservation of volume and \(\dot\Phi_0=hn\) on \(\Sigma\). For fixed \(h\), the path tends to the identity in every spatial \(C^k\) norm as \(t\to0\).

\end{proof}

For \(h\in C^\infty(\Sigma)\) satisfying \(\int_\Sigma h\dd\sigma=0\) fixed,
we choose a path \(\Phi_t\) in Lemma~\ref{lem:path}, and let
\(X=\dot\Phi_0\). Then \(X|_\Sigma=hn\). From Proposition~\ref{lem:analytic}, there exists a   normalized analytic eigenfield branch \(u_t\)  with \(u_0=u\).
It is noted that as $ t $ changes, both the eigenvector field and the domain are changing. So similar to the simply connected case, we define the material derivative $ \dot u^{\mathrm{mat}}:\Omega\to\mathbb{R}^3 $ and   Eulerian derivative $ v_h:\Omega\to\mathbb{R}^3 $ of $ u_t $ as
\[
\dot u^{\mathrm{mat}}
:=\left.\frac{d}{dt}\right|_{t=0}(u_t\circ\Phi_t),\qquad
v_h:=\dot u^{\mathrm{mat}}-(X\cdot\nabla)u.
\]
Both terms in this definition are fields on the fixed domain \(\Omega\), and from Proposition \ref{lem:analytic} both the derivatives are taken in \(H^1(\Omega;\mathbb R^3)\).
The subtraction removes the change caused only by moving the evaluation
point. In particular, on the boundary \(\dot u^{\mathrm{mat}}=v_h+h(n\cdot\nabla)u\).

Based on assumptions of $ \Omega, \lambda,u $ and definitions of $ u_t $ and $ \Phi_t $, we can derive the system of  $ v_h $, and from this, we can obtain the existence and uniqueness of $ v_h $ as well as its linearity properties. All unmarked  inner products are in \(L^2(\Omega)\).   \(H_1,\ldots,H_{d_{\rm top}}\)
are \(L^2\)-orthonormal basis  of harmonic field \(\HN(\Omega)\), as claimed in subsection \ref{subsec:zero-flux decomposition}.
\begin{lemma}\label{lem:linear}
For every \(h \in C^{\infty}(\Sigma)\) satisfying \(\int_\Sigma h\dd\sigma=0\) and every path $ \Phi_t  $,
\begin{align}
(\curl-\lambda)v_h&=0,\qquad \diver v_h=0
                       &&\text{in }\Omega,\label{eq:vpde}\\
v_h\cdot n&=g_h:=\diver_\Sigma(hU)
                       &&\text{on }\Sigma,\label{eq:vnormal}\\
\ip{v_h}{u}&=0,\label{eq:vn}\\
\ip{v_h}{H_j}&=-\int_\Sigma h\,U\cdot H_j\dd\sigma
                       &&(1\leq j\leq d_{\rm top}).\label{eq:vmoments}
\end{align}
These conditions determine \(v_h\) uniquely. Moreover, $ v_h $  is linear with respect to $ h $ and is independent of the choice of $ \Phi_t $.  
\end{lemma}
\begin{proof}
\emph{The interior equations.}
It follows from Proposition~\ref{lem:analytic} that $ v_h $ has \(H^1\) derivative, and \(u\)
and \(X\) are smooth. By assumptions, $ \lambda'(0)=0 $.
On every \(\mathcal O\Subset\Omega\),
Lemma~\ref{lem:eulerian-pullback} gives
\((u_t-u)/t\to v_h\) in \(H^1(\mathcal O)\). Subtracting
the two physical curl equations gives
\[
 (\curl-\lambda)\frac{u_t-u}{t}
           =\frac{\lambda(t)-\lambda}{t}u_t.
\]
The right side tends to \(\lambda'(0)u\) in \(L^2\). Passing to the limit, we have
\[
\curl v_h=\lambda v_h+\lambda'(0)u=\lambda v_h.
\]
Note also that $  \diver (u_t-u)/t=0 $. Passing to the limit, we have
\[
 \diver v_h=0.
\]
This proves equation  \eqref{eq:vpde}.  

\emph{The normal boundary condition.}
There are two changes to account for: the field changes at the moving boundary point, and the normal direction changes as the
boundary moves. So we need to compute them separately. Fix \(x\in\Sigma\).
We use the notation \(n_t\) from Proposition~\ref{prop:Hadamard-time}, and set
\(\widetilde n_t=n_t\circ\Phi_t\). Then its derivative \(\dot{\widetilde n}_0:=\partial_t \widetilde n_t|_{t=0}\) is tangent because
\(|\widetilde n_t|^2=1\).

To find   two tangential components of \(\dot{\widetilde n}_0\), we take a curve in \(\Sigma\)
with initial velocity \(\tau\). Then its image under \(\Phi_t\) is a
curve in \(\Sigma_t\), with tangent \((D\Phi_t)\tau\).
 For a tangent vector \(\tau\) at a boundary point,
\(\widetilde n_t\cdot (D\Phi_t)\tau=0\), so differentiating it at $ t=0 $ gives on $ \Sigma $
\[
\dot{\widetilde n}_0\cdot\tau=-n\cdot(DX)\tau.
\]
Since \(X=hn\) on \(\Sigma\), we get
$$(DX)\tau=((\tau\cdot\nabla_\Sigma h))n+h(\tau\cdot\nabla_\Sigma) n. $$ 
Note that \(n\cdot (\tau\cdot\nabla_\Sigma) n=n\cdot D_{\tau}n=\frac{1}{2}D_{\tau}(|n^2|)=0\). Therefore
\(\dot{\widetilde n}_0\cdot\tau=-\tau\cdot\nabla_\Sigma h\) for any tangent vector $ \tau $, which implies that
\(\dot{\widetilde n}_0=-\nabla_\Sigma h\).

Since the material derivative satisfies, 
\(\dot u^{\mathrm{mat}}=v_h+h(n\cdot\nabla)u\), differentiating \((u_t\circ\Phi_t)\cdot \widetilde n_t=0\) at $ t=0 $, we have on $ \Sigma $
\[
v_h\cdot n+h((n\cdot\nabla)u)\cdot n-U\cdot\nabla_\Sigma h=0,
\]
that is, 
\begin{equation}\label{eq:111} 
v_h\cdot n=U\cdot\nabla_\Sigma h-h((n\cdot\nabla)u)\cdot n.
\end{equation}

At the boundary, we claim that \(((n\cdot\nabla)u)\cdot n=-\diver_\Sigma U\). Indeed, the orthonormal frame \(e_1,e_2,n\) gives
\[
0=\diver u=\diver_\Sigma U+((n\cdot\nabla)u)\cdot n.
\]
To justify the decomposition,  we write the divergence operator in that orthonormal frame 
\[
\diver u=\sum_{\alpha=1}^2e_\alpha\cdot (e_\alpha\cdot\nabla)u
                          +n\cdot (n\cdot\nabla)u.
\]
The first sum is precisely
the definition of \(\diver_\Sigma U\).  
This implies 
\(((n\cdot\nabla)u)\cdot n=-\diver_\Sigma U\).

Substituting this into \eqref{eq:111} and using the product rule, we get
$$v_h\cdot n=U\cdot\nabla_\Sigma h+h\diver_\Sigma U=\diver_\Sigma(hU)=g_h.$$
This proves equation \eqref{eq:vnormal}. 

The moving-boundary differentiation first gives the equality of \(H^{1/2}\) traces. Since $g_h$ is smooth, starting from \(v_h\in H^1\), applying  
\eqref{eq:regularity} with \(s=1\) we  obtain \(v_h\in H^2\). More generally, if \(v_h\in H^j\), its equation and normal datum give
\[
 \|v_h\|_{H^{j+1}}
 \leq C_j\bigl(\lambda\|v_h\|_{H^j}
       +\|g_h\|_{H^{j+1/2}(\Sigma)}+\|v_h\|_{L^2}\bigr),
 \qquad j\geq1.
\]
Every term on the right is finite. Induction gives membership in all integer Sobolev spaces. So using Sobolev embedding, we have \(v_h\in C^\infty(\overline\Omega)\). All subsequent boundary identities may therefore also be understood pointwise.

\begin{samepage}
\emph{Normalization.}
Using the volume Jacobian \(J_t\) defined in Section~\ref{sec:spectral}, changing variables in the normalization gives
\(1=\int_\Omega|u_t\circ\Phi_t|^2J_t\dd x\). Since
\(\dot J_0=\diver X\), differentiation yields
\begin{align*}
0&=2\int_\Omega u\cdot\bigl(v_h+(X\cdot\nabla)u\bigr)\dd x
       +\int_\Omega|u|^2\diver X\dd x\\
 &=2\ip{v_h}{u}+\int_\Omega\diver(|u|^2X)\dd x
  =2\ip{v_h}{u}+\int_\Sigma h|U|^2\dd\sigma.
\end{align*}
The last integral is zero, so equation \eqref{eq:vn} follows.
\end{samepage}

\emph{Transport of the flux constraints.}
Define the pullback field of eigenfield $ u_t $ as%Piola
\[
\widehat u_t(x):=J_t(x)[D\Phi_t(x)]^{-1}u_t(\Phi_t(x)),\qquad \forall x\in \Omega.
\]

We claim that  the following flux change-of-variables formula holds, that is,
for any oriented relative surface \(\mathcal C\subset\overline\Omega\), 
\[
\int_{\mathcal C}\widehat u_t\cdot\nu_{\mathcal C}\dd\sigma
=\int_{\Phi_t(\mathcal C)}u_t\cdot\nu_{\Phi_t(\mathcal C)}\dd\sigma_t.
\]
Indeed, let
\(Z=Z(s_1,s_2)\) be an oriented parametrization of a piece of a
relative cut, and denote \(M=D\Phi_t(Z(s_1,s_2))\). The original
oriented area vector is \(Z_{s_1}\times Z_{s_2}\). The transformed
one is
\[
\partial_{s_1}(\Phi_t\circ Z)\times
\partial_{s_2}(\Phi_t\circ Z)
 =MZ_{s_1}\times MZ_{s_2}
 =(\det M)M^{-T}(Z_{s_1}\times Z_{s_2}).
\]
The last equality follows from the scalar triple product, that is, for
any vectors \(b_1,b_2,b_3\),
\[
\bigl((Mb_1)\times(Mb_2)\bigr)\cdot Mb_3
 =\det M\,(b_1\times b_2)\cdot b_3.
\]
Since \(M\) is invertible and \(Mb_3\) ranges over all vectors,
this identity determines the transformed area vector.
The determinant is positive for small \(t\), so the transported
orientation agrees with the original one. Taking the scalar
product with the moving field now gives
\[
u_t(\Phi_t(Z))\cdot
 \bigl[J_tM^{-T}(Z_{s_1}\times Z_{s_2})\bigr]
 =\bigl[J_tM^{-1}u_t(\Phi_t(Z))\bigr]
       \cdot(Z_{s_1}\times Z_{s_2}).
\]
Integration on a parametrization   
gives the above flux change-of-variables formula.
Since $ u_t $ is flux-free, for any oriented relative surface \(\mathcal C\subset\overline\Omega\) and any $ t $, we have
\[
\int_{\mathcal C}\widehat u_t\cdot\nu_{\mathcal C}\dd\sigma
  =\int_{\Phi_t(\mathcal C)}u_t\cdot\nu_{\Phi_t(\mathcal C)}\dd\sigma_t=0.
\]

We also claim that $ \widehat u_t $ preserves divergence free and tangency. 
Indeed,  
for \(f\in H^1(\Omega)\),
the ordinary volume change of variables gives
\[
\int_\Omega\widehat u_t\cdot\nabla f\dd x
 =\int_{\Omega_t}u_t\cdot
       \nabla(f\circ\Phi_t^{-1})\dd y=0.
\]
This is the weak divergence-free tangency condition for \(u_t\).  
Thus
\(\widehat u_t\in\mathcal K(\Omega)\), a fixed closed linear space of $ \B(\Omega) $. By formula \eqref{eq:hodge}, on this fixed domain for any $ t $
\begin{equation}\label{eq: harmonic ortho}
\ip{\widehat u_t}{H_j}=0\qquad(1\leq j\leq d_{\rm top}). 
\end{equation}
Note that the basis fields \(H_j\) in this equation do not depend on \(t\),
and we do not extend them to \(\Omega_t\) or assume that a fixed
extension would remain harmonic and tangent there.

Define $ \dot{\widehat u}_0:=\partial_t  \widehat u_t|_{t=0} $. To differentiate the pullback,  each of its three factors in the definition of $\widehat u_t$ must be
differentiated. At a fixed point \(x\),
\[
D\Phi_t=I+tDX+o(t),\qquad
J_t=1+t\operatorname{tr}(DX)+o(t),\qquad
[D\Phi_t]^{-1}=I-tDX+o(t).
\]
The determinant expansion gives \(\dot J_0=\diver X\).
The inverse expansion follows by differentiating the matrix
identity \([D\Phi_t]^{-1}D\Phi_t=I\). The inverse here is the
matrix inverse at the same original point \(x\).

Using \(\left.\frac d{dt}\right|_{t=0}(u_t\circ\Phi_t)=v_h+(X\cdot\nabla)u\) and \(\frac{d}{dt}\big|_{t=0}[D\Phi_t]^{-1}=-DX\), we obtain
\begin{align*}
\dot{\widehat u}_0
 &=v_h+(X\cdot\nabla)u-(DX)u+(\diver X)u\\
 &=v_h-\curl(X\times u).
\end{align*}
Here for the last equality we used
\[
\curl(X\times u)=X\diver u-u\diver X
                 +(u\cdot\nabla)X-(X\cdot\nabla)u
\]
and \(\diver u=0\).
Hence differentiating the   fixed-domain orthogonality equation \eqref{eq: harmonic ortho} at $ t=0 $, we have
\[
0=\left.\frac d{dt}\right|_{t=0}\ip{\widehat u_t}{H_j}
 =\ip{v_h}{H_j}-\ip{\curl(X\times u)}{H_j}.
\]
Note that the curl integration-by-parts formula is  
\[
\int_\Omega\curl A\cdot B\dd x
 =\int_\Omega A\cdot\curl B\dd x
  +\int_\Sigma(n\times A)\cdot B\dd\sigma.
\]
Applying it with \(A=X\times u\), \(B=H_j\), and using the fact that \(\curl H_j=0\) and
\(n\times(X\times u)=X(n\cdot u)-u(n\cdot X)=-hU\),
we have for each fixed \(j\) 
\begin{align*}
\ip{v_h}{H_j}
 &=\ip{\curl(X\times u)}{H_j}\\
 &=\int_\Omega(X\times u)\cdot\curl H_j\dd x
       +\int_\Sigma[n\times(X\times u)]\cdot H_j\dd\sigma\\
 &=0-\int_\Sigma h\,U\cdot H_j\dd\sigma.
\end{align*}
This proves
exactly equation \eqref{eq:vmoments}. 
The right-hand side of the above identity records the effect of
transporting the full set of flux constraints, and need not vanish, which implies that
\(v_h\) itself is generally not in the zero-flux space.

\emph{Uniqueness and linearity of $ v_h $.}
We first prove uniqueness. 
If two fields satisfy the   system \eqref{eq:vpde}-\eqref{eq:vmoments}, their difference \(z\)
is divergence-free, tangent, and orthogonal to every \(H_j\). Hence \(z\in\mathcal K(\Omega)\) by formula \eqref{eq:hodge}, and \(\curl z=\lambda z\in\mathcal K(\Omega)\). It is therefore an
eigenfield of the first positive eigenvalue $ \lambda $. From the simplicity of $\lambda_1$, we get \(z=au\) for some constant $a$,
,and \(\ip{z}{u}=0\) implies that \(a=0\).
This also guarantees the independence of the chosen extension \(X\) and path $ \Phi_t $.
Finally, since the system \eqref{eq:vpde}-\eqref{eq:vmoments} is linear with respect to $ h $, by uniqueness  it is straightforward to prove that $ v_h $ is also linear in $ h $.

\end{proof}

\begin{samepage}
The linearized system \eqref{eq:vpde}-\eqref{eq:vmoments} determines the response \(v_h\) from \(h\). By differentiating the first-order Hadamard formula as in Proposition \ref{prop:Hadamard-time}, we now give the vector second-order Hadamard formula expressed in terms of the second fundamental form $ \Pi $ and $ v_h $.

\begin{proposition}\label{prop:Hessian}
For a path $\Phi_t$ as in Lemma~\ref{lem:path}, and with \(v_h\) defined in
Lemma~\ref{lem:linear},
\begin{equation}\label{eq:Hessian}
\left.\frac{d^2}{dt^2}\right|_{t=0}\lambda_1(\Omega_t)
 =Q(h):=2\lambda\int_\Sigma
       \bigl(\II(U,U)h^2-h\,U\cdot v_h\bigr)\dd\sigma.
\end{equation}
Thus at a  local optimal domain, \(Q(h)\geq0\) for every smooth \(h\)
with zero total mean.
\end{proposition}
\end{samepage}
\begin{proof}
\emph{The volume constraint.}
We use \(W_t,h_t\) and the zero-mean identity from Proposition~\ref{prop:Hadamard-time}.
With the fixed constant \(c=1/(3\text{Vol}(\Omega))\), formula \eqref{eq:Hadamard-time} can
therefore be written, for every small \(t\), as
\[
\lambda'(t)=-\lambda(t)
       \int_{\Sigma_t}h_t(|u_t|^2-c)\dd\sigma_t.
\]

\emph{Differentiation on the fixed boundary.} We define the integral
$$\mathfrak I(t):=\int_{\Sigma_t}h_t(|u_t|^2-c)\dd\sigma_t,$$
and denote \(j_t\) the surface Jacobian of \(\Phi_t|_\Sigma\). So
\(\mathrm d\sigma_t(\Phi_t(x))=j_t(x)\mathrm d\sigma(x)\) and \(j_0=1\).
Writing \(\widetilde u_t=u_t\circ\Phi_t\) and \(\widetilde h_t=h_t\circ\Phi_t\), then the integral
is $$\mathfrak I(t)=\int_\Sigma \widetilde h_t(|\widetilde u_t|^2-c)j_t\dd\sigma.$$
We claim  that $ \mathfrak I(t) $ is differentiable. Indeed by Proposition~\ref{lem:analytic}, \(\widetilde u_t|_\Sigma\) is differentiable in
\(H^{1/2}(\Sigma)\), which embeds continuously in \(L^4(\Sigma)\). This ensures the differentiability of  $ \mathfrak I(t) $. At \(t=0\), we have \(\widetilde h_0=h\), \(\widetilde u_0=U\), and \(|U|^2-c=0\) pointwise.
The ordinary product rule therefore implies
\begin{align*}
\mathfrak I'(0)=\int_\Sigma\bigl[&\dot{\widetilde h}_0(|U|^2-c)
  +2h\,U\cdot\dot u^{\mathrm{mat}}
  +h(|U|^2-c)\dot j_0\bigr]\dd\sigma
 =2\int_\Sigma h\,U\cdot(v_h+h(n\cdot\nabla)u)\dd\sigma.
\end{align*}
Here both the   term with \(\dot{\widetilde h}_0\) and the area-change term
vanish, and \(\mathfrak I(0)=0\) eliminates the derivative of \(\lambda(t)\).
Thus we have  
\begin{equation}\label{eq:preQ}
\lambda''(0)=-2\lambda\int_\Sigma
             h\,U\cdot(v_h+h(n\cdot\nabla)u)\dd\sigma.
\end{equation}

\emph{The curvature term.}
We claim that \(U\cdot((n\cdot\nabla)u)=-\II(U,U)\). The idea is to use the
Beltrami equation and differentiate boundary tangency.
Note that 
\[
(u\cdot\nabla)u=\tfrac12\nabla|u|^2-u\times\curl u.
\]
Since \(\curl u=\lambda u\),  
\(u\times\curl u=\lambda(u\times u)=0\). Therefore we have
\[
(u\cdot\nabla)u=\tfrac12\nabla|u|^2
\quad\hbox{in }\Omega.
\]
Smoothness up to \(\Sigma\) allows taking the boundary trace of
this interior identity, so the above identity also holds on boundary $\Sigma$. Note that \(u=U\) at a boundary point, so by extracting only the normal component of the above result, we have
\[
n\cdot((U\cdot\nabla)u)=\tfrac12n\cdot\nabla|u|^2
           =\tfrac12\partial_n|u|^2.
\]
Using the Cartesian product rule in the same normal direction \(n\), we also have
\[
\tfrac12\partial_n|u|^2
 =\tfrac12\sum_{a=1}^3n_a\partial_a\left(\sum_{b=1}^3u_b^2\right)
 =\sum_{b=1}^3u_b((n\cdot\nabla)u)_b=U\cdot((n\cdot\nabla)u)
 \quad\hbox{on }\Sigma.
\]
Thus we get \(U\cdot((n\cdot\nabla)u)=n\cdot((U\cdot\nabla)u)\).  

It remains to calculate \(n\cdot((U\cdot\nabla)u)\).  
Fix
\(x\in\Sigma\) and choose a smooth surface curve \(\gamma\) with
\(\gamma(0)=x\), \(\gamma'(0)=U(x)\). Note that such a curve exists in any
local coordinate chart on the surface. For all its parameter
values, \(u(\gamma(s))\cdot n(\gamma(s))=0\). Using the one-variable
product and chain rules at zero, we have
\[
0=\left.\frac d{ds}\right|_{t=0}
       \bigl(u(\gamma(s))\cdot n(\gamma(s))\bigr)
 =(U\cdot\nabla)u(x)\cdot n(x)+U(x)\cdot (U\cdot\nabla)n(x).
\]
By formula  \eqref{eq:II}, the second term is exactly \(\II_x(U(x),U(x))\). Thus we get
\[
0= ((U\cdot\nabla)u)\cdot n+\II(U,U).
\]
Combining these identities, we have on $ \Sigma $
\[
U\cdot((n\cdot\nabla)u)=-\II(U,U).
\]
Substitution into equation \eqref{eq:preQ} yields
\begin{align*}
\lambda''(0)
 &=-2\lambda\int_\Sigma h\,U\cdot v_h\dd\sigma
        -2\lambda\int_\Sigma h^2\,U\cdot((n\cdot\nabla)u)\dd\sigma\\
 &=-2\lambda\int_\Sigma h\,U\cdot v_h\dd\sigma
        +2\lambda\int_\Sigma h^2\II(U,U)\dd\sigma\\
 &=2\lambda\int_\Sigma
       \bigl(\II(U,U)h^2-h\,U\cdot v_h\bigr)\dd\sigma.
\end{align*}
This proves formula \eqref{eq:Hessian}. If \(\Omega\) is a local minimizer, the twice differentiable real
function \(t\mapsto\lambda_1(\Omega_t)\) has a local minimum at zero,
which gives \(Q(h)\geq0\).

\end{proof}

The symmetric bilinear form $Q$ associated with the Hessian  is defined by 
\begin{equation*}
 Q[h, \widetilde{h}]:=  2 \lambda \int_{\Sigma} \Pi(U, U) h \widetilde{h} \mathrm{~d} \sigma \\
  -\lambda \int_{\Sigma}\left(h U \cdot v_{\widetilde{h}}+\widetilde{h} U \cdot v_h\right) \mathrm{d} \sigma .   
\end{equation*}
Since $v_h$ is linear with respect of $h$, $Q$ is a bilinear form and $Q[h, h]=Q(h)$. We will use this definition in the proof of Proposition \ref{thm:local}.

\begin{remark}
This proposition shows the second-order Hadamard formula for general domains, without any axisymmetry conditions. In the proof, for the meanings of the normal derivatives, the outward normal \(n(x)\) points away from the domain, so \(x-sn(x)\in\Omega\) for all sufficiently small \(s>0\). Consequently
\[
(n\cdot\nabla)u(x)=\lim_{s\to 0} \frac{u(x)-u(x-sn(x))}{s}.
\]
This is the one-sided interior derivative, determined by the given eigenfield.  
Similarly, \((U\cdot\nabla)n\) is computed along \(\Sigma\) and is independent of any extension of \(n\) away from the surface.

Finally, \(|U|^2=c\) means that it has zero tangential derivative on \(\Sigma\). However, it does not imply \(\partial_n|u|^2=0\). The normal derivative is instead fixed by the identity just proved. With the chosen normal, a sphere of radius \(R\) centered at the origin has \(n=x/R\) and \((\tau\cdot\nabla) n=\tau/R\), so \(\II(\tau,\tau)=|\tau|^2/R>0\) for nonzero tangent \(\tau\). This confirms the sign convention used in the calculation.

\end{remark}

\subsection{A reduced div--curl estimate}\label{sec:estimate}

The sign of the Hessian $ Q(h) $ in Proposition \ref{prop:Hessian} now depends on comparing a  curvature term integral with the response to Eulerian derivative term integral. Notice that the normal datum of \(v_h\) in equation \eqref{eq:vnormal} is in general nonzero, so the spectral estimate for the flux-free curl operator does not apply directly. We first give estimates of arbitrary tangent \(H^1\) fields.  

The following lemma gives the classical normal boundary div--curl inequality,
see also Schwarz's monograph \cite{Schwarz}.  

\begin{lemma}\label{lem:gaffney}
There is \(C=C(\Omega)\) such that every \(w\in H^1(\Omega;\R^3)\)
with \(w\cdot n=0\) satisfies
\begin{equation}\label{eq:gaffney}
\norm{w}_{H^1}\leq C\bigl(
\norm{\curl w}_{L^2}+\norm{\diver w}_{L^2}+\norm{w}_{L^2}\bigr).
\end{equation}
\end{lemma}
\begin{proof}
First let \(w\) be smooth. In Euclidean coordinates, summing repeated
indices,
\[
|\curl w|^2+|\diver w|^2-|\nabla w|^2
  =\partial_iw_i\,\partial_jw_j-\partial_iw_j\,\partial_jw_i.
\]
Integrating the two mixed terms by parts gives
\begin{align*}
\int_\Omega\partial_iw_i\,\partial_jw_j
 &=\int_\Sigma n_iw_i\,\partial_jw_j
       -\int_\Omega w_i\partial_i\partial_jw_j,\\
\int_\Omega\partial_iw_j\,\partial_jw_i
 &=\int_\Sigma n_jw_i\,\partial_iw_j
       -\int_\Omega w_i\partial_j\partial_iw_j.
\end{align*}
The interior terms agree because mixed partial derivatives
commute. Subtracting the second equation from the first, we have
\[
\int_\Omega\bigl(|\curl w|^2+|\diver w|^2-|\nabla w|^2\bigr)
 =\int_\Sigma\bigl((w\cdot n)\diver w-n\cdot((w\cdot\nabla)w)\bigr).
\]
Since \(w\) is tangent, differentiating \(w\cdot n=0\) in its own
direction gives \(n\cdot((w\cdot\nabla)w)=-\II(w,w)\). This implies that
\begin{equation}\label{eq:gaffneyidentity}
\int_\Omega\bigl(|\curl w|^2+|\diver w|^2-|\nabla w|^2\bigr)
 =\int_\Sigma\II(w,w).
\end{equation}
The absolute value of the right-hand side of equation \eqref{eq:gaffneyidentity} is bounded by  
\(C\norm{w}_{L^2(\Sigma)}^2\). Using the trace interpolation
inequality  proved in Lemma~\ref{app:trace}, we have
\[
\norm{w}_{L^2(\Sigma)}^2
 \leq\varepsilon\norm{\nabla w}_{L^2}^2
             +C_\varepsilon\norm{w}_{L^2}^2.
\]
Choosing \(\varepsilon\) small,  the gradient term can be absorbed and this proves equation 
\eqref{eq:gaffney}. Density argument then  gives equation \eqref{eq:gaffney} for any $ H^1 $ field with tangential boundary condition.
 
\end{proof}

The preceding estimate \eqref{eq:gaffney} still contains the full \(L^2\) norm. The following result gives a reduced div--curl estimate for the $ H^1 $ divergence-free field with tangential boundary condition, with  the \(L^2\) norm term on the right side replaced by a finite number of scalar products.

\begin{lemma}\label{lem:reduced}
There is \(C=C(\Omega,\lambda)\) such that every \(w\in H^1\) with \(\diver w=0\) and \(w\cdot n=0\) satisfies
\begin{equation}\label{eq:reduced}
\norm{w}_{H^1}\leq C\left(
\norm{(\curl-\lambda)w}_{L^2}
+|\ip{w}{u}|+\sum_{j=1}^{d_{\rm top}}|\ip{w}{H_j}|\right).
\end{equation}
\end{lemma}
\begin{proof}
We first prove the same estimate with the left-hand side replaced
by \(\norm{w}_{L^2}\), that is, 
\begin{equation*} 
\norm{w}_{L^2}\leq C\left(
\norm{(\curl-\lambda)w}_{L^2}
+|\ip{w}{u}|+\sum_{j=1}^{d_{\rm top}}|\ip{w}{H_j}|\right).
\end{equation*}
Otherwise there is a sequence \(w_\ell\) of the stated type, normalized by \(\norm{w_\ell}_{L^2}=1\),
for which the entire right-hand side tends to zero as $ \ell\to \infty $. Writing
\(\curl w_\ell=(\curl-\lambda)w_\ell+\lambda w_\ell\)
and using Lemma~\ref{lem:gaffney}, we get that \(w_\ell\) is bounded  in \(H^1\).
A subsequence converges weakly in \(H^1\) and strongly in \(L^2\)
to some \(w\in H^1\), with \(\norm{w}_{L^2}=1\).
Weak continuity of divergence and the normal trace gives
\(\diver w=0\), \(w\cdot n=0\).
Passing the equation and every moment to the limit,  we obtain
\[
\curl w=\lambda w,\qquad
\ip{w}{u}=0,\qquad \ip{w}{H_j}=0\quad(1\leq j\leq d_{\rm top}).
\]
By formula \eqref{eq:hodge}, \(w\in\K(\Omega)\) and
\(\curl w=\lambda w\in\K(\Omega)\). So the limit $ w $ belongs to \(\mathcal D(A_\Omega)\), even though this was not required of the approximating fields.
By simplicity, \(w\) is a multiple of \(u\). Then orthogonality makes it
zero. This contradicts its unit $ L^2 $ norm of $w$. Thus the \(L^2\) estimate is proved. Inserting it into equation
\eqref{eq:gaffney} and replacing \(\curl w\) by
\((\curl-\lambda)w+\lambda w\), we  obtain equation \eqref{eq:reduced}.
\end{proof}

\subsection{Harmonic lifting and oscillation estimates}
This subsection shows some harmonic lifting and   oscillation estimates, which will be used in constructing volume-preserving deformation such that the second-order Hadamard Hessian  is negative. We use the normal datum \(g_h\) defined in equation \eqref{eq:vnormal}.

Before selecting an oscillatory family, the Eulerian derivative term estimate in formula \eqref{eq:Hessian} will be proved for an arbitrary smooth speed $ h $. Let us define
\[
 M(h):=\sum_{j=1}^{d_{\rm top}}
          \left|\int_\Sigma hU\cdot H_j\dd\sigma\right|.
\]
The idea is to separate the part of $ v_h $ carrying \(g_h\) from the part to which the
reduced div--curl estimate in Lemma \ref{lem:reduced} applies. Notice that a harmonic gradient field has zero divergence and
can match the normal datum. Subtracting it leaves a tangent field.
The  contribution of the gradient field term  
can then be computed in the interior by the Neumann energy identity.

\begin{lemma} 
\label{lem:general-response}
For a smooth   speed \(h\) of zero total mean, there is a unique
smooth function \(p_h\) satisfying
\begin{equation}\label{eq:Neumann}
 \Delta p_h=0\quad\hbox{in }\Omega,\qquad
 \partial_np_h=g_h\quad\hbox{on }\Sigma,\qquad
 \int_\Omega p_h\dd x=0.
\end{equation}
Set \(w_h=v_h-\nabla p_h\). Then there is a constant $C$ depending only on
the fixed stationary domain and eigenvalue such that
\begin{align}
 \|\nabla p_h\|_{L^2(\Omega)}
       &\le C\|g_h\|_{H^{-1/2}(\Sigma)},\label{eq:lift}\\
 \|w_h\|_{H^1(\Omega)}
       &\le C\bigl(\|g_h\|_{H^{-1/2}(\Sigma)}+M(h)\bigr),
                                                   \label{eq:wsmall}\\
 \left|\int_\Sigma hU\cdot v_h\dd\sigma\right|
       &\le C\Bigl\{\|h\|_{H^{-1/2}(\Sigma)}
              \bigl(\|g_h\|_{H^{-1/2}(\Sigma)}+M(h)\bigr)
                       +\|g_h\|_{H^{-1/2}(\Sigma)}^2\Bigr\}.
                                                   \label{eq:general-response}
\end{align}
\end{lemma}
 
\begin{proof}
\emph{The Neumann problem.}
Since \(g_h=\diver_\Sigma(hU)\) is a surface divergence, it has zero total mean on $ \Sigma $,  
 that is, \(\int_\Sigma g_h \dd\sigma=0\).
For the existence of solutions to system \eqref{eq:Neumann}, on subspace
\[
 \mathcal P_0=\{p\in H^1(\Omega):\int_\Omega p\dd x=0\},
\]
let us consider the weak solution of system \eqref{eq:Neumann}, or equivalently, 
\begin{equation}\label{eq:Nuemann -weak}
 \int_\Omega\nabla p_h\cdot\nabla f\dd x
=\langle g_h,f|_\Sigma\rangle_{-1/2,1/2}
\qquad(\forall f\in\mathcal P_0).
\end{equation}
Then Poincare's inequality in Lemma~\ref{app:Poincare} makes the gradient inner product a complete
Hilbert inner product on \(\mathcal P_0\). The trace theorem bounds
the right-hand side by
\(C\|g_h\|_{H^{-1/2}}\|\nabla f\|_{L^2}\).
The Riesz representation theorem therefore gives a unique weak solution.

Testing equation \eqref{eq:Nuemann -weak} with \(p_h\), and  using trace and Poincare's inequalities, we have
\[
 \|\nabla p_h\|_{L^2}^2
 \le C\|g_h\|_{H^{-1/2}}\|p_h\|_{H^1}
 \le C'\|g_h\|_{H^{-1/2}}\|\nabla p_h\|_{L^2}.
\]
This proves equation \eqref{eq:lift}. Smooth data and the
smooth boundary imply smoothness by Neumann regularity. The estimate
is uniform in \(h\), that is, the constant $ C $ in independent of $ h $.  

\emph{The tangent remainder.}
We claim that $ w_h $ satisfies the following system  
\[
 \diver w_h=0,\qquad w_h\cdot n=0,\qquad
 (\curl-\lambda)w_h=\lambda\nabla p_h.
\]
Recall the definition \(w_h=v_h-\nabla p_h\). This implies $ \diver w_h=\diver v_h-\Delta p_h=0 $, and $ w_h\cdot n=v_h\cdot n-\partial_np_h =0 $. From \((\curl-\lambda)\nabla p_h=-\lambda\nabla p_h\),
we have $ (\curl-\lambda)w_h=\lambda\nabla p_h. $

For every divergence-free tangent field \(Z\),
\[
 \langle\nabla p_h,Z\rangle
 =\int_\Sigma p_h Z\cdot n\dd\sigma
                       -\int_\Omega p_h\diver Z\dd x=0.
\]
Taking \(Z=u,H_1,\ldots,H_{d_{\rm top}}\) into this formula, and applying
Lemma~\ref{lem:linear}, we get
\[
 \langle w_h,u\rangle=0,\qquad
 \langle w_h,H_j\rangle=-\int_\Sigma hU\cdot H_j\dd\sigma.
\]
Using Lemma~\ref{lem:reduced} and estimate \eqref{eq:lift}, we have
\[
 \|w_h\|_{H^1}\le C\bigl(
       \lambda\|\nabla p_h\|_{L^2}+M(h)\bigr),
\]
which proves equation \eqref{eq:wsmall}.  

\emph{The boundary pairings.}
Using the trace continuity, smooth multiplication by \(U\), and duality, we have
\begin{align*}
 \left|\int_\Sigma hU\cdot w_h\dd\sigma\right|
 &\le \|h\|_{H^{-1/2}(\Sigma)}
                \|U\cdot(w_h|_\Sigma)\|_{H^{1/2}(\Sigma)}\\
 &\le C\|h\|_{H^{-1/2}(\Sigma)}\|w_h\|_{H^1(\Omega)}.
\end{align*}
The gradient term is calculated by an exact energy identity. By tangency of \(U\), surface integration by parts, and the weak Neumann equation \eqref{eq:Nuemann -weak}, we get
\begin{equation}\label{eq:gradientenergy}
\begin{split}
 \int_\Sigma hU\cdot\nabla p_h\dd\sigma
 &=-\int_\Sigma\diver_\Sigma(hU)p_h\dd\sigma\\
 &=-\langle g_h,p_h|_\Sigma\rangle_{-1/2,1/2}
   =-\int_\Omega|\nabla p_h|^2\dd x.
\end{split}
\end{equation}
Since \(v_h=w_h+\nabla p_h\), combining the last two pairings
with equations \eqref{eq:lift} and \eqref{eq:wsmall}, we proves equation 
\eqref{eq:general-response}.

\end{proof}

The estimate involves the speed, the normal datum, and the harmonic
moments. For the $w_h$ term, it is controlled by reduced div-curl estimate \eqref{eq:reduced} and trace
duality. For the gradient term, surface integration by parts converts
\(hU\) to \(g_h\), so the energy is bounded by the square of
\(\|g_h\|_{H^{-1/2}}\).

\subsection{High-frequency perturbations and their estimates}\label{sec:oscillation}

The following non-existence criterion is the key  of this section.  In fact, this non-existence argument is stronger than Theorem \ref{thm:cavities}. Based on this, we can  exclude both general domains with cavities and axisymmetric domains with multiply connected meridional section.

Let $ k>0 $ be an integer. The key idea is that as long as there is a point at boundary $ \Sigma $ where the second fundamental form is negative, we can then construct a local high-frequency deformation around this point such that the second Hadamard Hessian $ Q(h_k) $ is negative when $ k $ sufficiently large. Therefore, this domain is not   a local optimal domain for the first positive eigenvalue of the GY flux-free curl operator. 
\begin{proposition}\label{thm:local}
Suppose that \(\lambda=\lambda_1(\Omega)\) is simple, and that \(\Omega\)
is stationary under volume-preserving deformations. Let $u$ be the normalized  
eigenfield with \(\int_\Omega|u|^2=1\), and set \(U=u|_\Sigma\).
If
\(\II(U,U)(p)<0\) at some \(p\in\Sigma\), there are a  smooth function \(a\not\equiv0\) supported in a negative-curvature patch on $ \Sigma $
and smooth  functions \(h_k\) with \(\int_\Sigma h_k \dd\sigma=0\) such that the  second-order Hadamard Hessian satisfies
\begin{equation}\label{eq:mainlimit}
Q(h_k)=\lambda\int_\Sigma \II(U,U)a^2\dd\sigma+O(k^{-1})<0
\end{equation}
for large \(k\). Moreover, the second-order Hadamard Hessian   has infinite Morse index, in the sense
that it is negative definite on subspaces of arbitrarily large finite
dimension in \(C^\infty(\Sigma)\cap\{\int_\Sigma h\dd\sigma=0\}\).
\end{proposition}

To construct the speeds in the proposition, we use local coordinates along the nonvanishing boundary field \(U\) and oscillate in the transverse direction. The phase is constant along \(U\), so its derivative cancels from the normal datum of the eigenfield response. We then give some oscillatory estimates and insert them into the Hessian to show  the existence of $ h_k $.

\textbf{Step 1. Construction of the normal speeds.}

\emph{Construction of the phase.}
Assume that \(\II(U,U)\) is negative at a boundary point $ p $. By continuity, we can choose a surface neighborhood \(P_-\) with compact closure in the negative region and fix \(\delta>0\) so that
$$\II(U,U)\leq-\delta\qquad \text{on}\ P_-.$$
Since \(|U|^2=c>0\), we can choose a short transverse curve \(\gamma_{\rm tr}(\eta)\), with   parameter \(\eta\) near zero, through the point $ p $ of this neighborhood at \(\eta=0\). Here transverse means that \(\gamma_{\rm tr}'\) and \(U\) are linearly independent in the tangent plane. Define a flow map \(F(\xi,\eta):(-\bar{\varepsilon}_1,\bar{\varepsilon}_1)\times(-\bar{\varepsilon}_2,\bar{\varepsilon}_2)\to \Sigma \) as the endpoint of motion along \(U\) for parameter time \(\xi\), starting at \(\gamma_{\rm tr}(\eta)\), or equivalently,
\[
\partial_\xi F(\xi,\eta)=U(F(\xi,\eta)),\qquad
F(0,\eta)=\gamma_{\rm tr}(\eta).
\]
Since at the initial point \(F_\xi=U\) and \(F_\eta=\gamma_{\rm tr}'\) are independent,  by the classical theory of ordinary differential equations, there exists a one-to-one coordinate map $ F $  defined for \(\xi\) and \(\eta\) in a sufficiently small rectangle about \((0,0)\).  
After shrinking its rectangle, we can guarantee that the closure of the image of $ F $ is contained in \(P_-\), and denote the image by \(P\).

Let \(\pi_2(\xi,\eta)=\eta\) be the second coordinate projection
and define a phase function $ S:P\to \mathbb{R} $ as 
$$S:=\pi_2\circ F^{-1},$$
or equivalently,
\begin{equation}\label{eq:phaseDefinition}
S(F(\xi,\eta))=\eta.
\end{equation}
So \(S\) is a scalar function defined on the actual surface $ P $.  
Holding
\(\eta\) fixed and differentiating equation \eqref{eq:phaseDefinition} by \(\xi\), the chain rule gives
\[
0=\partial_\xi[S(F(\xi,\eta))]
 =\nabla_\Sigma S(F(\xi,\eta))\cdot F_\xi(\xi,\eta)
 =U(F(\xi,\eta))\cdot\nabla_\Sigma S(F(\xi,\eta)).
\]
Holding \(\xi\) fixed and differentiating equation \eqref{eq:phaseDefinition}  by \(\eta\) gives
\[
1=\partial_\eta[S(F(\xi,\eta))]
 =\nabla_\Sigma S(F(\xi,\eta))\cdot F_\eta(\xi,\eta).
\]
Consequently, we have \(U\cdot\nabla_\Sigma S=0\) and \(\nabla_\Sigma S\neq0\) on $ P $.
The first equality implies that the phase function is constant along each integral curve of $ U $. The second implies that it changes when the integral curve label changes. A simple example is a plane model with \(U=(1,0)\), \(S(x,y)=y\).

\begin{remark*}
We give a remark that only a local phase is required. Coordinates need not be orthogonal,
and their area measure need not be \(\mathrm d\xi\mathrm d\eta\). All ensuing integrals use the actual measure \(\mathrm d\sigma\). Compact support allows zero extension of the oscillatory products
even though \(S\) itself is not defined outside the patch $ P $. 
\end{remark*}

\emph{The volume correction.}
Choose a nonzero function \(a\in C_c^\infty(P)\) and a nonnegative, nonzero function \(\chi_0\in C_c^\infty(P)\). The integral of \(\chi_0\) is strictly positive, so we may set \(\chi=\chi_0/\int_\Sigma\chi_0\dd\sigma\). Then \(\int_\Sigma\chi\dd\sigma=1\). For each positive integer \(k\), define
\begin{equation}\label{eq:characteristic-speeds}
\varepsilon_k:=\int_\Sigma a\cos(kS)\dd\sigma,\qquad
h_k:=a\cos(kS)-\varepsilon_k\chi.
\end{equation}
Both terms extend smoothly by zero, and 
\begin{equation}\label{eq:hmeanzero}
 \int_\Sigma h_k\dd\sigma=\varepsilon_k-\varepsilon_k=0.
\end{equation}
Let \(g_k=\diver_\Sigma(h_kU)\) be the normal datum in equation
\eqref{eq:vnormal}. For each fixed \(k\), Lemma~\ref{lem:path}
realizes \(h_k\) by an exactly volume-preserving deformation.

\begin{figure}[H]
\centering
\begin{tikzpicture}[x=1cm,y=1cm,>=stealth,font=\small]
  \draw[->] (-.2,0)--(5,0) node[right] {$\xi$};
  \draw[->] (0,-.15)--(0,3.35) node[above] {$\eta$};
  \draw[thin] (.25,.2) rectangle (4.55,3.05);
  \begin{scope}
    \clip[rounded corners=10pt] (.65,.5) rectangle (3.6,2.75);
    \foreach \yy in {.5,1.14,1.78,2.42}
      \fill[black!16] (.65,\yy) rectangle (3.6,\yy+.32);
  \end{scope}
  \draw[dashed,rounded corners=10pt] (.65,.5) rectangle (3.6,2.75);
  \foreach \yy in {.73,1.37,2.01,2.65}
    \draw[->,thin] (.4,\yy)--(4.35,\yy);
  \node[anchor=south,fill=white,inner sep=1.2pt] at (2.15,1.37) {$U=F_\xi$};
  \node[fill=white,inner sep=1pt] at (2.13,2.36) {$S=\eta$};
  \node[anchor=north] at (2.2,-.15) {$U\cdot\nabla_\Sigma S=0$};
  \node[anchor=west] at (.72,2.91) {$\supp a$};
  \draw[thick] (4.05,.43) circle (.22);
  \node[anchor=north] at (4.05,.16) {$\chi$};
  \begin{scope}[shift={(6.15,.45)}]
    \draw[->] (0,-.1)--(0,2.8) node[above] {$S$};
    \draw[->] (-1.02,1.3)--(1.2,1.3);
    \draw[thick,domain=0:2.6,samples=100,smooth,variable=\t]
       plot ({.63*cos(4*360*\t/2.6)},{\t});
    \node[anchor=west,align=left] at (1.5,2.22) {$h_k=a\cos(kS)-\varepsilon_k\chi$};
    \node[anchor=west] at (1.5,1.35) {$\displaystyle\int_\Sigma h_k\,\dd\sigma=0$};
    \node[anchor=west] at (1.5,.48) {$\displaystyle\varepsilon_k=\int_\Sigma a\cos(kS)\dd\sigma$};
  \end{scope}
\end{tikzpicture}
\caption{The general construction in local flow coordinates. Horizontal lines are integral curves of \(U\) and level sets of \(S\), and the oscillation varies across them. The envelope is supported strictly inside the coordinate patch. Subtracting \(\varepsilon_k\chi\) enforces the perturbation $h_k$ to have zero total mean. This is a coordinate diagram, not an isometric picture of the boundary $\Sigma$. \(\dd\sigma\) in the integration is the standard surface measure.}
\label{fig:characteristic-construction}
\end{figure}
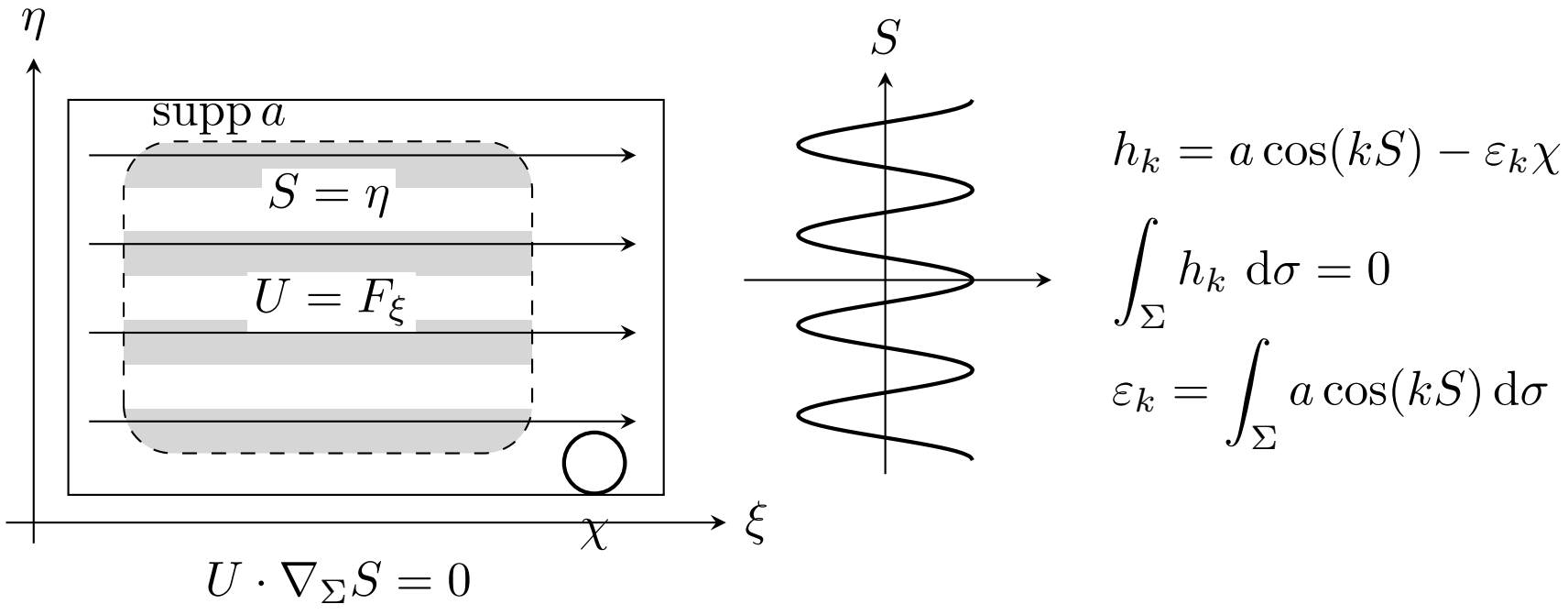

\textbf{Step 2. An oscillatory estimate.}

The $H^{-1}$ and $H^{-\frac{1}{2}}$ norms are defined as those in Section~\ref{sec:spectral}. In the following estimates the domain, phase and amplitude functions are fixed, while the positive integer \(k\) tends to infinity. The constants $ C, C'$ and $C_l $ always depend on  fixed data  and on the number of integrations by parts, and is independent of $ k $.

The idea of  oscillatory estimates is that for functions like $ \cos (kx) $. Notice that the $ L^2 $-norm is generally a non-zero constant, but its $ H^{-s} $-norm is often $ O(k^{-s}) $ for any constant $ s>0 $. This is sufficient for us to determine the order of each term in the second-order Hadamard formula. For example, on the circle of length \(2\pi\), 
\[
 \int_0^{2\pi}\cos(ky)\dd y=0,\qquad
 \int_0^{2\pi}\cos^2(ky)\dd y=\pi,
 \qquad
 \|\cos(ky)\|_{H^{-1/2}}
       =\sqrt\pi(1+k^2)^{-1/4}.
\]
Here the last identity follows from the Laplace eigenvalue \(k^2\). Thus the negative norm tends to zero while the \(L^2\) norm stays equal to \(\sqrt\pi\). The next lemma proves the corresponding local estimate on \(\Sigma\).

\begin{lemma}\label{lem:osc}
Fix a smooth phase function \(S:P\to\mathbb R\)    with \(U\cdot\nabla_\Sigma S=0\) and \(|\nabla_\Sigma S|>0\) on a
surface patch $ P $. Let \(a_0\) be a smooth  function compactly supported in \(P\). 
Extend \(a_0\cos(kS)\) by zero outside \(P\).
Then for every positive integer \(\ell\),
\begin{align}
\left|\int_\Sigma a_0\cos(kS)\dd\sigma\right|
 &\leq C_{\ell} k^{-\ell},\label{eq:rapid}\\
\|a_0\cos(kS)\|_{H^{-1}}&\leq Ck^{-1},&
\|a_0\cos(kS)\|_{H^{-1/2}}&\leq Ck^{-1/2}.
 \label{eq:negativeSob}
\end{align}
The same statements hold with sine in place of cosine.
\end{lemma}
\begin{proof}
 
We choose a smooth cutoff \(\zeta\) equal to 1 near \(\supp a_0\), with compact support in the open subset of \(P\).  On that open subset we set
\[
Y=\zeta\,\frac{\nabla_\Sigma S}{|\nabla_\Sigma S|^2},
\]
and set \(Y=0\) elsewhere on \(\Sigma\). $ Y $ is well-defined since the gradient of \(S\) does not vanish on $ P $. The compact support of \(\zeta\) makes the resulting tangent field smooth. On $ \supp(a_0) $,
\[
Y\cdot\nabla_\Sigma S
 =\frac{|\nabla_\Sigma S|^2}{|\nabla_\Sigma S|^2}=1.
\]

We prove estimate \eqref{eq:rapid} by integration by parts. 
Near  $ \supp a_0 $,
\[
Y\cdot\nabla_\Sigma(\sin(kS))=k\cos(kS),\qquad
Y\cdot\nabla_\Sigma(\cos(kS))=-k\sin(kS).
\]
For any smooth real amplitude function  \(B_0\) supported there, we set
\(\mathscr L B_0=\diver_\Sigma(B_0Y)\). From the surface divergence theorem
and the product rule, we get
\[
 0=\int_\Sigma\diver_\Sigma\bigl(B_0\sin(kS)Y\bigr)\dd\sigma
   =\int_\Sigma \bigl((\mathscr L B_0)\sin(kS)
                      +kB_0\cos(kS)\bigr)\dd\sigma.
\]
Here the vector field under the divergence has compact support in the
patch and is extended by zero. Replacing sine by cosine, we can get the
other identity. So we have 
\begin{align}
\int_\Sigma B_0\cos(kS)\dd\sigma
 &=-k^{-1}\int_\Sigma(\mathscr L B_0)\sin(kS)\dd\sigma,
 \label{eq:realIBPcos}\\
\int_\Sigma B_0\sin(kS)\dd\sigma
 &=k^{-1}\int_\Sigma(\mathscr L B_0)\cos(kS)\dd\sigma.
 \label{eq:realIBPsin}
\end{align}
Note that there is no patch-boundary term because the amplitude function is zero near
that boundary and differentiation does not enlarge its support.

Using equations \eqref{eq:realIBPcos} and \eqref{eq:realIBPsin} again, we have
\[
\int_\Sigma a_0\cos(kS)\dd\sigma
 =-k^{-2}\int_\Sigma\mathscr L^2a_0\cos(kS)\dd\sigma.
\]
Generally speaking, each further application changes sine to cosine or cosine to sine, differentiates only the fixed amplitude, and adds a factor \(1/k\). Thus we can continue for any prescribed finite
number of steps and after \(\ell\) steps the integral is, up to a sign, \(k^{-\ell}\) times
the integral of \(\mathscr L^{\ell} a_0\) against a sine or cosine.
Its absolute value is at most \(k^{-\ell}\|\mathscr L^{\ell} a_0\|_{L^1}\), proving equation \eqref{eq:rapid}.

Now we prove the negative norm estimate. 
In equation \eqref{eq:realIBPcos}, we choose \(B_0=a_0\varphi\), where
\(\varphi\) is smooth. From the product rule, we have
\[
\mathscr L(a_0\varphi)
 =\varphi\diver_\Sigma(a_0Y)+a_0Y\cdot\nabla_\Sigma\varphi.
\]
It follows from Cauchy--Schwarz formula that the original integral is bounded by
\[
\frac{C}{k}\bigl(\|\varphi\|_{L^2}
                     +\|\nabla_\Sigma\varphi\|_{L^2}\bigr)
 \leq\frac{C'}{k}\|\varphi\|_{H^1}.
\]
By density and the dual definition, this proves the estimate of \(H^{-1}\)
norm in equation \eqref{eq:negativeSob}. Similar argument shows that $ \|a_0\cos(kS)\|_{H^{-l}}\leq C_lk^{-l} $ for any integer $ l $.  

As for the half-order estimate, with the spectral Sobolev norms defined above, using Cauchy--Schwarz formula we have
\begin{align*}
\|f\|_{H^{-1/2}}^2
 &=\sum_\ell\omega_\ell^{-1/2}|f_\ell|^2\leq\left(\sum_\ell\omega_\ell^{-1}|f_\ell|^2\right)^{1/2}
       \left(\sum_\ell|f_\ell|^2\right)^{1/2}
 =\|f\|_{H^{-1}}\|f\|_{L^2}.
\end{align*}
For \(f=a_0\cos(kS)\), the \(L^2\) norm is uniformly bounded and
the first factor is \(O(k^{-1})\), so the \(H^{-1/2}\) norm of $f$ is
\(O(k^{-1/2})\). For the sine estimate,
based on equation \eqref{eq:realIBPsin} we can also get $\|a_0\sin(kS)\|_{H^{-1}}\leq Ck^{-1}$.   
This proves equation \eqref{eq:negativeSob}.

\end{proof}

\begin{remark*}
The preceding proof uses only real functions. If we express the above estimates in the plural form, equations \eqref{eq:realIBPcos} and \eqref{eq:realIBPsin} can be rewritten by  
\[
Y\cdot\nabla_\Sigma(e^{ikS})=ik e^{ikS},\qquad
\int_\Sigma B_0e^{ikS}\dd\sigma
 =-\frac1{ik}\int_\Sigma(\mathscr L B_0)e^{ikS}\dd\sigma.
\]
Here \(i\) is the imaginary unit, and \(|1/(ik)|=1/k\). It is a
notation for alternating sine and cosine, with no change to the
real deformation speeds or response fields.
\end{remark*}

\textbf{Step 3. Estimates for the constructed speeds}

The choice \(U\cdot\nabla_\Sigma S=0\) is the key to give fine response estimate. Intuitively, taking the surface divergence of \(h_kU\) would usually differentiate the oscillation and produce a factor \(k\), which will make the norm to become uncontrollable when $k$ sufficiently large. Under this choice, the term with factor \(k\) in derivative vanishes. Thus the normal datum, like the speed itself, is an oscillation with fixed amplitude together with the small volume correction.

The  boundary curvature term of second Hadamard formula \eqref{eq:Hessian} is estimated as follows.
\begin{lemma}\label{lem:speeds}
For the amplitude function \(a\) and speeds \(h_k\) in equation
\eqref{eq:characteristic-speeds}, the following estimates hold for
every positive integer \(\ell\):
\begin{align}
\norm{h_k}_{H^{-1/2}}+
\norm{g_k}_{H^{-1/2}}&=O(k^{-1/2}),
   \label{eq:hgsmall}\\
\int_\Sigma h_k\,U\cdot H_j\dd\sigma&=O(k^{-\ell})
                \quad\text{for every }\ell\text{ and }1\leq j\leq d_{\rm top},
                \label{eq:momsmall}\\
\int_\Sigma\II(U,U)h_k^2\dd\sigma
 &=\tfrac12\int_\Sigma\II(U,U)a^2\dd\sigma+O(k^{-\ell})
                \quad\text{for every }\ell.\label{eq:curvaverage}
\end{align}

\end{lemma}

\begin{proof}

From Lemma~\ref{lem:osc}, we have \(|\varepsilon_k|\leq C_{\ell}k^{-\ell}\) for each
\(\ell\), which implies that
\[
\norm{h_k}_{H^{-1/2}}
 \leq\norm{a\cos(kS)}_{H^{-1/2}}
       +|\varepsilon_k|\norm\chi_{H^{-1/2}}=O(k^{-1/2}).
\]

Now we estimate the normal data $ g_k=\diver_\Sigma(h_kU) $. 
The product rule gives
\begin{align*}
\diver_\Sigma(a\cos(kS)U)
 &=\cos(kS)\diver_\Sigma(aU)
   -ka\sin(kS)\,U\cdot\nabla_\Sigma S.
\end{align*}
The last term is zero because \(U\cdot\nabla_\Sigma S=0\). Thus, with fixed smooth amplitudes, we have
\begin{equation}\label{eq:gexplicit}
g_k=\diver_\Sigma(aU)\cos(kS)
                    -\varepsilon_k\diver_\Sigma(\chi U).
\end{equation}
From Lemma~\ref{lem:osc}, we have the bound for \(g_k\)
in equation \eqref{eq:hgsmall}. The cancellation is why the chosen phase is
called characteristic here. It is constant along the flow of \(U\).

Then we estimate the harmonic moments. 
For each fixed \(j\), the scalar function \(M_j=U\cdot(H_j|_\Sigma)\)
is smooth. Therefore
\[
\int_\Sigma h_kM_j\dd\sigma
 =\int_\Sigma aM_j\cos(kS)\dd\sigma
       -\varepsilon_k\int_\Sigma\chi M_j\dd\sigma=O(k^{-\ell})
\]
for every \(\ell\), by the rapid oscillatory integral estimate. The first term tests the oscillation against \(M_j\), a fixed smooth
weight, and the second contains the already small scalar \(\varepsilon_k\).
For any prescribed \(\ell\), summing the finitely many constants over
\(j\) gives \(M(h_k)=O(k^{-\ell})\).  

Finally, note that for the averaged curvature term,  $ \II(U,U) $ is a smooth function defined on $ \Sigma $. 
By expanding the square, we have
\begin{align*}
\int_\Sigma \II(U,U) h_k^2\dd\sigma
 ={}&\tfrac12\int_\Sigma \II(U,U) a^2\dd\sigma
     +\tfrac12\int_\Sigma \II(U,U) a^2\cos(2kS)\dd\sigma\\
 &-2\varepsilon_k\int_\Sigma \II(U,U) a\chi\cos(kS)\dd\sigma
       +\varepsilon_k^2\int_\Sigma \II(U,U)\chi^2\dd\sigma.
\end{align*}
The second term is rapidly decreasing by Lemma~\ref{lem:osc}.
The last two are rapidly decreasing because their integrals are
uniformly bounded and \(\varepsilon_k\) is rapidly decreasing.
This proves equation \eqref{eq:curvaverage}. From assumptions, its leading term is strictly
negative, that is,  \(\int \II(U,U) a^2\leq-\delta\int a^2<0\). So $ \int_\Sigma\II(U,U)h_k^2\dd\sigma $ is negative for large \(k\).

\end{proof}

\begin{remark*}\label{app:phase}
The second fundamental form term in second Hadamard formula contains the square of the speed. Its leading term is the mean of the squared oscillation, which does not vanish. The proof involves several definitions. The flow phase function \(S\) was defined in \eqref{eq:phaseDefinition},
and the auxiliary transverse field \(Y\) was defined in the proof of
Lemma~\ref{lem:osc}.
For the plane model \(U=(1,0)\), \(S(x,y)=y\), one has
\(Y=(0,1)\) on the amplitude support.
The coordinate vector \(F_\eta\) need not equal the auxiliary
field \(Y\). For example, for fixed \(a_*\ne0\), the sheared
chart \(F(\xi,\eta)=(\xi+a_*\eta,\eta)\) has
\(S(x,y)=y\), \(F_\eta=(a_*,1)\), and normalized gradient
\(Y=(0,1)\) on the amplitude support.

\end{remark*}

We can also   estimate the second term of second Hadamard formula \eqref{eq:Hessian}.
\begin{lemma} \label{lem:response}
For the functions $ a $ and $ h_k $ in Lemma~\ref{lem:speeds}, set
\(v_k=v_{h_k}\), \(p_k=p_{h_k}\), and \(w_k=w_{h_k}\).
Then
\begin{equation}\label{eq:response}
 \left|\int_\Sigma h_kU\cdot v_k\dd\sigma\right|=O(k^{-1}).
\end{equation}
\end{lemma}
\begin{proof}
From Lemma~\ref{lem:speeds}, we have
\(\|h_k\|_{H^{-1/2}}+\|g_k\|_{H^{-1/2}}=O(k^{-1/2})\)
and \(M(h_k)=O(k^{-\ell})\) for every positive integer \(\ell\).
We take \(\ell=1\) in the above estimate. The first term on the
right of equation \eqref{eq:general-response} is bounded by  
\(O(k^{-1/2}(k^{-1/2}+k^{-1}))\), and the second term is bounded by    \(O((k^{-1/2})^2)\). Their sum is therefore \(O(k^{-1})\), which proves equation
\eqref{eq:response}.
From the construction in Lemma~\ref{lem:general-response}, we also have
\(\|\nabla p_k\|_{L^2}+\|w_k\|_{H^1}=O(k^{-1/2})\),
which will be used for the mixed terms below.
\end{proof}

Based on the construction and estimates above, we can prove the local criterion as those in Proposition~\ref{thm:local}. We first apply them to one speed $ h_k $, then estimate the mixed terms needed for negative definite subspaces, which implies that the Morse index of second-order Hadamard Hessian is infinite.

\begin{proof}[Proof of Proposition~\ref{thm:local}]
We choose a negative boundary patch $P$, a smooth function $a$ and normal deformations $h_k$, and apply Lemma~\ref{lem:speeds}
and Lemma~\ref{lem:response} in formula \eqref{eq:Hessian}. This gives
\[
Q(h_k)=\lambda\int_\Sigma\II(U,U)a^2\dd\sigma+O(k^{-1}).
\]
The integral is strictly negative because \(a\neq0\) is supported in $P$ where \(\II(U,U)<0\). Thus \(Q(h_k)<0\) for all sufficiently large \(k\). Each such \(k\) is fixed before taking the small
deformation parameter to zero. Although spatial derivatives of \(h_k\) grow with \(k\), for this fixed \(k\), by Lemma~\ref{lem:path}  $\Phi_t(\Omega)$ is a small admissible perturbation  in the \(C^\infty\) topology as $|t|$ sufficiently small. So using Taylor's formula along this path, we have
\[
\lambda_1(\Omega_t)=\lambda+\tfrac12t^2Q(h_k)+o(t^2).
\]
Since \(Q(h_k)<0\), it is strictly smaller than \(\lambda\) for every
sufficiently small nonzero \(t\).  

To prove infinite Morse index, we fix any positive integer \(M\). Choose \(M\) disjoint smaller subdomains in the negative patch and perform the preceding construction in each subdomain, with the mean-zero compensation supported in it. For \(1\leq i\leq M\), we denote the resulting functions by \(h_{i,k}\), their Neumann liftings by \(p_{i,k}\), and the reduced responses by \(w_{i,k}\). The curvature cross terms in the first term of formula \eqref{eq:Hessian} then vanish by disjoint supports. As for the second term of formula \eqref{eq:Hessian}, we claim that for \(i\neq j\),
\[
\left|\int_\Sigma h_{i,k}U\cdot w_{j,k}\dd\sigma\right|
 =O(k^{-1}).
\]
Indeed 
\[
\left|\int_\Sigma h_{i,k}U\cdot w_{j,k}\dd\sigma\right|\leq C\|h_{i,k}\|_{H^{-\frac{1}{2}}(\Sigma)}\|w_{j,k}\|_{H^1(\Omega)}
 =O(k^{-1}).
\]
Moreover, the mixed gradient term satisfies
\begin{align*}
 \int_\Sigma h_{i,k}U\cdot\nabla p_{j,k}\dd\sigma
 &=-\int_\Sigma g_{i,k}p_{j,k}\dd\sigma\\
 &=-\int_\Omega\nabla p_{i,k}\cdot\nabla p_{j,k}\dd x
 =O(k^{-1}),\qquad
 g_{i,k}=\diver_\Sigma(h_{i,k}U).
\end{align*}
Here the first equality is surface integration by parts, and the second is the weak Neumann equation for \(p_{i,k}\)   with test function \(p_{j,k}\). Each gradient has \(L^2\) norm \(O(k^{-1/2})\), so using Cauchy--Schwarz formula we have the last bound.  
The matrix \(Q[h_{i,k},h_{j,k}]\) therefore tends to a diagonal matrix with strictly negative diagonal entries for  fixed \(M\). To prove the negative definiteness, let the limiting
diagonal entries be \(-d_i\), with \(d_i>0\), and set
\(d_* =\min_{1\leq i\leq M}d_i\). For this fixed \(M\),
every component of the error matrix is bounded by \(C_M/k\).
For a real coefficient vector \(b=(b_1,\ldots,b_M)\),
\[
Q\left(\sum_i b_i h_{i,k}\right)
 \leq-d_*\sum_i b_i^2
       +\frac{C_M}{k}\left(\sum_i|b_i|\right)^2
 \leq\left(-d_*+\frac{MC_M}{k}\right)\sum_i b_i^2.
\]
By choosing \(k>2MC_M/d_*\), the last expression is negative
for every nonzero \(b\). Note that the functions
are nonzero with disjoint supports and hence linearly independent.
This implies the existence of negative definite subspaces of every finite dimension.

\end{proof}

\subsection{Inner boundary curvature and exclusion of cavities}

The criterion uses the sign of the second fundamental form in the direction of the boundary eigenfield. If the domain has cavities, at a maximum-distance point of a cavity, a supporting sphere guarantees the existence of points with negative second fundamental form. The curvature of those points is negative in every nonzero tangent direction when measured with the outward normal of the domain. Notice that no information about the direction of the boundary field is then needed.
 
\begin{lemma}\label{lem:ball}
Let \(O\) be a bounded component of \(\R^3\setminus\overline\Omega\).
Then there exists \(p\in\partial O\) and \(R>0\) such that, with the outward
normal of \(\Omega\),
\begin{equation}\label{eq:negativeII}
\II_\Omega(\tau,\tau)\leq-\frac{|\tau|^2}{R}
\qquad\text{for all }\tau\in T_p\Sigma.
\end{equation}
\end{lemma}
\begin{proof}
We choose \(x_0\in O\), and maximize \(|x-x_0|\) on \(\overline O\). Let \(p\) be a maximizer and \(R=|p-x_0|>0\). The maximum occurs on the boundary because the squared distance has no interior maximum. Each boundary point of \(O\) belongs to \(\Sigma\).  
Note that \(\partial O\) is smooth there and its outward normal \(\nu_O\) is opposite to the outward normal \(n\). At the maximizer \(p\), the first derivative of the squared distance vanishes along the tangent plane, so \((p-x_0)/R\) equals either \(\nu_O(p)\) or its negative.
For small \(s>0\), the point \(p-s\nu_O(p)\) is in \(O\). By maximality its squared distance from \(x_0\) is at most \(R^2\), so we have
\[
 -2s(p-x_0)\cdot\nu_O(p)+s^2\leq 0.
\]
It follows that \((p-x_0)\cdot\nu_O(p)>0\), hence \(\nu_O(p)=(p-x_0)/R\). For any smooth surface curve \(\gamma\) with \(\gamma(0)=p\) and \(\gamma'(0)=\tau\), differentiating \(\nu_O\cdot\gamma'=0\) we get \(\nu_O\cdot\gamma''=-\II_O(\tau,\tau)\) at zero. The radial vector \(p-x_0=R\nu_O\) pairs only with this normal component of the acceleration. Differentiating the maximal function along the curve twice, we have
\[
0\geq\left.\frac{d^2}{ds^2}\right|_{s=0}
             |\gamma(s)-x_0|^2
 =2|\tau|^2-2R\II_O(\tau,\tau),
\]
which implies that \(\II_O(\tau,\tau)\geq|\tau|^2/R\).
Along the common boundary the outward normal is \(n=-\nu_O\), so \(\II_\Omega=-\II_O\). This proves equation
\eqref{eq:negativeII}.

\end{proof}

The following lemma shows that a domain must have a cavity whenever the boundary is disconnected. This enables us to prove connectedness of the boundary of local optimal domains.

\begin{lemma} \label{lem:topology}
If a bounded connected smooth domain in \(\R^3\) has at least two boundary components, \(\mathbb R^3\setminus\overline\Omega\) has a bounded connected component.
\end{lemma}
\begin{proof}
By the Jordan separation theorem for closed embedded surfaces, each connected compact embedded boundary surface \(\Sigma_i\) separates \(\R^3\) into a bounded side \(B_i\) and an unbounded side \(E_i\). Since \(\Omega\) is connected and disjoint from \(\Sigma_i\), it must lie entirely in one of these sides.

We claim that at most one component can satisfy \(\Omega\subset B_i\). Indeed, if \(\Omega\subset B_i\cap B_j\), then the two bounded sides intersect. To see this, we use the fact that for two disjoint connected separating surfaces, their bounded sides are either disjoint or nested. The proof is as follows. First we suppose that \(\Sigma_j\subset B_i\). Since the connected unbounded set \(E_i\) does not contain \(\Sigma_j\) and has points arbitrarily far away, we have \(E_i\subset E_j\). Also, since \(\Sigma_i\) is disjoint from \(\Sigma_j\) and \(\Sigma_i\subset\overline{E_i}\), it follows that \(\Sigma_i\subset E_j\), and hence \(\overline{B_j}\subset B_i\). Now we consider the other case \(\Sigma_j\subset E_i\). Then the connected set \(B_i\) is disjoint from \(\Sigma_j\), so it lies entirely either in \(B_j\) or in \(E_j\). In the former case, since the two surfaces are disjoint, we obtain \(\overline{B_i}\subset B_j\). In the latter case, \(B_i\cap B_j=\varnothing\). Combining these cases, we prove the assertion.

Now let us return to the proof of the original proposition. The two bounded sides intersect, so after interchanging the labels \(i\) and \(j\) we may assume that \(\overline{B_i}\subset B_j\). The compact surface \(\Sigma_j\) then has positive distance from \(\overline{B_i}\). It therefore cannot be a boundary component of a domain contained in \(B_i\), which is a contradiction.

Thus, when there are at least two components, there must exist some \(i\) such that \(\Omega\subset E_i\). The connected open set \(B_i\) is disjoint from \(\overline{\Omega}\), and its entire boundary \(\Sigma_i\) lies in \(\overline{\Omega}\). Consequently, a path in \(\R^3\setminus\overline{\Omega}\) cannot leave \(B_i\) without crossing this boundary. Hence \(B_i\) is a bounded component of that complement and the proof is finished.

\end{proof}

\begin{proof}[Proof of Theorem~\ref{thm:cavities}]
Suppose that \(\Omega\) were a local optimal domain with cavities. By Proposition~\ref{prop:first}, its first positive eigenvalue is simple and \(|U|^2=c>0\). At the point in Lemma~\ref{lem:ball},
\[
\II_\Omega(U,U)\leq-c/R<0.
\]
Proposition~\ref{thm:local} then shows the existence of  a volume-preserving deformation with strictly smaller first positive eigenvalue, contradicting local minimality. If the boundary is disconnected, Lemma~\ref{lem:topology} supplies the required cavity. The proof is thus completed. 

\end{proof}

\begin{remark}
The conclusion concerns boundary connectedness, not connectedness of the   domain. We cannot exclude all connected bounded smooth domains.  For example, a solid torus has connected boundary and no bounded complementary component. So this case is not covered by the cavity argument.
\end{remark}

\addtocontents{toc}{\protect\setcounter{tocdepth}{1}}
\section{Multiply connected sections and completion of the axisymmetric theorem}
\label{sec:multi}

A hole in a meridional section sweeps out a cavity in three dimensions provided it stays away from the axis. We verify this first so that the general cavity theorem applies.

\begin{proof}[Proof of Theorem~\ref{thm:main}]
We choose a bounded component \(E\) of \(\mathbb R^2\setminus\overline D\), bounded by an inner boundary curve of \(D\). The coordinate function \(r\) has no interior minimum, so its minimum on \(\overline E\) is attained on \(\partial E\subset\partial D\). Hence one has \(\overline E\subset\{r>0\}\). Rotating \(E\) about the axis, one can produce a bounded connected open set \(\Omega_E\). Its boundary is the rotation of \(\partial E\) and lies in \(\partial\Omega_D\). Since a path leaving \(\Omega_E\) must cross this boundary,  \(\Omega_E\) must be a bounded component of \(\mathbb R^3\setminus\overline{\Omega_D}\).
If \(\Omega_D\) were a local optimum, from Proposition~\ref{prop:first}, the first eigenvalue is simple and the boundary normalized field \(U\) is  nowhere zero. Applying Lemma~\ref{lem:ball} to the cavity \(\Omega_E\), there exists a point such that \(\II(U,U)<0\). Combining this with Proposition~\ref{thm:local}, we get a contradiction.

\end{proof}

Now combining   the above results with the results of Enciso and Peralta-Salas \cite{EPS}, we are able to exclude all the axisymmetric case.  

\begin{proof}[Proof of Theorem~\ref{thm:all-axis}]
Suppose that a bounded connected smooth axisymmetric domain \(\Omega\) were a local optimal domain. From Proposition~\ref{prop:first}, we have a simple first positive eigenvalue and a normalized   eigenfield \(u\) with \(|u|^2=c>0\) on \(\Sigma\). The rotation argument at the start of Section~\ref{sec:sc} applies to this domain and shows that \(u\) is axisymmetric.

From \cite{EPS}, a local optimal domain cannot intersect with the  rotation axis. 
One can intersect \(\Omega\) with the meridional half-plane \(\theta=0\) and call its image in the \((r,z)\) coordinates \(D\).  
Clearly \(\Omega=\Omega_D\). Note that the section is connected and  
\(D\Subset\{r>0\}\). If \(\partial D\) has one component, then \(D\) simply connected, and Theorem~\ref{thm:simply} gives a contradiction. If \(\partial D\) has more than one component, Theorem~\ref{thm:main} gives the contradiction. These cases exclude all the possible smooth connected meridional sections.
\end{proof}

\appendix

\section{Analytic estimates and the zero-flux Hodge description}\label{app:estimates-hodge}
Appendices A-D provide  proofs for several propositions that appear in the paper. Some are direct citations of classic results, while others require further derivation. To ensure completeness, we have provided the proofs in the appendices. Particularly, the conclusion in Section 2, we have given the proofs along with the references.
	
This appendix records the standard estimates used in the div--curl inequality of subsection~\ref{sec:estimate} and the Neumann harmonic lifting in Lemma~\ref{lem:general-response}, and fixes the meaning of the flux conditions used in definition of GY flux-free curl operator and Appendix~\ref{app:variation}.  
The Neumann lifting in Lemma~\ref{lem:general-response} determines a potential only up to an additive constant.  
The following classical Poincar\'e--Wirtinger inequality is needed, see Adams and Fournier \cite{Adams}.	
	\begin{lemma} 
		\label{app:Poincare}
		There is a constant \(C=C(\Omega)\) such that for any $ f\in H^1(\Omega)$ with $\int_\Omega f\dd x=0$ 
		\[
		\|f\|_{H^1(\Omega)}\leq C\|\nabla f\|_{L^2(\Omega)}.
		\qquad
		\]
	\end{lemma}
	
The curvature integral in the div--curl identity is bounded by a constant times the squared \(L^2\) norm of the boundary trace, see Lemma \ref{lem:gaffney}. The following inequality is  used in the proof of the div--curl identity, to eliminate the $\|\nabla f\|_{L^2(\Omega)}^2$ term by introducing some small $\varepsilon$ term.  
This is the small-coefficient form of the Sobolev trace estimate, see   monograph \cite{McLean}.  
	
	\begin{lemma} 
		\label{app:trace}
		For every \(\varepsilon>0\), there is a constant
		\(C_\varepsilon=C_\varepsilon(\Omega)\) such that
		\[
		\|f|_\Sigma\|_{L^2(\Sigma)}^2
		\leq\varepsilon\|\nabla f\|_{L^2(\Omega)}^2
		+C_\varepsilon\|f\|_{L^2(\Omega)}^2
		\qquad(f\in H^1(\Omega)).
		\]
		The estimate also holds componentwise for vector fields.
	\end{lemma}
	
	\begin{proof}
		Fix \(s\in(1/2,1)\). Using the bounded trace theorem and Sobolev
		interpolation \cite{McLean}, we have
		\[
		\|f|_\Sigma\|_{L^2}^2
		\leq C\|f\|_{H^s}^2
		\leq C\|f\|_{L^2}^{2(1-s)}\|f\|_{H^1}^{2s}.
		\]
		Young's inequality bounds the last expression by
		\(\varepsilon\|f\|_{H^1}^2+C_\varepsilon\|f\|_{L^2}^2\).
	By separating the \(H^1\) norm into its gradient and \(L^2\) parts
		and enlarging \(C_\varepsilon\), we prove the claimed estimate.
	\end{proof}
	
\subsection{Relative fluxes and form conventions}
The relative Hodge description identifies all flux constraints with finitely many harmonic moments and provides the closed spaces used in Appendices \ref{app:realization} and \ref{app:variation}. These classical facts are included to fix conventions and make their use in the later estimates explicit.
	
We use the inclusion \(j:\Sigma\hookrightarrow\overline\Omega\) from Section~\ref{sec:spectral}. Let \(\mathrm dV\) be the Euclidean volume form and \(V\) denote the scalar  volume. For a vector field \(v\), the one-form \(v^\flat\) is defined by \(v^\flat(a)=v\cdot a\), and its flux two-form is \(\alpha=\iota_v\mathrm dV\), where \(\alpha(a,b)=\det(v,a,b)\). For any form \(\omega\), \(d\omega\)
is its exterior derivative, \(d_\Sigma\) is exterior differentiation on \(\Sigma\), \(j^*\omega\) is its tangential restriction, and \((\iota_X\omega)(a_1,\ldots)=\omega(X,a_1,\ldots)\). For one-forms, we have
\((\beta\wedge\gamma)(a,b)=\beta(a)\gamma(b)-\beta(b)\gamma(a)\). The pullback \(\Phi^*\omega\) evaluates \(\omega\) on the vectors \(D\Phi\,a_1,\ldots\). The Hodge star of an oriented metric \(g\)
is characterized by \(\eta\wedge *_g\zeta=\langle\eta,\zeta\rangle_g\,\mathrm dV_g\) for forms of the same degree. Let \(g_{\rm Eucl}\) denote the Euclidean metric. In a deformation we write \(\mathfrak g_t=\Phi_t^*g_{\rm Eucl}\) and \(*_t=*_{\mathfrak g_t}\). In particular,
	\[
	d(v^\flat)=\iota_{\curl v}\mathrm dV,\qquad
	d(\iota_v\mathrm dV)=(\diver v)\mathrm dV.
	\]
	
A closed form has exterior derivative zero. A relative form has zero tangential restriction, and an exact relative two-form is \(d\omega\) with \(j^*\omega=0\). Thus divergence-free tangent fields correspond to closed relative two-forms. A relative two-cycle is an oriented surface, or a finite sum of such surfaces, whose boundary lies in \(\Sigma\). Its class belongs to \(H_2(\overline\Omega,\Sigma;\mathbb R)\), where cycles are identified when their difference bounds a three-chain after adding a chain in \(\Sigma\). Its period is \(\int_{\mathcal C}\alpha\), which for a smooth field is the flux through \(\mathcal C\). From Poincare--Lefschetz duality, we get
	\[
	\dim H_2(\overline\Omega,\Sigma;\mathbb R)
	=b_1(\Omega)=d_{\rm top}.
	\]
Consequently a basis of relative cycles gives all independent flux conditions.
	
The relative Hodge decomposition and its weak \(L^2\) version are standard, see \cite[Section 2.1]{GK} and \cite[Chapter 2]{Schwarz}. They decompose a closed relative two-form into an exact relative part and a relative harmonic part. The latter is the Euclidean Hodge star of a Neumann harmonic one-form. Its coefficients are determined by the moments
	\[
	\int_\Omega\alpha\wedge H_j^\flat=\langle v,H_j\rangle,
	\qquad 1\leq j\leq d_{\rm top}.
	\]
Hence zero relative periods are equivalent to zero harmonic moments, and the decomposition is exactly \eqref{eq:hodge}. For weakly closed relative \(L^2\) forms, periods are understood through this finite-dimensional harmonic projection. Each period is a fixed linear combination of the harmonic moments and is continuous in \(L^2\). This also proves that the zero-flux space is closed.
	
\section{The flux-free operator and its Lagrangian realization}\label{app:realization}
	
The perturbation results used in subsection \ref{subsec:GK} are formulated for a transported Lagrangian boundary condition, see \cite{GK}. This appendix identifies that condition for the Giga–Yoshida flux-free operator \(A_\Omega\): the boundary classes extending through the domain form the Lagrangian subspace $ L_\Omega $, and the associated realization is $ A_\Omega\oplus0 $ on $ D(A_\Omega)\oplus\HN(\Omega) $. This identification is also described in  \cite[Section 2.2.1]{GK}.  
We give the operator-domain proof, including the Sobolev trace interpretation and transport
under the domain embeddings. The nonzero spectra then agree, which permits the use of the cited spectral theory in Appendix \ref{app:variation}.
	
Recall \(L_\Omega=\operatorname{im}(j^*:H^1_{\rm dR}(\Omega;\mathbb R) \to H^1_{\rm dR}(\Sigma;\mathbb R))\) from \eqref{pre:boundary-lagrangian}. The symbol \(L_\Omega\) denotes this cohomology subspace. The boundary pairing
	\[
	\omega_\Sigma([\beta],[\gamma])=\int_\Sigma\beta\wedge\gamma
	\]
is independent of the closed representatives and is nondegenerate. A subspace is Lagrangian if it equals its annihilator for this pairing, or equivalently, if it is isotropic and has half the total dimension.
	
\begin{lemma} 
		\label{lem:isotropy}
The space \(L_\Omega\) is Lagrangian. In particular,
\begin{equation}\label{pre:lagrangian-dimension}
\dim L_\Omega=\tfrac12\dim H^1_{\rm dR}(\Sigma;\mathbb R).
\end{equation}
For every smooth orientation-preserving diffeomorphism \(\Phi:\overline\Omega\to\overline{\Omega'}\),
\begin{equation}\label{pre:lagrangian-transport}
(\Phi|_\Sigma)^*L_{\Omega'}=L_\Omega.
\end{equation}
If \(u\) is a zero-flux curl eigenfield with nonzero eigenvalue, then \(\beta=j^*u^\flat\) is closed and \([\beta]\in L_\Omega\). Thus any two closed representatives of classes in \(L_\Omega\)
have zero integral wedge pairing.
\end{lemma}
	
\begin{proof}
The exact sequence of the pair and de Rham duality identify \(L_\Omega\) with the classes annihilating every boundary cycle that bounds a relative two-cycle. This space is Lagrangian, see
\cite[Section 2.2.1]{GK} and \cite[Chapter 2]{Schwarz}. Its isotropy is also given directly by Stokes' formula: for closed interior one-forms \(\omega_1,\omega_2\),
		\[
		\int_\Sigma j^*\omega_1\wedge j^*\omega_2
		=\int_\Omega d(\omega_1\wedge\omega_2)=0.
		\]
Pullback commutes with restriction, \(j^*\Phi^*=(\Phi|_\Sigma)^*j'^*\), where \(j':\partial\Omega'\hookrightarrow\overline{\Omega'}\). Both induced pullbacks are cohomology isomorphisms, proving formula \eqref{pre:lagrangian-transport}. Finally, using \(du^\flat=\lambda\iota_u\mathrm dV\) and tangency we have \(d_\Sigma\beta=0\), while for every relative surface \(\mathcal C\),
		\[
		\int_{\partial\mathcal C}\beta
		=\lambda\int_{\mathcal C}\iota_u\mathrm dV=0.
		\]
By the annihilator description, this implies \([\beta]\in L_\Omega\).
\end{proof}
We next pass from boundary cohomology to the operator domain. The only added fields are the harmonic kernel.
	
\begin{proposition} \label{pre:realization}
The extension \(C_\Omega\) from Section~\ref{sec:spectral} has domain
\begin{equation}\label{pre:larger-curl-domain}
\mathcal D(C_\Omega)=
\{w\in H^1(\Omega;\mathbb R^3)\cap\B(\Omega):
\curl w\in\B(\Omega),\ [j^*w^\flat]\in L_\Omega\}.
\end{equation}
The boundary class is well defined because its representative is closed when \((\curl w)\cdot n=0\). In the orthogonal decomposition \eqref{eq:hodge},
\begin{equation}\label{pre:curl-direct-sum}
\mathcal D(C_\Omega)=\mathcal D(A_\Omega)\oplus\HN(\Omega),
\qquad C_\Omega=A_\Omega\oplus0.
\end{equation}
Thus its nonzero eigenvalues and eigenspaces are those of \(A_\Omega\).  
	\end{proposition}
	
	\begin{proof}
We verify the boundary interpretation at the regularity of the operator domain. If \(w\in H^1\cap\B(\Omega)\) and \(\curl w\in\B(\Omega)\), then \(\beta=j^*w^\flat\in H^{1/2}\) is distributionally closed, by the trace identity \(d_\Sigma\beta=((\curl w)\cdot n)\mathrm d\sigma\).
This identity follows by \(H^1\) approximation, since normal traces of divergence-free \(L^2\) fields are continuous in \(H^{-1/2}\). The class of a closed \(H^{1/2}\) form is represented by its smooth
harmonic projection in the boundary Hodge decomposition. That projection is continuous in \(L^2(\Sigma)\).
		
For each \(H\in\HN(\Omega)\), by the curl Green identity we have
		\[
		\langle\curl w,H\rangle
		=\int_\Sigma(n\times w)\cdot H\dd\sigma
		=\int_\Sigma\beta\wedge j^*H^\flat .
		\]
This integral is a pairing of boundary classes. Absolute Hodge theory implies that the classes \([j^*H^\flat]\) span \(L_\Omega\). Since \(L_\Omega\) equals its annihilator, all these moments vanish if and only if \([\beta]\in L_\Omega\). By Appendix~\ref{app:estimates-hodge}, this is equivalent to \(\curl w\in\K(\Omega)\). Thus the equivalence uses only Sobolev surface traces and finite-dimensional harmonic projections.
		
We now prove $\mathcal D(C_\Omega)=\mathcal D(A_\Omega)\oplus\HN(\Omega) $. Decompose \(w=w_0+H\) by \eqref{eq:hodge}. The harmonic summand is smooth and curl-free, so the preceding equivalence gives \(w_0\in\mathcal D(A_\Omega)\). Conversely, elements of \(\mathcal D(A_\Omega)\) belong to \(H^1\) by \eqref{eq:regularity}. By adding a Neumann harmonic field, we can get exactly the stated larger domain. This proves \eqref{pre:curl-direct-sum}. The harmonic component of an eigenfield at \(\lambda\ne0\) must vanish, which proves the spectral assertion.
	\end{proof}

\section{Spectral differentiation and first-order Hadamard formula}\label{app:variation}
	
This appendix supplies the details behind Proposition \ref{lem:analytic}, Lemma \ref{lem:eulerian-pullback},  and Propositions \ref{prop:Hadamard-time}
and \ref{prop:first} in Sections~\ref{sec:spectral}.
We apply the perturbation theory of  Greilhuber and Kepplinger \cite{GK} to the
realization identified in Appendix \ref{app:realization}, making its $ H^1 $ dependence and relative flux constraints explicit. We then pass from material to Eulerian derivatives and recover the first Hadamard formula and the first-order minimizing conditions. These arguments justify the boundary differentiation used in Sections \ref{sec:sc} and \ref{sec:cavity}. The proofs follow the existing spectral theory, with the normalization and transport conventions used in this paper.

By Proposition~\ref{pre:realization} and Lemma~\ref{lem:isotropy}, the larger operator $ C_\Omega $ is the real Lagrangian realization with naturally transported boundary subspace, and its nonzero spectrum is precisely the Giga--Yoshida spectrum. Thus \cite[Lemma~3.1 and Corollary~3.2]{GK} give the analytic resolvent and the one-parameter orthonormal eigenbranches, which is analytic in \(L^2(\Omega)\). We record the strong-norm construction already used in the proof of that lemma, since the boundary calculation requires \(H^1\) dependence.	

\begin{restatement}{Proposition~\ref{lem:analytic} (restated)}
Under the hypotheses of Proposition~\ref{lem:analytic}, the normalized pulled-back eigenfields are analytic in \(H^1(\Omega)\) along an analytic one-parameter deformation. For a smooth path,   the simple nonzero eigenvalue and its normalized pulled-back eigenfield are $ C^1 $ in $ t $, with the eigenfield considered in $ H^1(\Omega) $.  
\end{restatement}
	
\begin{proof}[Proof of Proposition~\ref{lem:analytic}]

By Appendix~\ref{app:realization}, the nonzero Giga--Yoshida spectrum agrees with that of the naturally transported real Lagrangian realization. Hence \cite[Lemma~3.1 and Corollary~3.2]{GK}, applied to a simple eigenvalue, shows the existence of real normalized branches \(\lambda(t)\) and \(\alpha_t=\Phi_t^*(\iota_{u_t}\dd V)\), analytic in \(L^2\).
	
The flux forms belong to the fixed space \(\mathscr E=\{\iota_v\dd V:v\in\K(\Omega)\}\). Let \(G_t\) be the inverse of the pulled-back zero-flux curl operator on this space. It is the zero-period restriction of the prescribed-period div--curl inverse constructed in the proof of \cite[Lemma~3.1]{GK}. That construction and the bounded inverse formula show that \(G_t\) is analytic as a bounded operator from \(\mathscr E\) into two-forms with \(H^1\) coefficients. From the eigen-equation, we have
	\[
	\alpha_t=\lambda(t)G_t\alpha_t.
	\]
Its right-hand side is analytic in \(H^1\), proving the required upgrade. If  \(\alpha_t=\iota_{\widehat u_t}\dd V\), the Piola identity is
	\[
	u_t\circ\Phi_t=J_t^{-1}D\Phi_t\widehat u_t,
	\qquad J_t=\det D\Phi_t.
	\]
The coefficient matrix is analytic in \(C^1\), hence is an analytic family of bounded multipliers on \(H^1\). This proves the claim.
	
For a smooth path, the same bounded inverse formula makes \(G_t\) \(C^1\). The rank-one Riesz projection at the simple reciprocal eigenvalue is then \(C^1\), see \cite{Kato}. Using normalization and the same eigen-equation,  we get the existence of  the \(C^1(H^1)\) branch. Finally, local uniform boundedness of \(G_t\) keeps the nonzero curl spectrum away from zero. Spectral continuity therefore also preserves the first positive branch when the initial eigenvalue is first positive.
\end{proof}

The interior equation must be differentiated at a fixed physical point. The following chain rule connects that derivative to the fixed-domain branch.
	
\begin{restatement}{Lemma~\ref{lem:eulerian-pullback} (restated)}
With the hypotheses and notation of Lemma~\ref{lem:eulerian-pullback}, the difference quotients at fixed points converge in \(H^1(\mathcal O)\), for every \(\mathcal O\Subset\Omega\), to \(\frac{d}{dt}|_{t=0}(f_t\circ\Phi_t)-(X\cdot\nabla)f_0\).
\end{restatement}
	
\begin{proof}[Proof of Lemma~\ref{lem:eulerian-pullback}]
Choose \(\mathcal O\Subset\mathcal O_1\Subset\Omega\). For small \(t\), \(\Phi_t^{-1}(\mathcal O)\subset\mathcal O_1\). Put \(z_t=(f_t\circ\Phi_t-f_0)/t\) and \(z_0=\frac{d}{dt}|_{t=0}(f_t\circ\Phi_t)\). On \(\mathcal O\),
		\[
		\frac{f_t-f_0}{t}
		=z_t\circ\Phi_t^{-1}
		+\frac{f_0\circ\Phi_t^{-1}-f_0}{t}.
		\]
Using change of variables and the first-derivative chain rule, we have the uniform bound \(\|z\circ\Phi_t^{-1}\|_{H^1(\mathcal O)} \leq C\|z\|_{H^1(\mathcal O_1)}\), since the Jacobians and inverse differentials stay bounded. For a fixed smooth \(z\), composition converges to \(z\) in \(H^1(\mathcal O)\). By density argument, we can get the same conclusion for  \(H^1\) functions. Consequently \(z_t\circ\Phi_t^{-1}\to z_0\) in \(H^1(\mathcal O)\). Since \(\Phi_t^{-1}=\mathrm{id}-tX+o(t)\) in \(C^2\), using Taylor's formula for the smooth \(f_0\), we have convergence of the remaining quotient to \(-(X\cdot\nabla)f_0\) in the same norm. This proves \eqref{eq:eulerian-quotient}, also for vector fields and for planar meridional embeddings.
\end{proof}
	
\cite[Theorem~4.1(a)]{GK} gives the first-order Hadamard variation formula. We verify its use at an arbitrary time with the \(C^1(H^1)\) branch just constructed.
	
\begin{restatement}{Proposition~\ref{prop:Hadamard-time} (restated)}
Under the hypotheses of Proposition~\ref{prop:Hadamard-time}, its real normalized first eigenfield branch satisfies \(\lambda'(t)=-\lambda(t)\int_{\Sigma_t}h_t|u_t|^2\dd\sigma_t\) at every sufficiently small time. Exact preservation of volume gives \(\int_{\Sigma_t}h_t\dd\sigma_t=0\) throughout that interval.
\end{restatement}
	
\begin{proof}[Proof of Proposition~\ref{prop:Hadamard-time}]
Fix such a time \(\tau\), and use \(\Psi_s=\Phi_{\tau+s}\circ\Phi_\tau^{-1}\) as a deformation of \(\Omega_\tau\). Its initial velocity is \(W_\tau\). Write \(u=u_\tau\), \(U=u|_{\Sigma_\tau}\), and
		\[
		v=\left.\frac{d}{ds}\right|_0(u_{\tau+s}\circ\Psi_s)
		-(W_\tau\cdot\nabla)u.
		\]
This field belongs to \(H^1(\Omega_\tau)\). The preceding lemma permits differentiation of the interior equation in distributions, giving \(\curl v=\lambda(\tau)v+\lambda'(\tau)u\).
The curl Green identity and normalization yield
		\[
		\lambda'(\tau)
		=\int_{\Sigma_\tau}(n_\tau\times v)\cdot U\dd\sigma_\tau.
		\]
		
Here is the boundary step in the proof of \cite[Theorem~4.1]{GK} at the regularity available here. The forms \(\beta_s=\Psi_s^*(u_{\tau+s}^{\flat})|_{\Sigma_\tau}\) are \(C^1\) in \(H^{1/2}\), closed, and have classes in the fixed subspace \(L_{\Omega_\tau}\). Their derivative has the same two properties: closedness passes to distributions, and projection onto the smooth harmonic boundary forms is continuous in \(L^2\), so its cohomology class remains in that finite-dimensional subspace. Using the pullback chain rule, evaluated on boundary tangent vectors, we have
		\[
		\dot\beta_0=j^*v^\flat
		-\lambda(\tau)h_\tau(n_\tau\times U)^\flat
		+d_\Sigma(u\cdot W_\tau).
		\]
It uses \(du^\flat=\lambda(\tau)\iota_u\dd V\). The tangential part of \(W_\tau\) contributes zero to its boundary contraction. By isotropy of \(L_{\Omega_\tau}\), we have \(\int_{\Sigma_\tau}\dot\beta_0\wedge\beta_0=0\). The exact term integrates to zero against the closed form \(\beta_0\), and \((n_\tau\times U)^\flat\wedge U^\flat=-|U|^2\dd\sigma_\tau\). Hence
		\[
		0=\int_{\Sigma_\tau}(n_\tau\times v)\cdot U\dd\sigma_\tau
		+\lambda(\tau)\int_{\Sigma_\tau}h_\tau|U|^2\dd\sigma_\tau.
		\]
All pairings are continuous for the \(H^{1/2}\) traces above. This proves the Hadamard formula at \(\tau\), and \(\tau\) was arbitrary. The volume assertion follows independently from
\(\frac{d}{dt}\Vol(\Omega_t)=\int_{\Sigma_t}W_t\cdot n_t\dd\sigma_t\).
	\end{proof}
	
The necessary conditions at a local optimal domain are already contained in \cite[Theorem~1.2 and its proof in Section~6]{GK}. We use that result and give the short additional argument for stationary domains.
	
\begin{restatement}{Proposition~\ref{prop:first} (restated)}
At a smooth local optimal domain, the first positive eigenvalue is simple and its normalized boundary field has \(|U|^2=1/(3V)\). For a simple first eigenvalue, a stationary domain also implies the constant boundary norm, with the same value.
\end{restatement}
	
\begin{proof}[Proof of Proposition~\ref{prop:first}]
The real Lagrangian realization and its natural transport were identified in Appendix~\ref{app:realization}. Its nonzero spectrum equals the Giga--Yoshida spectrum, so \cite[Theorem~1.2]{GK} can apply to a local optimum, which implies the simplicity of the first eigenvalue and constant boundary norm of associated eigenfields $U$. The proof in \cite[Section~6]{GK} also shows the normalized value \(|U|^2=1/(3V)\). The theorem is stated at unit volume, and its proof uses the scale-invariant functional \(V^{1/3}\lambda_1\), so the same
conclusion applies to the volume \(V\) here.
		
For the stationarity assertion, Lemma~\ref{lem:path} realizes every smooth normal speed of total mean zero by an exactly volume-preserving path. Set \(\overline b=|\Sigma|^{-1}\int_\Sigma|U|^2\dd\sigma\).
From the Hadamard formula with \(h=|U|^2-\overline b\), we have
		\[
		0=\int_\Sigma (|U|^2-\overline b)|U|^2\dd\sigma
		=\int_\Sigma (|U|^2-\overline b)^2\dd\sigma.
		\]
Thus the norm is constant, with one value on the entire boundary. Conversely, a constant norm makes every fixed-volume first variation zero. Finally, by dilation we get \(\lambda_1((1+t)\Omega)=(1+t)^{-1}\lambda_1(\Omega)\), while its normal speed is \(x\cdot n\). Using the Hadamard formula and \(\int_\Sigma x\cdot n\dd\sigma=3V\), we  therefore have \(-\lambda=-3V\lambda c\), which implies \(c=1/(3V)\).
	\end{proof}

\section{Scalar reduction and relative fluxes for an axisymmetric section}\label{app:axis-stream}
	
We derive the scalar equations and all relative flux conditions for a section with \(m\) boundary curves. 
Proposition~\ref{pre:disk-system} and Section~\ref{sec:sc} use the \(m=1\) case, which is given in \cite[Section 3]{EPS} and  \cite[Appendix E, Proposition E.1]{PPP}.  
	
Let \(D\Subset\{r>0\}\) be bounded, connected and smooth, with boundary curves \(\Gamma_0,\ldots,\Gamma_{m-1}\), where \(\Gamma_0\) is outer. We use the same notations \(L,N,T,q\) and the cylindrical frame as those in Section~\ref{sec:spectral} on every boundary curve.
	
\begin{proposition}\label{prop:axis-reduction}
Fix \(\lambda\in\mathbb R\setminus\{0\}\). The assignments
\begin{equation}\label{ax:stream}
\psi=\frac{ru_\theta}{\lambda},\qquad
u=\frac1r\bigl(-\psi_z e_r+\lambda\psi e_\theta+\psi_r e_z\bigr)
\end{equation}
give a bijection between nonzero real axisymmetric eigenfields of \(A_{\Omega_D}\) at \(\lambda\) and nonzero real functions \(\psi\in C^\infty(\overline D)\) satisfying, for some \(\kappa\in\mathbb R\),
\begin{equation}\label{ax:system}
(L+\lambda^2)\psi=0\quad\text{in }D,\qquad
\psi=\kappa\quad\text{on each }\Gamma_j,\qquad
\int_D\frac{\psi}{r}\dd r\dd z=0.
\end{equation}
In this correspondence,
\begin{equation}\label{ax:boundary-balance}
U=\frac{q}{r}T+\frac{\lambda\kappa}{r}e_\theta,
\qquad \sum_{j=0}^{m-1}\int_{\Gamma_j}\frac{q}{r}\dd s=0.
\end{equation}
The unit-norm condition is
\begin{equation}\label{ax:normalized-energy}
2\pi\int_D\frac{|\nabla\psi|^2+\lambda^2\psi^2}{r}\dd r\dd z=1.
\end{equation}
If \(\lambda=\lambda_1(\Omega_D)\) is simple and \(u\) has unit norm, a  stationary domain is equivalent to
\begin{equation}\label{ax:bernoulli}
q^2+\lambda^2\kappa^2=cr^2\quad\text{on every }\Gamma_j,
\qquad c=\frac1{3V},\quad V=\Vol(\Omega_D).
\end{equation}
\end{proposition}
	
\begin{proof}
For an axisymmetric field,
\[
\curl u=-\partial_z u_\theta\,e_r
+(\partial_z u_r-\partial_r u_z)e_\theta
+\frac1r\partial_r(ru_\theta)e_z.
\]
From the radial and axial equations, we have \(\psi_z=-ru_r\) and \(\psi_r=ru_z\) for \(\psi=ru_\theta/\lambda\). This pointwise definition is single valued even when \(D\) has holes. The angular component is \(-\psi_{zz}/r-\psi_{rr}/r+\psi_r/r^2=-L\psi/r\), so the remaining equation is \((L+\lambda^2)\psi=0\). Conversely, this equation and \eqref{ax:stream} imply \(\curl u=\lambda u\), hence we have \(\diver u=0\). Also \(u\equiv0\) exactly when \(\psi\equiv0\). Since \(u\cdot n=-T\cdot\nabla\psi/r\), tangency is equivalent to \(\psi|_{\Gamma_j}=\kappa_j\) for constants \(\kappa_j\).
		
Let \(\mathcal C_0\) be a fixed-angle meridional cut with normal \(e_\theta\). For \(1\le j<m\), choose a smooth embedded arc \(\gamma_j(s)=(r(s),z(s))\), \(0\le s\le1\), from \(\Gamma_0\) to \(\Gamma_j\), with interior in \(D\) and endpoints transverse to the boundary. Its rotation \(\mathcal C_j\), oriented in the parameter order \((s,\theta)\), has area vector \(r(-z'e_r+r'e_z)\dd s\dd\theta\). Thus its flux integrand is \(\psi_z z'+\psi_r r'=(\psi\circ\gamma_j)'\), and
\begin{equation}\label{ax:cut-fluxes}
\begin{aligned}
\Flux_{\mathcal C_0}(u)
&=\int_Du_\theta\dd r\dd z
=\lambda\int_D\frac{\psi}{r}\dd r\dd z,\\
\Flux_{\mathcal C_j}(u)
&=2\pi\int_0^1(\psi\circ\gamma_j)'(s)\dd s
=2\pi(\kappa_j-\kappa_0),\qquad 1\le j<m.
\end{aligned}
\end{equation}
		
We claim that these cuts form a basis of relative homology 
and \(b_1(D)=m-1\). Using the product \(\overline{\Omega_D}\cong\overline D\times S^1\) and Poincare--Lefschetz duality, we have \(\dim H_2(\overline{\Omega_D},\partial\Omega_D;\mathbb R)=m\). For independence, we place a loop just inside \(\Gamma_j\) at an angle different from that of \(\mathcal C_0\). By endpoint transversality, a loop sufficiently close to \(\Gamma_j\) meets \(\gamma_j\) once. It misses the other arcs, which are compact and disjoint from \(\Gamma_j\). This loop meets only \(\mathcal C_j\). An angular circle over a point off all the arcs meets only \(\mathcal C_0\), once. By orienting these test loops, we have the identity intersection matrix. The \(m\) cut classes therefore form a basis.
		
For a tangent divergence-free field, the divergence theorem makes flux depend only on the relative class. Thus \eqref{ax:cut-fluxes}, with \(\lambda\ne0\), makes zero flux equivalent to a common boundary value and the weighted mean in \eqref{ax:system}. Conversely, using a solution of \eqref{ax:system} one can reconstruct  a field \(u\in\K(\Omega_D)\). Note that its curl \(\lambda u\) also lies in \(\K(\Omega_D)\). Hence \(u\in\mathcal D(A_{\Omega_D})\), which proves the stated bijection.
		
On the boundary, from \(\nabla\psi=qN\) we have the formula for \(U\). By the identity \(r^{-1}L\psi=\diver_{r,z}(r^{-1}\nabla\psi)\), we get
		\[
		\sum_j\int_{\Gamma_j}\frac qr\dd s
		=-\lambda^2\int_D\frac\psi r\dd r\dd z=0.
		\]
Taking the volume element   \(r\dd r\dd\theta\dd z\) into the $L^2$-norm of $u$, we have \(\|u\|_{L^2}^2=2\pi\int_D(|\nabla\psi|^2+\lambda^2\psi^2)/r\,\dd r\dd z\).
Finally, \(|U|^2=(q^2+\lambda^2\kappa^2)/r^2\). The stationary criterion of Proposition~\ref{prop:first} is exactly \eqref{ax:bernoulli}.
	\end{proof}

\subsection*{Acknowledgments}

\par
This work is supported by the grants CEX2023-001347-S, PID2022-136795NB-I00 and PID2025-168410NB-I00 (D.P.-S.) funded by MCIN/AEI /10.13039/501100011033. J.W. was partially supported by NNSF of China (grant  No.  12471190).  

\subsection*{Conflict of interest statement} On behalf of all authors, the corresponding author states that there is no conflict of interest.

\subsection*{Data availability statement} All data generated or analysed during this study are included in this published article  and its supplementary information files.

\subsection*{Declaration on the use of AI tools}
The proof strategies of these results were developed by the authors. ChatGPT 6.1 was used to explore methodological feasibility, assist with calculations, and help generate and revise the manuscript. All AI-assisted outputs were checked and validated by the authors. The authors take full responsibility for the correctness and integrity of the entire manuscript.

  \phantom{s}
\thispagestyle{empty}


\begin{thebibliography}{99}

\bibitem{Adams}
R.~A.~Adams and J.~J.~F.~Fournier,
\emph{Sobolev Spaces}, second edition,
Pure and Applied Mathematics, vol.~140, Academic Press, 2003.

\bibitem{Aronszajn}
N.~Aronszajn, \emph{A unique continuation theorem for solutions of elliptic
partial differential equations or inequalities of second order},
J. Math. Pures Appl. (9) \textbf{36} (1957), 235--249.

\bibitem{BDV}
L.~Brasco, G.~De Philippis, and B.~Velichkov,
\emph{Faber--Krahn inequalities in sharp quantitative form},
Duke Math. J. \textbf{164} (2015), no.~9, 1777--1831.
\url{https://doi.org/10.1215/00127094-3120167}.

\bibitem{CDGTisoperimetric}
J.~Cantarella, D.~DeTurck, H.~Gluck, and M.~Teytel,
\emph{Isoperimetric problems for the helicity of vector fields and the
Biot--Savart and curl operators},
J. Math. Phys. \textbf{41} (2000), 5615--5641.
\url{https://doi.org/10.1063/1.533429}.

\bibitem{CDGTspectrum}
J.~Cantarella, D.~DeTurck, H.~Gluck, and M.~Teytel,
\emph{The spectrum of the curl operator on spherically symmetric domains},
Phys. Plasmas \textbf{7} (2000), 2766--2775.
\url{https://doi.org/10.1063/1.874127}.

\bibitem{EGPS}
A.~Enciso, W.~Gerner, and D.~Peralta-Salas,
\emph{Optimal convex domains for the first curl eigenvalue in
dimension three},
Trans. Amer. Math. Soc. \textbf{377} (2024), 4519--4540.
\url{https://doi.org/10.1090/tran/8914}.

\bibitem{EPS}
A.~Enciso and D.~Peralta-Salas,
\emph{Non-existence of axisymmetric optimal domains with smooth
boundary for the first curl eigenvalue},
Ann. Sc. Norm. Super. Pisa Cl. Sci. (5) \textbf{24} (2023), 311--327.
Preprint: \url{https://arxiv.org/abs/2007.05406}.

\bibitem{Faber}
G.~Faber,
\emph{Beweis, da\ss\ unter allen homogenen Membranen von gleicher
Fl\"ache und gleicher Spannung die kreisf\"ormige den tiefsten
Grundton gibt},
Sitzungsber. Bayer. Akad. Wiss. Math.-Phys. Kl. (1923), 169--172.
\url{https://publikationen.badw.de/en/003399311}.

\bibitem{Gerner}
W.~Gerner,
\emph{Isoperimetric problem for the first curl eigenvalue},
J. Math. Anal. Appl. \textbf{519} (2023), no.~2, Paper No.~126808.
\url{https://doi.org/10.1016/j.jmaa.2022.126808}.

\bibitem{GernerBall}
W.~Gerner,
\emph{Existence of optimal domains for the helicity maximisation problem
among domains satisfying a uniform ball condition},
J. Math. Phys. \textbf{65} (2024), Paper No.~083506.
\url{https://doi.org/10.1063/5.0163183}.

\bibitem{GernerHelicity}
W.~Gerner,
\emph{Non-optimal domains for the helicity maximisation problem},
preprint, arXiv:2510.20533v1 (2025).
\url{https://arxiv.org/abs/2510.20533v1}.

\bibitem{GK}
J.~E.~Greilhuber and W.~Kepplinger,
\emph{Spectral geometry of the curl operator on smoothly bounded domains},
J. Eur. Math. Soc., to appear. Version cited: arXiv:2502.13067v2 (2025).
\url{https://arxiv.org/abs/2502.13067v2}.

\bibitem{HKT}
R.~Hiptmair, P.~R.~Kotiuga, and S.~Tordeux,
\emph{Self-adjoint curl operators},
Ann. Mat. Pura Appl. (4) \textbf{191} (2012), 431--457.
\url{https://doi.org/10.1007/s10231-011-0189-y}.

\bibitem{Kato}
T.~Kato, \emph{Perturbation Theory for Linear Operators},
Grundlehren der mathematischen Wissenschaften, vol.~132,
Springer-Verlag, Berlin--Heidelberg--New York, 1966.

\bibitem{KrahnDisk}
E.~Krahn, \emph{\"Uber eine von Rayleigh formulierte Minimaleigenschaft
des Kreises}, Math. Ann. \textbf{94} (1925), 97--100.
\url{https://doi.org/10.1007/BF01208645}.

\bibitem{KrahnBall}
E.~Krahn, \emph{\"Uber Minimaleigenschaften der Kugel in drei und mehr
Dimensionen}, Acta Comment. Univ. Tartu. (Dorpat.) A \textbf{9}
(1926), no.~1, 1--44.
\url{https://ojs.utlib.ee/index.php/tyt/article/view/29446}.

\bibitem{McLean}
W.~McLean,
\emph{Strongly Elliptic Systems and Boundary Integral Equations},
Cambridge University Press, Cambridge, 2000.

\bibitem{PPP}
D.~Peralta-Salas, D.~Perrella, and D.~Pfefferl\'e,
\emph{Asymmetry of curl eigenfields solving Woltjer's variational problem},
Comm. Math. Phys. \textbf{407} (2026), Paper No.~72.
\url{https://doi.org/10.1007/s00220-026-05575-8}.
 

\bibitem{Schwarz}
G.~Schwarz, \emph{Hodge Decomposition---A Method for Solving
Boundary Value Problems}, Lecture Notes in Mathematics, vol.~1607,
Springer-Verlag, Berlin, 1995.
 

\bibitem{YG}
Z.~Yoshida and Y.~Giga,
\emph{Remarks on spectra of operator rot},
Math. Z. \textbf{204} (1990), 235--245.
\url{https://doi.org/10.1007/BF02570870}.

\end{thebibliography}
\end{document}